\documentclass[aos,preprint]{imsart}
\RequirePackage{amsthm,amsmath,amsfonts,amssymb}
\RequirePackage[numbers]{natbib}
\RequirePackage{booktabs,graphicx,placeins}
\RequirePackage[colorlinks,citecolor=blue,urlcolor=blue]{hyperref}

\startlocaldefs
\newcommand{\suppsec}[1]{Appendix~\ref{#1}}
\numberwithin{equation}{section}
\theoremstyle{plain}
\newtheorem{theorem}{Theorem}[section]
\newtheorem{proposition}[theorem]{Proposition}
\newtheorem{corollary}[theorem]{Corollary}
\newtheorem{lemma}[theorem]{Lemma}
\newcommand{\N}{\mathcal N}
\newcommand{\R}{\mathbb R}
\newcommand{\E}{\mathbb E}
\newcommand{\tr}{\operatorname{tr}}
\newcommand{\TV}{d_{\mathrm{TV}}}
\newcommand{\dK}{d_{\mathrm K}}
\newcommand{\dBL}{d_{\mathrm{BL}}}
\newcommand{\KL}{\operatorname{KL}}
\newcommand{\law}{\mathcal L}
\newcommand{\op}{\mathrm{op}}
\newcommand{\Frob}{\mathrm F}
\DeclareMathOperator{\diag}{diag}
\DeclareMathOperator{\Var}{Var}
\DeclareMathOperator{\Cov}{Cov}
\DeclareMathOperator{\ran}{ran}
\DeclareMathOperator{\rank}{rank}
\DeclareMathOperator{\Lip}{Lip}
\newcommand{\pto}{\xrightarrow{P_f}}
\newcommand{\dto}{\xrightarrow{\mathcal D}}

\newcommand{\modelhypothesis}{%
  \item[\textup{(a.1)}] \emph{Model and complexity.} \(Y\sim\N(f,I_n)\), with \(f\in\mathcal F_n\).
  The prior covariance is \(K_s=\sum_{j=1}^p s_jK_j\), with \(p\) fixed and
  \(K_j\) deterministic and positive semidefinite. For deterministic \(D\to\infty\),
  \(\log n=o(D)\) and
  \(\log\det(I_n+K)+\sup_{f\in\mathcal F_n} f^\top Rf\le C_0D\).}
\newcommand{\priorhypothesis}{%
  \item[\textup{(a.2)}] Use one of the following two priors for \(S\).

  \emph{Concentrating prior.} The coordinates are independent with law \(\chi_m^2/m\), where \(\chi_m^2\) denotes the chi-squared law with \(m\) degrees of freedom. Take \(\nu=m\), \(m\ge c_0D\) and require
  \[
   I_*=\min_{1\le j\le p}\min_{x\in\{l_j,u_j\}}(x-1-\log x)/2>4(C_0+2)/c_0 .
  \]
  \emph{Fixed prior.} Take \(\nu=D\). The prior is proper and the density of \(\log S\) is positive and belongs to \(C^3(\R^p)\), meaning that all partial derivatives through order three exist and are continuous. Assume
  \(\sup_{f\in\mathcal F_n}\log(1+n+\|f\|^2)=o(D)\) and the
  weighted likelihood separation in \eqref{eq:fixed-gap} holds with
  probability tending uniformly to one, with either \(w=0\) and
  \(\E_\pi\|S\|^4<\infty\), or \(w(s)=4\log(1+\|s\|)\).}
\newcommand{\populationhypothesis}{%
  \item[\textup{(a.3)}] \emph{Interior minimum.} The minimum \(a\) of \(V_f\) on \(\mathcal S\) is
  at a fixed positive distance from the boundary,
  \(J_f=\nabla^2 V_f(a)\succeq c\nu I_p\) for \(c>0\), and, for every \(\epsilon>0\),
  \[
    \inf_{s\in\mathcal S:\,\|s-a\|\ge\epsilon}
         \{V_f(s)-V_f(a)\}\ge c_\epsilon\nu .
  \]
  The constants \(C_0,c_0,c,c_\epsilon\) and the tail constants are positive and uniform in \(f\).}
\allowdisplaybreaks[1]

\newcounter{detailtheorem}
\newcounter{detailequation}
\newenvironment{details}{%
  \edef\maintheorem{\arabic{theorem}}%
  \edef\mainequation{\arabic{equation}}%
  \setcounter{theorem}{\value{detailtheorem}}%
  \setcounter{equation}{\value{detailequation}}%
}{%
  \setcounter{detailtheorem}{\value{theorem}}%
  \setcounter{detailequation}{\value{equation}}%
  \setcounter{theorem}{\maintheorem}%
  \setcounter{equation}{\mainequation}%
}
\endlocaldefs
\hypersetup{pdfauthor={Emilio Porcu, Mohammed El-Amine Azz, Antonello Maruotti and Marcos López de Prado},pdftitle={Gaussian approximation and credible regions for covariance-mixture posteriors}}
\begin{document}
\begin{frontmatter}
\title{Gaussian approximation and credible regions for covariance-mixture posteriors}
\runtitle{Gaussian approximation for covariance-mixture posteriors}
\runauthor{E. Porcu, M. El-Amine Azz, A. Maruotti and M. L\'opez de Prado}
\begin{aug}
\author[A]{\fnms{Emilio}~\snm{Porcu}}
\author[A]{\fnms{Mohammed El-Amine}~\snm{Azz}}
\author[B]{\fnms{Antonello}~\snm{Maruotti}}
\author[C]{\fnms{Marcos}~\snm{L\'opez de Prado}\corref{}\ead[label=marcos]{marcos.lopezdeprado@adia.ae}}
\address[A]{Department of Mathematics, Khalifa University}
\address[B]{Department of Public Health and Epidemiology, Khalifa University}
\address[C]{College of Engineering, Cornell University (corresponding author)\printead[presep={,\ }]{marcos}}
\end{aug}
\begin{abstract}
We study the joint posterior of a regression mean vector under a Gaussian prior with a fixed number of unknown covariance scales. We identify a spectral ratio that determines the accuracy of both posterior moment matching and the Kass--Steffey Gaussian approximation. Its numerator sums squared residual eigenvalues on the prior support. Its denominator measures posterior curvature in the scales. Under interior scale conditions, both total variation errors vanish exactly when the ratio vanishes. At bounded ratios their leading error is a Gaussian comparison involving the mean and covariance scores. When the ratio diverges, the posterior separates from every Gaussian, although moment matching remains accurate for projections of dimension smaller in order than the scale curvature. For quadratic credible regions we identify the weights most sensitive to scale uncertainty and derive a quantile correction. We characterize when corrected regions also have nominal frequentist coverage. Applications include replicated variance components and a width threshold for Gaussian-readout networks. Simulation code is available on \href{https://github.com/meazz2/gaussian-cov-mixtures}{GitHub}.
\end{abstract}

\end{frontmatter}

\section{Introduction}\label{sec:intro}

Hierarchical Gaussian regression models allow the data to inform the covariance of the regression function. Conditional on covariance scales, the posterior of the regression vector can be Gaussian and available in closed form. Integrating over those scales gives a mixture. Replacing the mixture by one Gaussian makes joint summaries and credible regions easier to compute, but scale concentration alone provides limited information about the quality of the replacement. A small change in a scale can change the covariance in many directions at once. We study when this cumulative change is detectable in the joint posterior and when it changes the probability of a specified credible region.

We consider \(Y\sim\N(f,I_n)\) for a fixed regression mean \(f\) and place a hierarchical prior on the unknown vector \(F\). Given \(p\) positive scales \(S=(S_1,\ldots,S_p)^\top\), the prior of \(F\) is centered Gaussian with covariance \(K_S=\sum_{j=1}^p S_jK_j\). The matrices \(K_j\) are deterministic and positive semidefinite. Their eigenspaces can differ, and \(p\) is fixed as \(n\) grows. The scale prior can be a concentrating product of chi-squared laws or a fixed smooth prior. The general results assume a separated interior population minimum on a fixed positive rectangle, curvature of order \(\nu\) there, and control of posterior tails. The likelihood complexity order \(D\) bounds the log determinant and a precision-weighted squared mean.

\paragraph*{Joint Gaussian approximation}
Let \(\lambda_1,\ldots,\lambda_r\) be the positive eigenvalues of \(K=\sum_j K_j\). The residual spectral dimension is \(r_{\rm res}=\sum_{i=1}^r(1+\lambda_i)^{-2}\). Theorem~\ref{thm:global} identifies \(r_{\rm res}/\nu\) as the ratio governing two approximations. One matches the exact posterior moments. The other, due to Kass and Steffey, uses a first-order expansion of the conditional mean to account for uncertainty in the scales. Both have vanishing total variation error exactly when the ratio vanishes. At bounded ratios their leading error is a comparison of two Gaussian laws in dimension \(2p\). It depends on the joint behavior of the mean and covariance scores.

When the ratio diverges, even the smallest total variation error over all Gaussians tends to one in sampling probability. The optimizing parameters may depend on the observations. The proof exhibits a weighted squared norm whose posterior fluctuations exceed those of every Gaussian that could approximate the one-dimensional marginals sufficiently well. Yet Corollary~\ref{cor:projections} shows that the moment-matched Gaussian remains accurate on all subspaces of dimension \(o(\nu)\), including those selected from the data. A mixture that retains the conditional covariance and approximates only the scale distribution remains accurate for the entire vector.

\paragraph*{Credible regions and coverage}
For a quadratic loss, mixing adds a variance term that depends on the weight defining the region. Theorem~\ref{thm:classification} gives the resulting posterior probability error and a quantile correction. Proposition~\ref{prop:cone} identifies the weights that maximize the ratio of the added variance to the conditional variance. Proposition~\ref{prop:twolevel} shows why a Gaussian with a center close to the posterior mean and a covariance close to the fitted conditional covariance can still fail to calibrate two probability levels for the same loss.

Frequentist coverage also depends on the sampling distribution of the fitted center and scales. For deterministic weights satisfying the sampling conditions, Theorem~\ref{thm:sampling} shows that the corrected and hierarchical regions give the same inclusion decision with probability tending to one. Corollary~\ref{cor:nominal} characterizes nominal coverage at two levels by a standardized margin tending to zero and a variance ratio tending to one. In Section~\ref{sec:numerical-coverage} the common limiting coverage of nominal \(90\%\) regions is \(0.711\) in one design and \(0.900\) in another.

\paragraph*{Scope and applications}
Replicated variance components give a class of fixed-prior models in which identifiability and empirical second moments suffice to verify the scale conditions. A periodic Sobolev model illustrates their failure when the population minimizer approaches zero. For a Gaussian-readout network with identity activation and Gaussian features, the latent scale is an average of squared readout weights. In the regime of Theorem~\ref{thm:width}, the general spectral ratio becomes \(r_{\rm res}/m\), where \(m\) is the hidden width.

\subsection{Relation to existing work}

\paragraph*{From a conditional approximation to a single Gaussian}
Spokoiny \cite[Theorems~2.5--2.9]{spokoinymixed} studies marginalization over nuisance parameters. Theorems~2.5--2.6 give a Gaussian mixture approximation. Theorem~2.7 bounds the error for bounded test functions by averaging conditional comparisons with a reference Gaussian, and Theorems~2.8--2.9 treat elliptical sets and replacement of the conditional covariance by a common covariance. Here the conditional posterior is exactly Gaussian. Averaging absolute conditional errors can lose the cancellation that occurs upon mixing. For example, a linear Gaussian shift of the conditional mean at fixed covariance integrates to a Gaussian even if the shifts are appreciable. Our bounded-ratio calculation integrates the likelihood ratios before taking absolute differences. It gives the leading error after the mean correction. The diverging-ratio argument gives a lower bound uniform over all Gaussian choices.

Kass and Steffey \cite{kasssteffey} account for hyperparameter uncertainty through the conditional mean. Wood, Pya and S\"afken \cite[Section~4]{woodpya} also differentiate a conditional covariance factor. Theorem~\ref{thm:global} quantifies when the Kass--Steffey correction and exact moment matching have the same limiting error.

Rue, Martino and Chopin \cite{rue} combine conditional approximations with integration over hyperparameters in latent Gaussian models. Their treatment includes corrections to conditional location and skewness. Van Niekerk and Rue \cite{vanniekerk2024vbc} develop a low-rank variational correction to the mean of a Gaussian Laplace approximation. Our conditional posterior is exactly Gaussian, which isolates the subsequent effect of integrating over covariance scales. This integration can change the marginal mean, and Theorem~\ref{thm:global} retains both mean and covariance scores. The question is whether a Gaussian remains adequate after those moment effects have been accounted for. Proposition~\ref{prop:approximations} gives separate bounds for approximations that retain mixing.

\paragraph*{Skew-symmetric posterior approximations}
Durante, Pozza and Szabo \cite{durante2024skewed} refine Gaussian approximations by skewing. Pozza, Durante and Szabo \cite{pozza2026skew} allow general symmetric bases, including higher-order non-Gaussian choices, and give finite-sample guarantees. Both analyses allow growing dimension under their respective conditions. Corollary~\ref{cor:dominated} shows that skewing a Gaussian cannot prevent separation when \(r_{\rm res}/\nu\to\infty\). After Proposition~\ref{prop:twolevel} we examine the effect on quadratic regions.

\paragraph*{Covariance and dimension}
For two Gaussians with a common mean and support, Devroye, Mehrabian and Reddad \cite[Theorem~1.1]{devroye} bound total variation above and below by constant multiples of the Frobenius norm of the relative covariance perturbation, truncated at one. This explains the relevance of relative eigenvalue changes. Applying that comparison separately at each scale does not give a lower bound after averaging the conditional laws.

For a conditionally centered Gaussian vector with random covariance \(A\), Celli and Peccati \cite[Theorem~3]{celli} give total variation and Wasserstein upper bounds relative to a Gaussian with nonsingular covariance \(K_0\). Their bounds involve \(\|\E A-K_0\|_{\Frob}\) and \((\E\|A-K_0\|_{\Frob}^8)^{1/4}\), with constants depending on dimension and \(K_0\). Here centering at the marginal posterior mean still leaves a random conditional mean. The two scores in Theorem~\ref{thm:global}(i) account for its dependence on the conditional covariance.

For Gaussian scale mixtures see also Letac and Massam \cite{letacmassam}. Ouimet \cite[Theorem~2]{ouimet} bounds the distance between a matrix-variate Student law and its covariance-matched Gaussian as the degrees of freedom increase. In our setting the observations determine the mixing law, both conditional moments vary, and the covariance components need not commute. Theorem~\ref{thm:global}(iii) allows the Gaussian competitor to have arbitrary mean and covariance.

\paragraph*{Posterior normality and coverage}
In a Gaussian sequence model at zero signal, Johnstone \cite[Proposition~1]{johnstone} obtains a necessary and sufficient condition for convergence to the Gaussian centered at the maximum likelihood estimator. The square root of the dimension times the noise-to-prior variance ratio must vanish. Proposition~4 there treats a fixed bounded linear functional. The posterior in that model is itself Gaussian. Our target is the integrated posterior, and Corollary~\ref{cor:projections} compares it with its own Gaussian approximation uniformly over growing families of linear functionals. Related distinctions between joint and weaker modes of approximation arise in \cite{cox,freedman,castillonickl}. Petrone, Rousseau and Scricciolo \cite{petrone} study merging of Bayes and empirical Bayes posteriors. Work on adaptive Gaussian procedures and variational approximations examines frequentist coverage \cite{knapik11,szabocover,sniekers,nieman}. Theorem~\ref{thm:sampling} additionally compares inclusion decisions for the same data under different approximations to one hierarchy.

\paragraph*{Linear networks}
Zavatone-Veth and Pehlevan \cite{zavatone} derive scale mixtures of Gaussian process predictors. Hanin and Zlokapa \cite{hanin} study Bayesian interpolation. Bassetti et al.\ \cite[Propositions~1 and 6]{bassetti} give a finite-width prior mixture and a posterior predictive mixture for a new input in fully connected deep linear networks. Celli and Peccati \cite[Theorem~6]{celli} bound the posterior total variation error relative to the Gaussian process limit for a fixed finite collection of network evaluations or derivatives as the hidden widths grow. Theorem~\ref{thm:width} uses a one-group representation to study the joint law of the latent means at the observed sites as both width and sample size increase. Azz et al.\ \cite{gmc} address Wasserstein error for forward propagation. Corollary~\ref{cor:network} exhibits vanishing Wasserstein error alongside posterior separation in total variation.

Sections~\ref{sec:model} and~\ref{sec:global} give the model and the joint approximation criterion. Section~\ref{sec:width} specializes it to network width. Sections~\ref{sec:conditional} and~\ref{sec:sampling} give the posterior and sampling calculations for credible regions. Section~\ref{sec:numerics} illustrates the theory with repeated measurements and controlled simulations. Appendices~\ref{app:joint-tools}--\ref{app:numerical} give supporting results, additional examples and computational details. Appendix~\ref{app:proofs} gives the proofs of the main results. The reproduction archive \cite{paperreproduction} provides the scripts and numerical records.

\section{Hierarchical covariance mixtures}\label{sec:model}
\label{sec:observation-model}

Let \(Y=Y_n\in\R^n\) be the vector of observations. Its sampling distribution, denoted by \(P_f\), is specified by
\begin{equation}\label{eq:observation}
 Y=f+\xi,\qquad \xi\sim\N(0,I_n),\qquad f\in\mathcal F_n\subseteq\R^n.
\end{equation}
Here \(I_n\) is the \(n\times n\) identity and \(f\) is the unknown vector of means, with \(f_i=\E_fY_i\). The deterministic set \(\mathcal F_n\) specifies the means over which our probability bounds hold uniformly. For a regression function \(f_0\) observed at fixed sites \(x_i\), its mean vector has entries \(f_i=f_0(x_i)\). Write \(p_f\) for the Lebesgue density of \(P_f\) and \(\E_f,\Var_f\) for expectation and variance under \(P_f\).

For the Bayesian model, let \(S=(S_1,\ldots,S_p)^\top\) have a prior \(\pi_n\) on \((0,\infty)^p\), with \(p\) fixed. Given \(S=s\), the regression vector \(F\) has distribution \(\N(0,K_s)\), with \(K_s=\sum_{j=1}^p s_jK_j\) for deterministic positive semidefinite matrices \(K_j\). Given \((F,S)\), the distribution of \(Y\) is \(\N(F,I_n)\). We study the Bayesian posterior \(\Pi_Y=\law(F\mid Y)\) under repeated sampling from the fixed mean \(f\) in \eqref{eq:observation}.

We suppress \(n\) in the notation when its role is clear. For \(\mathbf1=(1,\ldots,1)^\top\) in \(\R^p\), let \(K=K_{\mathbf1}\). The precision matrix of \(Y\mid S=s\) and the matrix that determines the posterior of \(F\mid(Y,S=s)\) are denoted by \(R_s\) and \(H_s\), respectively.
\[
 R_s=(I_n+K_s)^{-1},\qquad H_s=I_n-R_s,\qquad
 R=R_{\mathbf1},\quad H=H_{\mathbf1}.
\]
For positive \(s\), \(K_s\) has null space \(\bigcap_j\ker K_j\), since \(x^\top K_s x=0\) precisely when every \(K_jx=0\). Thus all the \(K_s\) have common range \(\mathcal H=\ran K\), of dimension \(r=\rank K\). This is the common support of the conditional prior and posterior distributions of \(F\). Write \(P_{\mathcal H}\) for the orthogonal projection onto \(\mathcal H\). We allow singular Gaussian distributions. Inverses of the conditional posterior covariance and its square root are taken on \(\mathcal H\) and extended by zero in products on \(\R^n\). For \(r=0\), the traces on \(\mathcal H\) vanish and the distributions of \(F\) are point masses at zero.

\paragraph*{Notation and convergence}
Vectors are columns, with Euclidean norm \(\|\cdot\|\). For a matrix the subscripts \(\op,\Frob,1\) denote the operator, Frobenius and trace norms, respectively. The trace norm is the sum of the singular values. For symmetric matrices \(A,B\), write \(A\preceq B\) if \(B-A\) is positive semidefinite, and write \(A^{1/2}\) for the nonnegative square root when \(A\succeq0\). An identity without a subscript acts on the space of the expression. We write \(\tr_{\mathcal H}\) for trace on \(\mathcal H\), \(\diag\) for a diagonal or block diagonal matrix, and \(\lambda_{\max}\) for the largest eigenvalue of a symmetric matrix.

Write \(x\lesssim y\) if \(x\le Cy\) for a constant independent of \(n\) and the admissible \(f\), and \(x\asymp y\) for bounds in both directions. For positive semidefinite matrices, \(\asymp\) denotes two-sided bounds in the Loewner order. The notation \(x\ll y\) means \(x=o(y)\), and \(x\sim y\) means \(x/y\to1\). All limits are as \(n\to\infty\), or along the indicated sequence of dimensions in the examples. Write \(\pto\) for convergence in \(P_f\)-probability and \(\dto\) for convergence in distribution. For a deterministic \(a_n>0\), a stochastic bound \(X_n=O_{P_f}(a_n)\) is uniform in \(f\) if
\[
 \lim_{M\to\infty}\limsup_{n\to\infty}
     \sup_{f\in\mathcal F_n}P_f\{\|X_n\|>Ma_n\}=0.
\]
For a uniform \(o_{P_f}(a_n)\) bound, the inner limit is zero for each \(M>0\). Stochastic matrix bounds use the operator norm unless another norm is indicated. Conditional weak convergence in \(P_f\)-probability means convergence in \(P_f\)-probability of the integrals of every bounded continuous test function.

\paragraph*{Posterior distributions and moments}
Let \(p_s\) denote the density of \(\N(0,I_n+K_s)\). Then
\[
 \pi_n(ds\mid Y)=\frac{p_s(Y)\pi_n(ds)}{\int p_u(Y)\pi_n(du)},\qquad
 \Pi_{Y,s}:=\law(F\mid Y,S=s)=\N(H_sY,H_s).
\]
The marginal posterior distribution \(\Pi_Y=\law(F\mid Y)\), its mean \(\bar\mu\), and its covariance \(\bar C\) satisfy
\begin{equation}\label{eq:posterior-mixture}
 \begin{split}
 \Pi_Y&=\int \Pi_{Y,s}\,\pi_n(ds\mid Y),\\
 \bar\mu&=\E[H_SY\mid Y],\\
 \bar C&=\E[H_S\mid Y]+\Cov(H_SY\mid Y).
 \end{split}
\end{equation}
The expectations and covariance on the right are taken with respect to \(\pi_n(ds\mid Y)\).

\paragraph*{Distances between distributions}
Let \(P,Q\) be probability measures on the same Euclidean space and let \(B\) range over its Borel sets. We use the total variation convention
\[
   \TV(P,Q)=\sup_B|P(B)-Q(B)|,
\]
equal to half the \(L^1\) distance between densities relative to a common dominating measure. For distributions on \(\R\) with distribution functions \(F_P,F_Q\), the Kolmogorov distance is \(\dK(P,Q)=\sup_x|F_P(x)-F_Q(x)|\). The bounded-Lipschitz distance is
\[
  \dBL(P,Q)=
     \sup_{\|u\|_\infty\le1,\,\Lip(u)\le1}\left|\int u\,dP-\int u\,dQ\right|.
\]
Here \(\Lip(u)\) is the Euclidean Lipschitz constant. If \(P\) is absolutely continuous with respect to \(Q\), its relative entropy is
\[
 \KL(P\|Q)=\int\log(dP/dQ)\,dP.
\]
Otherwise set \(\KL(P\|Q)=+\infty\). Write \(\Phi\) for the standard normal distribution function.

The Gaussian matching the exact posterior moments is \(Q_Y^{\mathrm{MM}}=\N(\bar\mu,\bar C)\). For the positive eigenvalues \(\lambda_1,\ldots,\lambda_r\) of \(K\), set
\begin{equation}\label{eq:residual-spectrum}
 r_{\rm res}=\tr_{\mathcal H}(R^2)=\sum_{i=1}^r(1+\lambda_i)^{-2}.
\end{equation}
Let \(\mathcal G_n\) be the Gaussian distributions on \(\R^n\), including singular ones.

\subsection{Fitted scales and local coordinates}\label{sec:scales}
Let \(t=\log s\), with logarithms taken componentwise, and denote the Lebesgue prior density of \(\log S\) by \(\pi_{n,\log}(t)\). Put \(U_n(s)=-\log\pi_{n,\log}(\log s)\). The marginal log-likelihood \(\ell_Y(s)\) follows from the density \(p_s\) above. Up to terms independent of \(s\),
\begin{equation}\label{eq:objective}
 \begin{gathered}
 \ell_Y(s)=-\tfrac12\{\log\det(I_n+K_s)+Y^\top R_sY\},\\
 V_Y(s)=-\ell_Y(s)+U_n(s),\qquad V_f(s)=\E_f[V_Y(s)] .
 \end{gathered}
\end{equation}
The density of \(\log S\mid Y\) is proportional to \(e^{-V_Y(e^t)}\) with respect to \(dt\). By the change of variables \(t=\log s\), the density of \(S\mid Y\) with respect to \(ds\) is proportional to \(e^{-V_Y(s)}\prod_j s_j^{-1}\). The mode used here is computed in the log coordinates. We differentiate with respect to \(s\) unless stated otherwise. Let \(\mathcal S=\prod_{j=1}^p[l_j,u_j]\) be fixed, with \(0<l_j<1<u_j<\infty\). The scale of the curvature is denoted by \(\nu\), with \(\nu=m\) for a product of chi-squared priors and \(\nu=D\) for a fixed prior, as specified in condition (a.2) below. For the fixed prior the tail condition uses the inequality
\begin{equation}\label{eq:fixed-gap}
 \inf_{s\in(0,\infty)^p\setminus\mathcal S}\{\ell_Y(a)-\ell_Y(s)-w(s)\}\ge c_1D ,
\end{equation}
for some \(c_1>0\), where \(a\) is the population minimizer of \(V_f\). The term \(w\) is the tail weight in condition (a.2). In both cases \(D\lesssim\nu\). Let \(\hat s\) minimize \(V_Y\) on \(\mathcal S\), provided the minimizer is unique, interior, and has positive definite Hessian \(J_Y=\nabla^2V_Y(\hat s)\). Then \(\log\hat s\) is the mode of the log-scale posterior restricted to \(\log\mathcal S\). On the complementary event set \(\hat s=\mathbf1\) and \(J_Y=\nu I_p\), and in either case put \(\Omega=J_Y^{-1}\). Under the conditions of Theorem~\ref{thm:global}, the complementary event has vanishing sampling probability.

\section{Joint posterior approximation in total variation}\label{sec:global}

The posterior \(\Pi_Y\) is a mixture over the covariance scales. We first compare approximations that use the conditional Gaussian posterior or its first-order derivatives. The main result characterizes when these approximations are accurate for the full vector \(F\). Its proof uses a joint normal limit of the mean and covariance scores when their information matrices remain bounded, and concentration of a quadratic form when the covariance information diverges.

\subsection{Gaussian approximations and covariance derivatives}\label{sec:score-main}

Write \(\hat\mu=H_{\hat s}Y\), \(C=H_{\hat s}\) and let \(M\) be the Jacobian of \(s\mapsto H_sY\) at \(\hat s\), with \(j\)th column \((\partial_jH_{\hat s})Y\). Here and below \(\partial_jH_{\hat s}\) denotes \(\partial H_s/\partial s_j\) evaluated at \(s=\hat s\). Define
\[
 Q_Y^{\mathrm{plug}}=\N(\hat\mu,C),\qquad
 Q_Y^{\mathrm{KS}}=\N(\hat\mu,C+M\Omega M^\top).
\]
The first is the plug-in posterior obtained by fixing \(S=\hat s\). The Kass--Steffey approximation adds the delta-method covariance of the conditional posterior mean \cite{kasssteffey}. Wood, Pya and S\"afken \cite[Section~4]{woodpya} also consider variation of a conditional covariance factor. The moment-matched Gaussian is \(Q_Y^{\mathrm{MM}}\) from Section~\ref{sec:model}. Under \(Q_Y^{\mathrm{plug}}\), the standardized vector \(X=C^{-1/2}(F-\hat\mu)\) has distribution \(\N(0,I_{\mathcal H})\). Inverses and identities associated with \(X\) act on \(\mathcal H\).

Recall \(r_{\rm res}\) from \eqref{eq:residual-spectrum}. The conditional covariance derivatives, standardized by the fitted covariance, are
\[
 E_j=C^{-1/2}(\partial_jH_{\hat s})C^{-1/2}.
\]
These derivatives describe relative changes in the conditional covariance on its support.

\subsection{Mixture approximations and scale scores}\label{sec:approx}

Put \(\hat t=\log\hat s\), \(\Lambda=\diag(\hat s)\) and \(J_{Y,t}=\Lambda J_Y\Lambda\).
Let \(Q_Y^{\mathrm{Lap}}\) mix \(\Pi_{Y,e^t}\) over \(t\sim\N(\hat t,J_{Y,t}^{-1})\).
Under (a.1)--(a.3) preceding Theorem~\ref{thm:global}, its total variation error is \(O_{P_f}(\nu^{-1/2})\), by Proposition~\ref{prop:approximations}(i).
For the score calculation define
\begin{equation}\label{eq:scoremat}
 L=C^{-1/2}M\Omega^{1/2},\qquad
 \Xi_j=\sum_k (\Omega^{1/2})_{kj}E_k,\qquad
 J_\mu=L^\top L,\quad (J_\Sigma)_{jk}=\tfrac12\tr(\Xi_j\Xi_k).
\end{equation}
Both matrices are \(p\times p\). Under (a.1)--(a.3) below, \(\tr J_\Sigma\asymp r_{\rm res}/\nu\) with probability tending uniformly to one. They are the mean and covariance contributions to the Fisher information in the local conditional Gaussian family, with the scale parameter standardized by \(\Omega^{-1/2}\). This information refers to the family of conditional posteriors for \(F\) given \(Y\) and \(S=s\).

\subsection{Score limits and separation in total variation}\label{sec:comparison-experiment}

For the standardized vector \(X\), write \(U\in\R^p\) for the mean component of the conditional score and \(V\in\R^p\) for the covariance component.
\[
    U=L^\top X,\qquad V_j=\tfrac12(X^\top\Xi_jX-\tr\Xi_j).
\]
Under \(Q_Y^{\mathrm{plug}}\), these have mean zero and covariance matrices \(J_\mu,J_\Sigma\), respectively. Their cross-covariance is zero by symmetry of the centered Gaussian distribution. For positive semidefinite \(A,B\) of size \(p\times p\), let
\begin{equation}\label{eq:delta-global}
 \mathcal T(A,B)=\TV\{\N(0,I_{2p}+\mathcal B\mathcal B^\top),
                 \N(0,I_{2p}+\diag(A,0_{p\times p}))\},\qquad
 \mathcal B=\binom{A^{1/2}}{B^{1/2}} .
\end{equation}
The first covariance is obtained by adding a common Gaussian vector, multiplied respectively by \(A^{1/2}\) and \(B^{1/2}\), to two independent standard Gaussian vectors. In the second distribution the common Gaussian vector enters only the first component.

\paragraph*{Conditions for joint approximation}
Recall \(R=(I_n+K)^{-1}\), the rectangle \(\mathcal S\) in Section~\ref{sec:scales} and the population criterion \(V_f\) in \eqref{eq:objective}.
\begin{enumerate}
 \modelhypothesis
 \priorhypothesis
 \populationhypothesis
\end{enumerate}
Condition (a.1) bounds both the contribution of the spectrum to the marginal likelihood and the size of the mean in directions where the prior variance is small. It permits singular \(K\) and imposes no common eigenbasis on the \(K_j\). In (a.2), three derivatives control the remainder in the local quadratic expansion for a fixed prior. The tail requirement is separate. For the chi-squared prior one can enlarge \(\mathcal S\) to meet the bound on \(I_*\), whereas a fixed prior requires likelihood separation outside \(\mathcal S\). Together with (a.1)--(a.2), condition (a.3) gives posterior fluctuations of order \(\nu^{-1/2}\) around the fitted scale. It excludes competing minima of comparable depth and minima approaching the boundary. For the concentrating prior it follows from (a.1)--(a.2) when \(m/D\to\infty\). Proposition~\ref{prop:sobolev}(i) shows why it requires separate verification for a fixed prior.

% Keep the joint approximation theorem together without a forced page break.
\begin{samepage}
\begin{theorem}[Joint Gaussian approximation]\label{thm:global}
Assume \textup{(a.1)--(a.3)}. Let \(Q_Y^j\) denote either the moment-matched Gaussian \((j=\mathrm{MM})\) or the Kass--Steffey Gaussian \((j=\mathrm{KS})\). The following assertions hold uniformly in \(f\in\mathcal F_n\).
\begin{enumerate}
\item[(i)] If \(r_{\rm res}=O(\nu)\), then, with \(\mathcal T\) defined in \eqref{eq:delta-global},
\[
 \TV(\Pi_Y,Q_Y^j)=\mathcal T(J_\mu,J_\Sigma)+o_{P_f}(1).
\]
\item[(ii)] For each of the two approximations,
\[
 \begin{aligned}
 \TV(\Pi_Y,Q_Y^j)\pto0 &\quad\Longleftrightarrow\quad r_{\rm res}/\nu\to0,\\
 \TV(\Pi_Y,Q_Y^j)\pto1 &\quad\Longleftrightarrow\quad r_{\rm res}/\nu\to\infty .
 \end{aligned}
\]
\item[(iii)] If \(r_{\rm res}/\nu\to\infty\), then \(\inf_{Q\in\mathcal G_n}\TV(\Pi_Y,Q)\pto1\), with the infimum taken at each realized \(Y\).
\end{enumerate}
Moreover, if \(r_{\rm res}=o(\nu^2)\), the two approximations satisfy
\[
 \TV(Q_Y^{\mathrm{MM}},Q_Y^{\mathrm{KS}})
   =O_{P_f}\bigl(\nu^{-1/2}+\sqrt{r_{\rm res}}/\nu\bigr).
\]
\end{theorem}

\end{samepage}

\paragraph*{What moment matching captures}
In \eqref{eq:delta-global}, \(\mathcal T(A,0)=0\). The term \(M\Omega M^\top\) accounts for the first-order effect of a random conditional mean. A nonzero \(B\) also changes the variance of the covariance score and can induce dependence between the two scores. The resulting discrepancy survives exact moment matching. In particular, if \(\nu\ll r_{\rm res}\ll\nu^2\), the two approximating Gaussians approach each other in total variation while their distances from the posterior both tend to one.

Part (ii) controls the error for every measurable region selected after observing the data when \(r_{\rm res}=o(\nu)\). The converse concerns the supremum over regions. Corollary~\ref{cor:projections} and Theorem~\ref{thm:classification} identify particular marginals and regions that can remain accurate even under the separation in (iii).

\paragraph*{Separation from every Gaussian}
The key step is to find one statistic whose posterior distribution spreads over a wider range than is possible under any candidate Gaussian with appreciable overlap. The interval used to compare probabilities may depend on that Gaussian.

The full proof, including the separation argument for part (iii), is given in Appendix~\ref{app:proof-global}.

\begin{corollary}[The plug-in Gaussian approximation]\label{cor:fitted-tv}
Under (a.1)--(a.3) preceding Theorem~\ref{thm:global}, if \(r_{\rm res}=O(\nu)\), then
\[
 \TV(\Pi_Y,Q_Y^{\mathrm{plug}})
   =\TV\{\N(0,I_p+J_\mu+J_\Sigma),\N(0,I_p)\}+o_{P_f}(1).
\]
If \(r_{\rm res}/\nu\to\infty\), the distance tends to one in \(P_f\)-probability. Both conclusions are uniform in \(f\).
\end{corollary}

\paragraph*{Linear projections}
Suppose the reported quantities are linear combinations of the regression means. How many can be considered jointly while retaining an accurate Gaussian approximation? For \(0\le k\le n\), let \(\mathcal P_{n,k}\) be the set of orthogonal projections on \(\R^n\) of rank at most \(k\). Write \(P_\# Q\) for the distribution of \(Px\) when \(x\) has law \(Q\).

\begin{corollary}[Gaussian approximation of linear projections]\label{cor:projections}
Assume \textup{(a.1)--(a.3)}. Let \((k_n)\) be a deterministic sequence of integers with \(0\le k_n\le n\) and \(k_n=o(\nu)\). Uniformly in \(f\in\mathcal F_n\),
\begin{equation}\label{eq:projection-tv}
 \sup_{P\in\mathcal P_{n,k_n}}
 \TV\bigl(P_\#\Pi_Y,P_\#Q_Y^{\mathrm{MM}}\bigr)
 = O_{P_f}\!\left(\sqrt{k_n/\nu}+\nu^{-1/2}\right).
\end{equation}
The supremum is evaluated at the observed \(Y\), so the conclusion includes subspaces chosen measurably from the data.
\end{corollary}

If \(A\) has at most \(k_n\) rows and \(P\) projects onto its row space, then \(AF=APF\). Thus \eqref{eq:projection-tv} bounds the error in the posterior probability of any Borel event involving \(AF\). Even when \(r_{\rm res}/\nu\to\infty\) and Theorem~\ref{thm:global}(iii) gives separation from every Gaussian, all such marginal errors vanish. For instance, one may select the \(k_n\) sites with the largest fitted means and report a simultaneous posterior probability for their values.

The proof in Appendix~\ref{app:proof-global} retains the linear term in the conditional mean and controls the covariance error in the projected space. Proposition~\ref{prop:twoblock} illustrates the result with two distinct prior eigenvalues.

\begin{corollary}[Separation under Gaussian domination]\label{cor:dominated}
Assume \textup{(a.1)--(a.3)} and fix \(1\le\kappa<\infty\). Let \(\mathcal D_n(\kappa)\) be the class of probability laws \(Q\) on \(\R^n\) for which some \(G\in\mathcal G_n\) satisfies \(Q(A)\le\kappa G(A)\) for every Borel set \(A\). If \(r_{\rm res}/\nu\to\infty\), then, uniformly in \(f\in\mathcal F_n\),
\[
 \inf_{Q\in\mathcal D_n(\kappa)}\TV(\Pi_Y,Q)\pto1.
\]
Both \(Q\) and \(G\) may be chosen after observing \(Y\).
\end{corollary}
\begin{proof}
Since \(\Pi_Y(A)\le1\), we have \(\Pi_Y(A)-Q(A)\ge\kappa\{\Pi_Y(A)-G(A)\}-(\kappa-1)\). Taking suprema over \(A\) and using complements gives
\[
 \TV(\Pi_Y,Q)\ge 1-\kappa\{1-\TV(\Pi_Y,G)\}.
\]
Now take the infimum over all such pairs and apply Theorem~\ref{thm:global}(iii).
\end{proof}

In particular, a skew-symmetric perturbation \(dQ=2w\,dG\) of a Gaussian centered at \(c\), with \(0\le w\le1\) measurable and \(w(c+u)+w(c-u)=1\), belongs to \(\mathcal D_n(2)\). This covers Gaussian bases in \cite{durante2024skewed,pozza2026skew}. For other symmetric bases \cite{pozza2026skew}, Gaussian domination requires separate verification.

\paragraph*{Exact support and numerical rank}
A positive eigenvalue contributes \((1+\lambda_i)^{-2}\to1\) as \(\lambda_i\downarrow0\). An exact zero contributes nothing. In the one-scale model the corresponding conditional variance is \(h_s(\lambda)=s\lambda/(1+s\lambda)\). Its relative sensitivity to the scale is
\[
 \frac{s\,\partial_s h_s(\lambda)}{h_s(\lambda)}=\frac{1}{1+s\lambda}
 \longrightarrow 1 \qquad(\lambda\downarrow0).
\]
Thus a small absolute variance can retain the full relative fluctuation of the scale. Rescaling any positive-variance coordinate by its fitted standard deviation preserves total variation. At zero the coordinate is deterministic under both laws and can be removed.

For example, let \(D\) run through the positive integers, take \(f=0\), \(S\sim\chi_m^2/m\) with \(m=\lceil D^{3/2}\rceil\), and compare
\[
 K=\diag(I_D,D^{-2}I_{D^2}),\qquad K^{(0)}=\diag(I_D,0_{D^2\times D^2}).
\]
For either covariance, the log determinant in (a.1) is \(D\log 2+O(1)\). Since \(m/D\to\infty\), both models satisfy (a.1)--(a.3) on a sufficiently large fixed interval. Their residual dimensions are \(D/4+D^2/(1+D^{-2})^2\) and \(D/4\), respectively. By Theorem~\ref{thm:global}, the first posterior separates from every Gaussian, whereas the second admits vanishing error for both approximations.

These are comparisons within two different models. In fact the posteriors themselves are mutually singular, since only the second assigns mass one to the smaller subspace. A numerical rank threshold therefore changes the inferential target. If only the first \(D\) coordinates are of interest, one can retain the original model and project its posterior. Corollary~\ref{cor:projections} then gives vanishing error for moment matching because \(D=o(m)\).

\paragraph*{Checking the interior conditions}
A fixed smooth prior contributes only \(O(1)\) curvature on a compact positive rectangle. The likelihood must therefore identify every scale direction at order \(D\). A positive definite Hessian at a candidate minimizer is a local check. It cannot exclude another minimum elsewhere in the rectangle or appreciable likelihood outside it. The latter two checks are the gap in (a.3) and the tail bound in \eqref{eq:fixed-gap}, respectively. For instance, if two components are proportional, the likelihood is constant along a nonzero linear combination of the scales and the fixed-prior curvature condition fails.

Consider independent observations \(Y_{gi}\sim\N(f_{gi},I_{d_g})\) in finitely many groups of fixed dimensions \(d_g\), with group sizes \(n_g\asymp D\), and conditionally independent prior blocks given \(S=s\), each with covariance \(K_{s,g}=\sum_j s_j K_{g,j}\) for fixed \(K_{g,j}\succeq0\). Suppose the map \(s\mapsto(K_{s,g})_g\) is injective and, for some fixed \(a_0\in(0,\infty)^p\), the means satisfy
\[
 n_g^{-1}\sum_{i=1}^{n_g} f_{gi}f_{gi}^\top=K_{a_0,g}+o(1)
\]
uniformly over the class considered. Put \(A_g=I+K_{a_0,g}\) and \(K_{v,g}=\sum_j v_j K_{g,j}\). The leading curvature at \(a_0\) in a unit direction \(v\) is
\[
 \frac12\sum_g n_g\|A_g^{-1/2}K_{v,g}A_g^{-1/2}\|_{\Frob}^2 .
\]
Injectivity makes its minimum over unit vectors of order \(D\). On compact sets outside each neighborhood of \(a_0\), the expected log likelihood falls below its value at \(a_0\) by at least a positive multiple of \(D\). For large \(\max_j s_j\), the log determinant in at least one group grows at least as fast as a positive constant times \(D\log(1+\max_j s_j)\). Proposition~\ref{prop:groups} proves all three conditions, including the weighted tail inequality, for any fixed proper prior with positive \(C^3\) density in log coordinates. The second-moment condition permits deterministic means and holds with high probability under the corresponding Gaussian random-effects model.

This argument uses replication and a positive limiting variance in each identifiable direction. In Proposition~\ref{prop:sobolev}(i), a fixed smooth prior leaves every compact positive interval without a stationary point eventually. For the lognormal prior the minimizers approach zero. Enlarging a fixed rectangle cannot restore (a.3), and the conclusions below give no boundary approximation in that case.

Table~\ref{tab:spectral-regimes} summarizes the comparisons. When \(r_{\rm res}/\nu\to0\), the plug-in distance is asymptotically the distance between \(\N(0,I_p+J_\mu)\) and \(\N(0,I_p)\), by Corollary~\ref{cor:fitted-tv} and the bound on \(J_\Sigma\).

\begin{table}[!htbp]
\centering\small
\caption{Total variation from the hierarchical posterior under the interior scale assumptions. The finite-ratio formulas for posterior moment matching, Kass--Steffey and the plug-in approximation are given in Theorem~\ref{thm:global} and Corollary~\ref{cor:fitted-tv}.}
\label{tab:spectral-regimes}
\begin{tabular}{@{}llll@{}}
\toprule
Spectral ratio & \(Q_Y^{\mathrm{MM}},Q_Y^{\mathrm{KS}}\) & \(Q_Y^{\mathrm{plug}}\) & \(Q_Y^{\mathrm{Lap}}\)\\
\midrule
\(r_{\rm res}/\nu\to0\) & Tends to zero & Mean-score comparison & Tends to zero\\
\(r_{\rm res}/\nu\asymp1\) & Joint score comparison & Joint score comparison & Tends to zero\\
\(r_{\rm res}/\nu\to\infty\) & Tends to one & Tends to one & Tends to zero\\
\bottomrule
\end{tabular}
\end{table}

\section{Gaussian-readout networks and the width threshold}\label{sec:width}

At sites \(x_1,\ldots,x_n\), consider a stochastic neural network with \(p\) independent groups and \(m\) hidden units per group. Group \(j\) uses a deterministic feature map \(\psi_j\) with values in \(\R^{q_j}\), where \(q_j\) can grow with \(n\). Let \(\Psi_j\) have rows \(\psi_j(x_k)^\top\) and set \(K_j=\Psi_j\Psi_j^\top\). Let \(G_{ji}\sim\N(0,I_{q_j})\) and \(A_{ji}\sim\N(0,1)\), independently over all \(j,i\) and across the two collections. The activation is the identity and the output is
\begin{equation}\label{eq:network-readout}
 F_m(x)=\sum_{j=1}^p m^{-1/2}\sum_{i=1}^m A_{ji}G_{ji}^\top\psi_j(x),
 \qquad F=(F_m(x_1),\ldots,F_m(x_n))^\top .
\end{equation}
Conditional on the readout weights, the summands in \eqref{eq:network-readout} are independent Gaussian vectors. Their covariance gives \(F\mid S=s\sim\N(0,K_s)\), with
\begin{equation}\label{eq:network-scale}
 S_j=m^{-1}\sum_{i=1}^m A_{ji}^2,\qquad
 S_1,\ldots,S_p\ \text{independent with law }\chi_m^2/m .
\end{equation}
The conditional Gaussian distribution depends on the readout weights only through \(S\). This yields an exact instance of the hierarchy in Section~\ref{sec:model}. At fixed distinct sites, any positive semidefinite \(K_j\) can be realized by taking the rows of a factor as the feature values. The total hidden width is \(pm\). Since \(\E S_j=1\), moment matching before updating gives the Gaussian prior \(\N(0,K)\) and posterior \(Q_Y^{\mathrm{prior}}=\N(HY,H)\).

Let \(\rho_n=r_{\rm res}/m\) and \(\Delta(\rho)=\TV\{\N(0,1+\rho),\N(0,1)\}\). For \(\rho>0\), the densities cross at \(\pm u_\rho\), where \(u_\rho^2=(1+\rho)\log(1+\rho)/\rho\), so
\[
 \Delta(\rho)=2\{\Phi(u_\rho)-\Phi(u_\rho/\sqrt{1+\rho})\},\qquad \Delta(0)=0.
\]
\paragraph*{Conditions for the width comparison}
We specialize to one group to obtain an explicit scalar expression for the error.
\begin{enumerate}
 \item[\textup{(w.1)}] The network is \eqref{eq:network-readout} with \(p=1\), its width is \(m\), and \(Y\) has the sampling distribution \eqref{eq:observation}.
 \item[\textup{(w.2)}] For some finite \(C_0\) and a deterministic \(D=D_n\to\infty\),
 \[
  \log n=o(D),\qquad
  \log\det(I_n+K)+\sup_{f\in\mathcal F_n}f^\top Rf\le C_0D .
 \]
 \item[\textup{(w.3)}] \(m/D\to\infty\).
\end{enumerate}
Condition (w.1) uses the exact scale representation \eqref{eq:network-scale}, which relies on the linear activation and Gaussian weights. Condition (w.2) allows many weak directions. For example, if \(K=n^{-1/2}I_n\) and \(\mathcal F_n=\{0\}\), then \(D=\sqrt n\) suffices, although \(r_{\rm res}\sim n\). Condition (w.3) makes the curvature contributed by the prior dominate that of the likelihood. Thus in this example \(m\gg\sqrt n\) suffices for the theorem to apply, while vanishing error requires \(m\gg n\). At widths of order \(D\), the mean score can contribute and the scalar formula need no longer apply.

\begin{theorem}[Width threshold for the network posterior]\label{thm:width}
Assume \textup{(w.1)--(w.3)}. For each \(j\in\{\mathrm{MM},\mathrm{KS}\}\), the following assertions hold uniformly over \(f\in\mathcal F_n\).
\begin{enumerate}
 \item[(i)] If \(\rho_n=O(1)\), then
 \begin{equation}\label{eq:width-tv}
   \TV(\Pi_Y,Q_Y^j)=\Delta(\rho_n)+o_{P_f}(1).
 \end{equation}
 In particular, if \(\rho_n\to c\in(0,\infty)\), the limit in \(P_f\)-probability is \(\Delta(c)\in(0,1)\).
 \item[(ii)] \(\TV(\Pi_Y,Q_Y^j)\pto0\) if and only if \(\rho_n\to0\).
 If \(\rho_n\to\infty\), then \(\inf_{Q\in\mathcal G_n}\TV(\Pi_Y,Q)\pto1\), with the infimum evaluated at the observed \(Y\).
\end{enumerate}
\end{theorem}
\begin{proof}
The scale law \eqref{eq:network-scale} meets the concentrating-prior condition on a sufficiently large fixed positive interval, with \(\nu=m\). By (w.2)--(w.3) the prior curvature of order \(m\) dominates the likelihood curvature of order \(D\) there. Proposition~\ref{prop:fit} gives the interior minimum, \(\hat s\pto1\), and \(J_Y/m\pto1/2\) uniformly. The standardized conditional mean derivative has norm \(O_{P_f}(\sqrt D)\), by Lemma~\ref{lem:relative}. Consequently \(J_\mu=O_{P_f}(D/m)=o_{P_f}(1)\) in \eqref{eq:scoremat}. For the covariance score, \(\partial_s H_s=R_s H_s/s\) on \(\mathcal H\) when \(p=1\). Hence \(E_1=R_{\hat s}|_{\mathcal H}/\hat s\), and
\[
 J_\Sigma=\frac{\tr_{\mathcal H}(R_{\hat s}^2)}{2J_Y\hat s^2}.
\]
For every prior eigenvalue \(\lambda>0\), the ratio \((1+\lambda)/(1+\hat s\lambda)\) is between \(\min(1,\hat s^{-1})\) and \(\max(1,\hat s^{-1})\). Thus when \(\rho_n=O(1)\), \(J_\Sigma=\rho_n+o_{P_f}(1)\), also when \(K=0\). Theorem~\ref{thm:global}(i) and continuity of the Gaussian comparison in \eqref{eq:delta-global} now give \eqref{eq:width-tv}, since \(\mathcal T(0,\rho)=\Delta(\rho)\) for the one-group score. For \(0<c<\infty\) the normals defining \(\Delta(c)\) have distinct positive densities, giving \(\Delta(c)\in(0,1)\). The equivalence and the all-Gaussian separation in (ii) follow from Theorem~\ref{thm:global}(ii)--(iii), with \(\nu=m\).
\end{proof}

For full-rank \(K\) with \(D=o(n)\), \(\tr H\le \log\det(I_n+K)=O(D)\) and \(r_{\rm res}=\tr((I_n-H)^2)\sim n\). In this case, within \(m/D\to\infty\), widths \(D\ll m\ll n\) give separation, \(m/n\to\kappa\in(0,\infty)\) gives the nonzero limit \(\Delta(\kappa^{-1})\), and \(m\gg n\) gives vanishing total variation error. In the separation regime \(D\ll m\ll n\), Corollary~\ref{cor:projections} with \(\nu=m\) still gives vanishing total variation error jointly for the regression means at any \(o(m)\) sites. The periodic example below verifies the complexity bound for a full-rank Sobolev design. For a fixed number of groups of equal width, the same interior argument gives \(\nu=m\) under (w.2)--(w.3). Theorem~\ref{thm:global} then gives the two endpoint regimes. For bounded \(\rho_n\), \(J_\mu=o_{P_f}(1)\), so the remaining comparison is between \(\N(0,I_p+J_\Sigma)\) and \(\N(0,I_p)\), with \(J_\Sigma\) defined in \eqref{eq:scoremat}. The two-group Fourier network in Appendix~\ref{sec:multiscale} also verifies the general comparison at widths of order \(D\), where the mean information can contribute.

\subsection{Widths for a periodic Sobolev network}\label{sec:sobolev-scope}

Let \(d\ge1\), \(N\) odd, \(n=N^d\), and consider the equally spaced periodic grid in \([0,1)^d\). For \(\alpha>d/2\), let \(H^\alpha\) be the space of periodic functions \(f_0\) with finite squared norm \(\|f_0\|_{H^\alpha}^2=\sum_{k\in\mathbb Z^d}(1+\|k\|^2)^\alpha|\theta_k|^2\), where \(\theta_k\) are their Fourier coefficients. The condition \(\alpha>d/2\) ensures absolute convergence of the Fourier series by Cauchy--Schwarz. Let \(f\) be the vector of values of the true \(f_0\) on the grid. Set \(q_*=2\alpha+d\), \(\beta=d/q_*\), \(D=n^\beta\), and choose the full-rank covariance with grid Fourier eigenvalues
\[
       x_k=n(1+\|k\|^2)^{-q_*/2},
       \qquad k\in\{-(N-1)/2,\ldots,(N-1)/2\}^d .
\]

For a single-group network, take the columns of \(\Psi_1\) to be real grid Fourier vectors of Euclidean norm one multiplied by the square roots of the corresponding eigenvalues \(x_k\). The two real vectors for a pair of conjugate frequencies have the same weight. This realizes \(K=\Psi_1\Psi_1^\top\) in \eqref{eq:network-readout}.

We compare two priors for the same covariance \(K_s=sK\). The fixed prior defines a covariance mixture on the grid. The chi-squared prior is induced by the network in \eqref{eq:network-readout}.
\begin{enumerate}
\item[\textup{(s.1)}] Use the periodic grid and Fourier eigenvalues above, with fixed \(d\), \(\alpha>d/2\) and odd \(N\to\infty\). Observe \(Y\) as in \eqref{eq:observation} with \(f_i=f_0(x_i)\).
\item[\textup{(s.2)}] For the fixed prior, take a positive smooth density for \(\log S\), independent of \(n\), and a single fixed \(f_0\in H^\alpha\).
\item[\textup{(s.3)}] For the network, take \(S\sim\chi_m^2/m\) with \(m/D\to\infty\) and allow \(f_0\) to range over \(\{h:\|h\|_{H^\alpha}\le L_0\}\) for fixed \(0<L_0<\infty\).
\end{enumerate}

\begin{proposition}[Scale behavior and network width on the periodic grid]\label{prop:sobolev}
Assume \textup{(s.1)}.
\begin{enumerate}
\item[(i)] Under \textup{(s.2)}, each compact subinterval of \((0,\infty)\) contains no stationary point of \(V_f\) for all sufficiently large \(n\). If \(\log S\sim\N(0,1)\), \(V_f\) attains its minimum over \((0,\infty)\) for every finite \(n\), and every sequence of such minimizers tends to zero as \(n\to\infty\).
\item[(ii)] Under \textup{(s.3)}, conditions \textup{(a.1)--(a.3)} hold for a sufficiently large fixed interval. Uniformly on the ball, \(J_\mu=o_{P_f}(1)\), \(J_\Sigma/(n/m)\pto1\) and, for \(j\in\{\mathrm{MM},\mathrm{KS}\}\),
\[
 \TV(\Pi_Y,Q_Y^j)\pto
 \begin{cases}
  \Delta(\kappa_0^{-1}),& m/n\to\kappa_0\in(0,\infty),\\
  0,& m/n\to\infty .
 \end{cases}
\]
If \(D\ll m\ll n\), then \(\inf_{Q\in\mathcal G_n}\TV(\Pi_Y,Q)\pto1\) uniformly on the ball.
\end{enumerate}
\end{proposition}

The proof is given in Appendix~\ref{app:proof-sobolev}.

The distinction between the two cases concerns the location of the population minimum. In (i) a fixed interior interval eventually misses every stationary point. In (ii) the prior keeps the minimum near one, and the full rank of the grid covariance makes \(n\) the relevant width for joint approximation.

The exact reduction in \eqref{eq:network-scale} uses independent Gaussian hidden-layer weights and a linear readout. For a network with nonlinear random features and a Gaussian readout, conditioning on the feature vectors instead gives a random covariance equal to a sum of their outer products. Its rank and eigenspaces can vary with the features. Applying the fixed-component results in that setting requires establishing a representation of the form \(K_s\) and verifying the scale conditions of Section~\ref{sec:scales}.

\section{Posterior probabilities of quadratic credible regions}\label{sec:conditional}

Total variation controls posterior probabilities uniformly over sets. We now consider a particular family of sets, defined by weighted squared error, for which accurate posterior probabilities are possible without a small joint total variation error. For a symmetric weight \(0\preceq W\preceq I_n\), a center \(c\in\R^n\), and a threshold \(q\in\R\), put
\[
 \|x-c\|_W^2=(x-c)^\top W(x-c),\qquad B_W(c,q)=\{x:\|x-c\|_W^2\le q\}.
\]
When \(W\) is singular, \(\|\cdot\|_W\) is a seminorm. The region is empty for \(q<0\). Use left quantiles at levels \(\gamma\in(0,1)\). Under \(\Pi_Y\) and \(Q_Y^{\mathrm{MM}}\), write \(q_{\Pi,\gamma}\) and \(q_{\mathrm{MM},\gamma}\) for the respective \(\gamma\)-quantiles of \(\|F-\bar\mu\|_W^2\). Under \(Q_Y^{\mathrm{plug}}\) and \(Q_Y^{\mathrm{KS}}\), write \(q_{\mathrm{plug},\gamma}\) and \(q_{\mathrm{KS},\gamma}\) for the respective \(\gamma\)-quantiles of \(\|F-\hat\mu\|_W^2\). For example,
\[
 q_{\Pi,\gamma}=\inf\{q:\Pi_Y(B_W(\bar\mu,q))\ge\gamma\}.
\]
Use \(B_{\Pi,\gamma},B_{\mathrm{MM},\gamma},B_{\mathrm{plug},\gamma},B_{\mathrm{KS},\gamma}\) for the corresponding regions. The hierarchical posterior probability of any such region is \(\Pi_Y(B(Y))\), evaluated at the observed \(Y\) and the realized weight. Its frequentist coverage probability is \(P_f\{f\in B(Y)\}\), treated in Section~\ref{sec:sampling}.

For the plug-in posterior, let \(t_W\) and \(v_W\) be the mean and variance of the loss about \(\hat\mu\). Let \(g_W\) be the gradient of the conditional mean of the loss about \(H_sY\), evaluated at \(s=\hat s\). The relevant quantities are
\begin{equation}\label{eq:quadobjects}
 \begin{gathered}
 A_W=C^{1/2}WC^{1/2},\qquad t_W=\tr(WC),\qquad v_W=2\tr(A_W^2),\\
 g_W=\left.\nabla_s\tr(WH_s)\right|_{s=\hat s},\qquad
 e_W=g_W^\top\Omega g_W,\qquad \eta_W=e_W/v_W\quad(v_W>0).
 \end{gathered}
\end{equation}
The derivative holds \(W\) fixed at its realized value, even if \(W\) is chosen after observing \(Y\). The plug-in variance \(v_W\) comes from variation of \(F\) at a fixed scale. The delta-method term \(e_W\) comes from variation of \(\tr(WH_S)\) under the posterior of \(S\). Their ratio is \(\eta_W\) when \(v_W>0\). Put \(z_\gamma=\Phi^{-1}(\gamma)\). The corrected region \(B_{\mathrm{corr},\gamma}\) has center \(\hat\mu\) and adjusted threshold
\begin{equation}\label{eq:correction}
 q_{\mathrm{corr},\gamma}=q_{\mathrm{plug},\gamma}
              +z_\gamma\left(\sqrt{v_W+e_W}-\sqrt{v_W}\right).
\end{equation}

\paragraph*{Why the center is retained}
Integrated nested Laplace approximations and their variational refinements include location corrections \cite{rue,vanniekerk2024vbc}. Here \(H_sY\) is exact, although mixing can give \(\bar\mu\ne\hat\mu\). Under (a.1)--(a.3), for either \(c_Y\in\{\hat\mu,\bar\mu\}\),
\[
 \|F-c_Y\|_W^2-t_W=V_S(W)+g_W^\top(S-\hat s)+\mathcal R_Y(W,c_Y),
\]
where \(V_S(W)=Z^\top H_S^{1/2}WH_S^{1/2}Z-\tr(WH_S)\) for \(F=H_SY+H_S^{1/2}Z\), with \(Z\sim\N(0,I_n)\) independent of \(S\) given \(Y\). By \eqref{eq:decomp-loss} and the bounds that follow it,
\[
 \sup_{0\preceq W\preceq I_n}\E[|\mathcal R_Y(W,c_Y)|\mid Y]=O_{P_f}(1).
\]
Under (Q1) below, division by \(\sqrt{v_W+e_W}\ge\sqrt{b_n}\to\infty\) makes all center-dependent terms negligible in posterior probability. The linear scale term can still contribute variance \(e_W\) at leading order. This explains the center in \eqref{eq:correction} while allowing finite-sample gains from recentering and a nonnegligible mean score \(J_\mu\) in Theorem~\ref{thm:global}.

\paragraph*{Conditions on weights and probability levels}
We retain (a.1)--(a.3) preceding Theorem~\ref{thm:global}, including the uniform complexity bound, the scale prior and the interior minimum. The weights below may be measurable functions of \(Y\).
\begin{enumerate}
\item[\textup{(Q1)}] For a single standardized loss, choose a deterministic sequence \(b_n\to\infty\) and consider the class
\[
 \mathcal W_Y=\{W:0\preceq W\preceq I_n,\ v_W\ge b_n\}.
\]
\item[\textup{(Q2)}] For quantiles and region probabilities, fix \(0<\gamma_-<\gamma_+<1\) and let \(\gamma\) range over \(\mathcal I=[\gamma_-,\gamma_+]\).
\item[\textup{(Q3)}] For the joint distribution of losses, fix \(k\ge1\) and take \(0\preceq W_i\preceq I_n\), \(1\le i\le k\). No variance lower bound is imposed.
\end{enumerate}
To interpret (Q1), write \(\lambda_i(A_W)\) for the eigenvalues of \(A_W\). Each lies in \([0,1]\), so no single term can dominate a diverging sum \(v_W=2\sum_i\lambda_i(A_W)^2\). A projection of bounded rank fails (Q1). For \(W=I_n\), the condition reduces to \(2\tr(C^2)\ge b_n\). Condition (Q2) keeps the normal density bounded away from zero at the quantiles being inverted. Under (Q3) all losses are divided by the same \(\sqrt D\), so a component with negligible variation can be retained.

\begin{theorem}[Quadratic losses and posterior probabilities]\label{thm:classification}
Let \textup{(a.1)--(a.3)} hold. In (i)--(ii) impose \textup{(Q1)}, with \textup{(Q2)} for all statements involving \(\gamma\). In (iii) impose only \textup{(Q3)} in addition to the common assumptions. The assertions are uniform in \(f\in\mathcal F_n\), the indicated weights and, where applicable, \(\gamma\).
\begin{enumerate}
\item[(i)] For either center \(c_Y=\hat\mu,\bar\mu\), the posterior distribution of
\[
 \frac{\|F-c_Y\|_W^2-t_W}{\sqrt{v_W+e_W}}
\]
has Kolmogorov distance \(\mathcal E_Y(W;c_Y)\) from \(\N(0,1)\) satisfying
\begin{equation}\label{eq:uniform-W}
 \sup_{W\in\mathcal W_Y}\mathcal E_Y(W;c_Y)
        =O_{P_f}(b_n^{-1/4}+\nu^{-1/2}).
\end{equation}
The supremum is evaluated at each \(Y\) and is zero when the class is empty. Consequently,
\[
 \begin{aligned}
  q_{\Pi,\gamma}
    &=t_W+z_\gamma\sqrt{v_W+e_W}+o_{P_f}(\sqrt{v_W+e_W}),\\
  q_{j,\gamma}
    &=t_W+z_\gamma\sqrt{v_W}+o_{P_f}(\sqrt{v_W}),\qquad
       j\in\{\mathrm{MM},\mathrm{plug},\mathrm{KS}\}.
 \end{aligned}
\]
\item[(ii)] For \(j\in\{\mathrm{MM},\mathrm{plug},\mathrm{KS}\}\),
\begin{equation}\label{eq:content}
 \Pi_Y(B_{j,\gamma})=\Phi\!\left(\frac{z_\gamma}{\sqrt{1+\eta_W}}\right)+o_{P_f}(1).
\end{equation} The corrected region has posterior probability \(\gamma+o_{P_f}(1)\). The same limit holds for the region with center \(\hat\mu\) and threshold \(t_W+z_\gamma\sqrt{v_W+e_W}\).
\item[(iii)] The joint posterior distribution of the vector with entries \(D^{-1/2}\{\|F-\bar\mu\|_{W_i}^2-t_{W_i}\}\) has bounded-Lipschitz distance \(o_{P_f}(1)\) from the centered Gaussian with covariance entries
\begin{equation}\label{eq:joint}
            \frac{2\tr(A_{W_i}A_{W_j})+g_{W_i}^\top\Omega g_{W_j}}{D}.
\end{equation}
This Gaussian distribution may be degenerate.
\end{enumerate}
\end{theorem}

The proof is given in Appendix~\ref{app:proof-quadratic}.

\paragraph*{What the correction changes}
For example, suppose \(0.95\in\mathcal I\) and \(e_W/v_W\pto1\). The two sources of variation then contribute equally to the leading variance of the loss. By \eqref{eq:content}, each of the three nominal \(95\%\) Gaussian regions contains only \(\Phi(1.645/\sqrt2)\simeq0.878\) of the posterior probability asymptotically. Matching the covariance of \(F\) does not in general match the variance of its squared distance from the center. The adjustment in \eqref{eq:correction} accounts for the missing variation without changing the center.

For a fixed level above \(1/2\), positive limiting \(\eta_W\) reduces posterior probability below the nominal level. Below \(1/2\) the direction reverses, and at the median the leading discrepancy vanishes. Part (iii) also shows that two losses can be dependent through the same scale even if their conditional covariance vanishes. The added covariance matrix has rank at most \(p\), since it is the Gram matrix of the vectors \(D^{-1/2}\Omega^{1/2}g_{W_i}\).

\subsection{Which quadratic regions are most sensitive to scale uncertainty?}\label{sec:geometry}

Under the conditions of Theorem~\ref{thm:classification}(ii), at any fixed \(\gamma\ne1/2\) the absolute error in \eqref{eq:content} increases with \(\eta_W\) to first order. It vanishes precisely when \(\eta_W\pto0\), and the posterior probability tends to \(1/2\) if \(\eta_W\pto\infty\). Multiplying \(W\) by a positive constant preserves \(\eta_W\). We first optimize over all shapes with positive variance, and then ask when an optimizer satisfies (Q1).

For \(v_W\asymp D\), positivity of the derivatives and \(\sum_j\hat s_j\partial_jH_{\hat s}=C-C^2\) give \(\|g_W\|\lesssim\tr C\lesssim D\), so \(\eta_W=O_{P_f}(D/\nu)\). For \(W=I_n\), this order is attained if \(\tr(H^2)\asymp D\) and \(\tr(H-H^2)\asymp D\), by comparison of the fitted and unit-scale covariances on \(\mathcal S\). Smooth invertible reparametrization of the same criterion \(V_Y\) preserves \(e_W\) at a stationary point by the gradient and Hessian transformation rules.

For a symmetric matrix \(B\), write \(B_+\) for its positive part, obtained by replacing negative eigenvalues by zero. For \(u\in\R^p\) and symmetric \(A\) on \(\mathcal H\), define
\[
 B(u)=\sum_{j=1}^p(\Omega^{1/2}u)_j E_j,\qquad
 \mathcal L_0(A)=\Omega^{1/2}(\tr(AE_j))_{j=1}^p .
\]

\begin{proposition}[Largest variance ratio over quadratic regions]\label{prop:cone}
Fix \(Y\) and suppose \(r>0\).
\begin{enumerate}
\item[(i)] The largest variance ratio is
\begin{equation}\label{eq:cone}
 \eta_*=\sup_{0\preceq W\preceq I_n,\,v_W>0}\eta_W
 =\frac12\max_{\|u\|=1}\|B(u)_+\|_{\Frob}^2
 \le\lambda_{\max}(J_\Sigma).
\end{equation}
For a maximizing \(u_*\), take \(W\) proportional to \(C^{-1/2}B(u_*)_+C^{-1/2}\) on \(\mathcal H\) and zero on its orthogonal complement. In fact, \(\eta_*\ge\lambda_{\max}(J_\Sigma)/2\). The upper bound is the supremum of \(\|\mathcal L_0(A)\|^2/(2\|A\|_{\Frob}^2)\) over all nonzero symmetric \(A\). For one scale, \(\eta_*=\lambda_{\max}(J_\Sigma)\).
\item[(ii)] Assume \textup{(a.1)--(a.3)}, \(r=O(D)\) and \(\nu\asymp D\). Suppose that, with probability tending to one, both \(\eta_*\) and the smallest positive eigenvalue of \(C\) exceed a fixed positive constant. Then with probability tending to one a maximizing weight satisfies \(0\preceq W\preceq I_n\) and \(v_W\asymp D\). It satisfies \textup{(Q1)} for \(b_n=o(D)\).
\end{enumerate}
\end{proposition}
\begin{proof}
Cyclicity of trace gives \(\tr(A_WE_j)=g_{W,j}\). Every positive semidefinite \(A\ne0\) on \(\mathcal H\) is proportional to some \(A_W\), by rescaling \(C^{-1/2}AC^{-1/2}\). In the Frobenius inner product, \(\mathcal L_0^*u=B(u)\), so \(\mathcal L_0\mathcal L_0^*=2J_\Sigma\) by \eqref{eq:scoremat}. This proves the unrestricted formula. For the restricted one,
\[
 \max_{A\succeq0,\,\|A\|_{\Frob}\le1}\|\mathcal L_0(A)\|
 =\max_{\|u\|=1}\max_{A\succeq0,\,\|A\|_{\Frob}\le1}\tr(AB(u))
 =\max_{\|u\|=1}\|B(u)_+\|_{\Frob}.
\]
Indeed \(\tr(AB)\le\tr(AB_+)\le\|A\|_{\Frob}\|B_+\|_{\Frob}\), with equality at \(A=B_+/\|B_+\|_{\Frob}\) if \(B_+\ne0\), and at zero otherwise. The maximum is positive since \(\sum_j\hat s_jE_j=R_{\hat s}|_{\mathcal H}\) and \(\Omega\) is positive definite. If \(u\) is a unit eigenvector for \(\lambda_{\max}(J_\Sigma)\), then
\[
 \|B(u)_+\|_{\Frob}^2+\|B(-u)_+\|_{\Frob}^2
 =\|B(u)\|_{\Frob}^2=2\lambda_{\max}(J_\Sigma).
\]
Choosing the better of the two signs proves the lower bound. For \(p=1\) one sign gives \(B(u)\succeq0\), attaining the upper bound.

For (ii), \(0\preceq E_j\preceq\hat s_j^{-1}R_{\hat s}|_{\mathcal H}\) and \(\Omega\asymp\nu^{-1}I_p\) with probability tending to one by Proposition~\ref{prop:fit}. For a maximizing direction \(u_*\), put
\[
 A=\sqrt D\,\frac{B(u_*)_+}{\|B(u_*)_+\|_{\Frob}}.
\]
Since \(p\) is fixed, \(\sup_{\|u\|=1}\|B(u)\|_{\op}\lesssim\nu^{-1/2}\) on these events. Both \(\|B(u_*)_+\|_{\Frob}=\sqrt{2\eta_*}\) and \(\nu/D\) are bounded below, so \(\|A\|_{\op}\) is bounded. The lower eigenvalue bound on \(C\) permits rescaling \(C^{-1/2}AC^{-1/2}\) by a factor bounded away from zero and at most one to obtain \(W\preceq I_n\). Hence \(v_W\asymp D\).
\end{proof}

Since \(p\) is fixed, \(\lambda_{\max}(J_\Sigma)\) lies between \(\tr(J_\Sigma)/p\) and \(\tr(J_\Sigma)\). Consequently \(\eta_*\asymp r_{\rm res}/\nu\) with probability tending to one under (a.1)--(a.3). The same spectral ratio thus controls the worst variance distortion over all shapes and the joint transition in Theorem~\ref{thm:global}.

For one scale, \(E_1=R_{\hat s}|_{\mathcal H}/\hat s\) and \(C=\hat s K R_{\hat s}\). The maximizing weight is therefore proportional to the inverse of \(K\) on its range. It gives the largest weights to directions with the smallest positive prior variances. If those variances approach zero, normalization to \(W\preceq I_n\) can leave too little quadratic variation for (Q1). In that case the finite-dimensional optimization remains valid, but the normal approximation must be checked for the chosen weight.

\paragraph*{Two levels for a common Gaussian}
Subtracting two Gaussian loss quantiles eliminates their common trace term. Their spacing reveals whether the Gaussian captures the extra variance due to mixing.

\begin{proposition}[Limits of Gaussian calibration at two probability levels]\label{prop:twolevel}
Assume \textup{(a.1)--(a.3)}. Let \(0\preceq W\preceq I_n\) be possibly data dependent, with \(v_W\asymp D\) and \(\eta_W\ge c>0\) with probability tending to one. Suppose a single Gaussian \(\widetilde Q_Y=\N(\widetilde\mu,\widetilde C)\) satisfies
\[
 \begin{gathered}
 \|\widetilde\mu-\bar\mu\|_W=o_{P_f}(1),\qquad
 \tr(W\widetilde C)=O_{P_f}(D),\\
 \|W^{1/2}(\widetilde C-C)W^{1/2}\|_{\op}=o_{P_f}(1).
 \end{gathered}
\]
For fixed \(0<\gamma_1<\gamma_2<1\), let \(\widetilde q_i\) denote the \(\gamma_i\)-quantile of \(\|F-\widetilde\mu\|_W^2\) under \(\widetilde Q_Y\). Then
\[
 \max_{i=1,2}\left|\Pi_Y\{B_W(\widetilde\mu,\widetilde q_i)\}-\gamma_i\right|
 \quad\text{does not converge to zero in \(P_f\)-probability.}
\]
\end{proposition}
\begin{proof}
Set \(A=W^{1/2}CW^{1/2}\), \(\widetilde A=W^{1/2}\widetilde C W^{1/2}\) and \(z=z_{\gamma_2}-z_{\gamma_1}>0\). Since \(\tr C\lesssim D\),
\[
 |2\tr(\widetilde A^2)-v_W|
 \le 2\|\widetilde A-A\|_{\op}\tr(\widetilde A+A)=o_{P_f}(D).
\]
The Gaussian loss is a sum of independent \(\chi_1^2\) variables weighted by the eigenvalues of \(\widetilde A\). Its largest weight is \(O_{P_f}(1)\) and the sum of squared weights has order \(D\). The Lyapunov bound follows by bounding the sum of cubed weights by their maximum times the sum of squares. Normal approximation and subtraction therefore give
\[
 \widetilde q_2-\widetilde q_1=z\sqrt{v_W}+o_{P_f}(\sqrt D).
\]
Under \(\Pi_Y\), \(\E[\|F-\bar\mu\|_W^2\mid Y]=O_{P_f}(D)\) by Proposition~\ref{prop:scalelaplace} and \(\tr C\lesssim D\). Cauchy--Schwarz shows that replacing \(\bar\mu\) by \(\widetilde\mu\) changes the loss by \(o_{P_f}(\sqrt D)\) in posterior mean absolute error. Also \(\|g_W\|=O(D)\) by positivity and \(\sum_j\hat s_j\partial_j H_{\hat s}=C-C^2\), so \(e_W=O_{P_f}(D^2/\nu)=O_{P_f}(D)\). If both probabilities converged to their levels, Theorem~\ref{thm:classification}(i) and continuity of \(\Phi^{-1}\) would give
\[
 \widetilde q_2-\widetilde q_1=z\sqrt{v_W+e_W}+o_{P_f}(\sqrt D).
\]
The leading terms differ by at least \(z\sqrt{v_W}(\sqrt{1+c}-1)\) with probability tending to one, a contradiction.
\end{proof}

Proposition~\ref{prop:twolevel} concerns posterior probabilities for one weight and one Gaussian satisfying the stated restrictions. Theorem~\ref{thm:global}(iii) allows every Gaussian and optimizes over all Borel sets. The adjustment in \eqref{eq:correction} acts directly on quantile spacing and restores posterior probability. Section~\ref{sec:sampling} addresses the separate question of repeated-sampling coverage.

\paragraph*{Skewing and quadratic probabilities}
Let \(Q_0\) be symmetric about \(c\) and \(dQ_{\rm sk}=2w\,dQ_0\), where \(0\le w\le1\) is measurable and \(w(c+u)+w(c-u)=1\). Perturbation invariance (Azzalini and Regoli \cite{azzaliniregoli}) gives
\[
 Q_{\rm sk}\{B_W(c,a)\}=Q_0\{B_W(c,a)\}\qquad(W\succeq0,\ a\in\R).
\]
Indeed, reflection about \(c\) preserves the region and \(Q_0\). Averaging the two integrands replaces \(2w(x)\) by \(w(x)+w(2c-x)=1\).

For \(Q_0=Q_Y^{\mathrm{plug}}\) and \(c=\hat\mu\), let \(q_{\mathrm{sk},\gamma}\) be the \(\gamma\)-quantile of \(\|F-\hat\mu\|_W^2\) under \(Q_{\rm sk}\). Then \(B_{\mathrm{sk},\gamma}=B_W(\hat\mu,q_{\mathrm{sk},\gamma})\) coincides with \(B_{\mathrm{plug},\gamma}\). Under the conditions of Theorem~\ref{thm:classification}(ii), \eqref{eq:content} yields
\[
 \Pi_Y(B_{\mathrm{sk},\gamma})=\Pi_Y(B_{\mathrm{plug},\gamma})
 =\Phi\!\left(\frac{z_\gamma}{\sqrt{1+\eta_W}}\right)+o_{P_f}(1).
\]
Skewing the fixed base about \(\hat\mu\) leaves the calibration error unchanged. For \(e_W>0\), \eqref{eq:correction} raises the threshold for \(\gamma>1/2\) and lowers it for \(\gamma<1/2\). The adjustment vanishes at \(\gamma=1/2\) or when \(e_W=0\). Invariance need not hold for other centers or highest posterior density regions.

\subsection{Wasserstein distance and region probabilities}\label{sec:network}

Consider the single-group network in \eqref{eq:network-readout} with two prior eigenspaces. For probability laws \(P,Q\) with finite second moments, \(W_2(P,Q)\) denotes the infimum of \(\{\E\|X-X'\|^2\}^{1/2}\) over all couplings of \(X\sim P\) and \(X'\sim Q\).

\begin{corollary}[Wasserstein proximity and Gaussian separation]\label{cor:network}
Use the prior \eqref{eq:network-readout} with one group and the sampling model \(Y=f+\xi\), with \(f=0\) and \(\xi\sim\N(0,I_n)\). Suppose \(D\to\infty\), \(n=D+r_{\mathrm w}\), and
\[
 D\ll m\ll r_{\mathrm w}\ll D^2.
\]
The deterministic covariance \(K=\Psi\Psi^\top\) has \(D\) eigenvalues equal to one and \(r_{\mathrm w}\) eigenvalues equal to \(D/r_{\mathrm w}\). Then the following conclusions hold.
\begin{enumerate}
\item[(i)] The forward distribution at the design sites satisfies
\[
 W_2\{\law(F),\N(0,K)\}\le 2\sqrt{D/m}.
\]
\item[(ii)] For the posterior \(\Pi_Y=\law(F\mid Y)\),
\[
 W_2(\Pi_Y,Q_Y^{\mathrm{MM}})=O_{P_f}(\sqrt{D/m}),\qquad
 \inf_{Q\in\mathcal G_n}\TV(\Pi_Y,Q)\pto1 .
\]
Here the infimum is taken for each observed \(Y\).
\item[(iii)] Let \(B_{\mathrm{MM},\gamma}(W)\) denote the region computed from \(Q_Y^{\mathrm{MM}}\) with weight \(W\), at a fixed probability level \(\gamma\in(0,1)\). With \(C=H_{\hat s}\) and \(c_{\min}\) equal to the smallest eigenvalue of \(C\),
\[
 \Pi_Y\{B_{\mathrm{MM},\gamma}(I_n)\}\pto\gamma,\qquad
 \Pi_Y\{B_{\mathrm{MM},\gamma}(c_{\min}C^{-1})\}\pto\tfrac12 .
\]
\end{enumerate}
\end{corollary}

The proof is given in Appendix~\ref{app:proof-quadratic}.

\section{Frequentist coverage of credible regions}\label{sec:sampling}

We now evaluate \(P_f\{f\in B(Y)\}\) for the regions of Section~\ref{sec:conditional}. In this calculation \(f\) is fixed, and the fitted scale and the region vary with \(Y\). The leading coverage statistic depends on the sampling error of the estimated mean and on its dependence on the score for the covariance parameters.

For deterministic \(W\) and a fixed \(s\), the estimation error is \(H_sY-f=H_s\xi-R_sf\). Its weighted squared norm has frequentist risk
\[
 \E_f\|H_sY-f\|_W^2=\tr(WH_s^2)+f^\top R_sWR_sf.
\]
The centered squared error is
\begin{equation}\label{eq:centered-sampling-loss}
 U_f(s)=\xi^\top H_sWH_s\xi-\tr(WH_s^2)-2f^\top R_sWH_s\xi .
\end{equation}
The expectation of the quadratic loss \(\|F-H_sY\|_W^2\) under \(\Pi_{Y,s}\) is \(\tr(WH_s)\). Subtracting the frequentist risk of \(H_sY\) gives the difference
\begin{equation}\label{eq:sampling-margin}
 M_f(s)=\tr(WH_s)-\tr(WH_s^2)-f^\top R_sWR_sf,\qquad d_f=\nabla M_f(a).
\end{equation}
Thus \(f\in B_W(\hat\mu,t_W+\Delta q)\) if and only if \(U_f(\hat s)\le M_f(\hat s)+\Delta q\). To evaluate this event, expand both sides at the population minimizer \(a\). Define the centered sampling statistic \(T_f\) and the variance quantities \(v_a,e_a\) by
\begin{equation}\label{eq:sample-objects}
 \begin{gathered}
 T_f=U_f(a)-d_f^\top J_f^{-1}\{\nabla\ell_Y(a)-\E_f\nabla\ell_Y(a)\},\\
 v_a=2\tr(WH_aWH_a),\qquad
 g_a=\left.\nabla_s\tr(WH_s)\right|_{s=a},\qquad e_a=g_a^\top J_f^{-1}g_a .
 \end{gathered}
\end{equation}
The posterior quadratic-loss variance \(v_a\) is computed from the conditional posterior covariance \(H_a\). The sampling covariance of \(H_aY\) is \(H_a^2\) under \(P_f\), and this covariance enters the calculation of \(\Var_f(T_f)\). The curvature \(J_f\) in the expansion of the scale estimator and the sampling variance of the score need not agree under the fixed-mean sampling law. A corresponding distinction arises for likelihood-based procedures under misspecification \cite{kleijnvdv}.

\paragraph*{Conditions for repeated sampling}
Retain the model and complexity bound (a.1), the scale prior (a.2) and the interior minimum (a.3) preceding Theorem~\ref{thm:global}. Write \(\sigma_f^2=\Var_f(T_f)\).
\begin{enumerate}
\item[\textup{(F1)}] The weight \(W\) is deterministic, \(0\preceq W\preceq I_n\), and \(v_a\asymp D\), \(\sigma_f^2\asymp D\), with common positive lower and upper comparison constants over the means and weights considered.
\item[\textup{(Q2)}] As in Section~\ref{sec:conditional}, \(\gamma\in[\gamma_-,\gamma_+]\) for fixed \(0<\gamma_-<\gamma_+<1\).
\end{enumerate}
Condition (F1) allows the weight to vary with the design but excludes selection based on the responses. The lower bound on \(v_a\) ensures that the posterior quantile approximation applies at the fitted scale with high probability. The lower bound on \(\sigma_f^2\) ensures that errors of smaller order than \(\sqrt D\) in the coverage threshold have asymptotically negligible probability of changing the decision. The two variances may have different leading constants.

\begin{theorem}[Sampling distribution and coverage]\label{thm:sampling}
Let \textup{(a.1)--(a.3)} and \textup{(F1)} hold. For (ii)--(iii) also assume \textup{(Q2)}.
\begin{enumerate}
\item[(i)] The sampling distribution of \(T_f/\sigma_f\) converges to \(\N(0,1)\) in Kolmogorov distance.
\item[(ii)] For a region \(B(Y)\), let \(\mathbf1_{\{f\in B(Y)\}}\) be its coverage indicator. For each \(\gamma\in\mathcal I\), the coverage indicators agree with the indicators of the events below with \(P_f\)-probability \(1-o(1)\).
\begin{equation}\label{eq:coverage-thresholds}
 \begin{array}{ll}
 B_{\Pi,\gamma},\ B_{\mathrm{corr},\gamma}: & T_f\le M_f(a)+z_\gamma\sqrt{v_a+e_a},\\[2pt]
 B_{\mathrm{MM},\gamma},\ B_{\mathrm{plug},\gamma},\ B_{\mathrm{KS},\gamma}: & T_f\le M_f(a)+z_\gamma\sqrt{v_a}.
 \end{array}
\end{equation}
\item[(iii)] The indicators for the corrected and full posterior regions differ with probability \(o(1)\). For each Gaussian region, the probability that its indicator differs from that of the full posterior region and the absolute difference in the two coverage probabilities both equal
\begin{equation}\label{eq:gap}
 \left|\Phi\!\left(\frac{M_f(a)+z_\gamma\sqrt{v_a+e_a}}{\sigma_f}\right)
       -\Phi\!\left(\frac{M_f(a)+z_\gamma\sqrt{v_a}}{\sigma_f}\right)\right|+o(1).
\end{equation}
\end{enumerate}
The assertions are uniform in \(f,W,\gamma\) under the stated conditions.
\end{theorem}

The proof is given in Appendix~\ref{app:proof-coverage}.

\paragraph*{Agreement and nominal coverage}
Agreement of two inclusion decisions does not by itself imply nominal coverage. To identify when the coverage is nominal, write
\[
 C_{j,n}(\gamma)=P_f\{f\in B_{j,\gamma}\},\qquad
 \alpha_n=\frac{M_f(a)}{\sigma_f},\qquad
 \beta_n=\frac{\sqrt{v_a+e_a}}{\sigma_f},
 \qquad j\in\{\Pi,\mathrm{corr}\}.
\]
Here \(\alpha_n\) measures the difference between posterior expected loss and frequentist risk in sampling standard deviations. The ratio \(\beta_n\) compares the posterior and sampling standard deviations. Theorem~\ref{thm:sampling}(i)--(ii) and \eqref{eq:coverage-thresholds} give
\begin{equation}\label{eq:coverage-affine}
 C_{j,n}(\gamma)=\Phi(\alpha_n+\beta_n z_\gamma)+o(1)
\end{equation}
uniformly on each fixed interval \(\mathcal I\) satisfying \textup{(Q2)}.

\begin{corollary}[Nominal coverage at two levels]\label{cor:nominal}
Assume \textup{(a.1)--(a.3)} and \textup{(F1)}. Fix a sequence of pairs \((f,W)\), a procedure \(j\in\{\Pi,\mathrm{corr}\}\) and two levels \(0<\gamma_1<\gamma_2<1\). The following assertions are equivalent.
\begin{enumerate}
\item[(i)] \(C_{j,n}(\gamma_i)\to\gamma_i\) for \(i=1,2\).
\item[(ii)] \(M_f(a)/\sigma_f\to0\) and \((v_a+e_a)/\sigma_f^2\to1\).
\item[(iii)] For every fixed interval \(\mathcal I\) as in \textup{(Q2)},
\[
 \max_{\ell\in\{\Pi,\mathrm{corr}\}}\ \sup_{\gamma\in\mathcal I}
       |C_{\ell,n}(\gamma)-\gamma|\longrightarrow0 .
\]
\end{enumerate}
The equivalence also holds for uniform convergence over the admissible pairs \((f,W)\).
\end{corollary}
\begin{proof}
Suppose (i) holds. Choose \(\mathcal I\) containing both levels. By \eqref{eq:coverage-affine} and continuity of \(\Phi^{-1}\) at \(\gamma_i\),
\[
 \alpha_n+\beta_n z_{\gamma_i}=z_{\gamma_i}+o(1),\qquad i=1,2 .
\]
Subtracting gives \((\beta_n-1)(z_{\gamma_2}-z_{\gamma_1})=o(1)\). The quantiles are distinct, so \(\beta_n\to1\) and then \(\alpha_n\to0\). Conversely, (ii) implies \(\beta_n\to1\) by nonnegativity. Since \(\Phi\) has bounded derivative and \(z_\gamma\) is bounded on \(\mathcal I\), \eqref{eq:coverage-affine} gives (iii). This implies (i). The argument is uniform because the levels are fixed and the error in \eqref{eq:coverage-affine} is uniform in the pairs.
\end{proof}

A single level imposes only \(\alpha_n+(\beta_n-1)z_\gamma\to0\). Away from the median, errors in the margin and variance can offset one another. At the median, coverage gives no information about the variance ratio.

At levels above \(1/2\), the Gaussian threshold in \eqref{eq:coverage-thresholds} is at most the hierarchical threshold. Consequently the Gaussian regions can miss \(f\) in samples where the hierarchical region includes it. Equation~\eqref{eq:gap} quantifies how often this occurs. The uniform error in \eqref{eq:gap} concerns the probability of disagreement at each level. It does not bound the probability of disagreement at some level in \(\mathcal I\).

\section{Numerical comparisons of posterior approximations}\label{sec:numerics}
\paragraph*{Replicated variance components}
We analyze 144 reaction times on days 2--9 from 18 subjects in a sleep-restriction study \cite{lme4,belenky}. Removing the common intercept and slope leaves 34 level and trend contrasts. With independent lognormal scale priors and the residual standard deviation fixed at its estimate of \(25.53\) ms, total variation from the hierarchical posterior is \(0.149\) for plug-in, \(0.079\) for Kass--Steffey, \(0.075\) for moment matching and \(0.019\) for the log-scale Laplace mixture. The variance ratio \(\eta_W\) is \(0.0021\) for level and \(0.1142\) for trend. The nominal \(90\%\) moment-matched regions have posterior probabilities \(0.8999\) and \(0.8939\), respectively. Tables~\ref{tab:sleepstudy}--\ref{tab:sleepstudy-regions} compare both priors, including independent \(\chi^2_{34}/34\) scales.

\paragraph*{Simulation design}
We next vary width and sample size independently in a one-group network. We compare the exact network posterior with the posterior from the moment-matched prior \(Q_Y^{\mathrm{prior}}\), the plug-in Gaussian \(Q_Y^{\mathrm{plug}}\), the moment-matched posterior \(Q_Y^{\mathrm{MM}}\), and the log-scale Laplace mixture \(Q_Y^{\mathrm{Lap}}\). In each simulation design the data come from a fixed regression mean and the network weights are integrated through their scale distribution. For each simulated data vector the methods share the exact network posterior as the target. The Fourier experiment in Section~\ref{sec:numerical-fourier-network} investigates two noncommuting covariance components.

\subsection{Joint total variation across widths}\label{sec:numerical-tv}

Take \(K=n^{-1/2}I_n\) and \(f=0\). Here \(D\asymp\sqrt n\) and \(r_{\rm res}=n/(1+n^{-1/2})^2\). We cross sample sizes \(256\), \(1024\), and \(4096\) with widths \(256\), \(1024\), \(4096\), and \(16384\). At each \(n\), all widths use the same \(32\) independent data vectors. The network prior is given by \eqref{eq:network-readout}, for example with \(q_1=n\) and \(\Psi_1=n^{-1/4}I_n\). Conditional on \(Y\), rotations fixing \(Y\) reduce the total variation calculation to a bivariate integral. The exact scale posterior is integrated by one-dimensional quadrature as described in Appendix~\ref{app:width-numerics}.

\begin{figure}[!htbp]
\centering
\includegraphics[width=.94\linewidth]{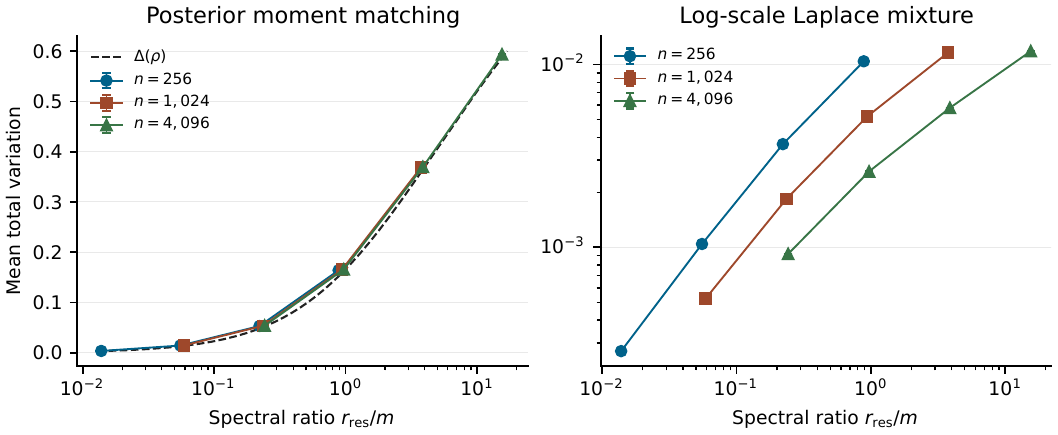}
\caption{Mean conditional total variation from the exact network posterior for \(K=n^{-1/2}I_n\). The horizontal coordinate is \(r_{\rm res}/m\). The dashed curve is \(\Delta(r_{\rm res}/m)\) from Theorem~\ref{thm:width}. Bars show \(1.96\) Monte Carlo standard errors based on 32 data vectors per sample size. Each group of four points uses the same data vectors across widths.}
\label{fig:width-transition}
\end{figure}

Figure~\ref{fig:width-transition} shows that at \(m=n\) the moment-matched posterior has mean total variation about \(0.16\) at all three sample sizes. At \(m=256\) the mean grows from about \(0.16\) to \(0.59\) as \(n\) increases from \(256\) to \(4{,}096\). For \(n=4{,}096\), increasing the width from \(256\) to \(16{,}384\) brings the mean down to about \(0.05\). The three Gaussian procedures give close distances in this weak-eigenvalue design. The log-scale mixture has mean error below \(0.012\) throughout the grid. Table~\ref{tab:width-tv} reports the distances and standard errors for all four procedures.

\subsection{Posterior probabilities and frequentist coverage across widths}\label{sec:numerical-coverage}

For the equal-eigenvalue network with one covariance scale, take \(K=0.25 I_n\) and fix a mean vector with squared norm \(0.25n+b\sqrt n\), where \(b=0.9167583082\). This choice maximizes the limiting coverage gap between the hierarchical and moment-matched regions over \(b\) at \(m/n\to0.25\) and level \(0.90\). We hold \(b\) fixed across widths. We cross \(n\in\{1024,4096\}\) with the same four widths as before, using \(512\) new independent data vectors per \(n\) shared across widths. At nominal level \(0.90\), we compute the Euclidean region of each approximate posterior, the exact network posterior region, and the adjusted region in \eqref{eq:correction}. We evaluate each region under the exact network posterior and record whether it contains the true mean.

\begin{table}[!htbp]
\centering\small
\caption{Frequentist coverage of nominal \(0.90\) Euclidean regions in the equal-eigenvalue network. Prior match uses a moment Gaussian before the update. Posterior match uses the two exact posterior moments. Adjusted uses the fitted center with the quantile in \eqref{eq:correction}. Exact denotes the network posterior region. Each entry uses 512 data vectors.}
\label{tab:width-coverage}
\begin{tabular}{@{}rrrrrrrr@{}}
\toprule
$n$ & $m$ & Prior match & Plug-in & Posterior match & Log-Laplace & Adjusted & Exact \\
\midrule
1,024 & 256 & 0.092 & 0.289 & 0.285 & 0.721 & 0.688 & 0.691 \\
1,024 & 1,024 & 0.092 & 0.141 & 0.141 & 0.293 & 0.273 & 0.275 \\
1,024 & 4,096 & 0.092 & 0.105 & 0.105 & 0.129 & 0.127 & 0.127 \\
1,024 & 16,384 & 0.092 & 0.096 & 0.096 & 0.104 & 0.104 & 0.104 \\
4,096 & 256 & 0.098 & 0.512 & 0.506 & 0.906 & 0.889 & 0.887 \\
4,096 & 1,024 & 0.098 & 0.299 & 0.299 & 0.717 & 0.707 & 0.707 \\
4,096 & 4,096 & 0.098 & 0.148 & 0.148 & 0.312 & 0.305 & 0.305 \\
4,096 & 16,384 & 0.098 & 0.104 & 0.104 & 0.148 & 0.148 & 0.148 \\
\bottomrule
\end{tabular}

\end{table}

At \(n=4{,}096\) and \(m=1{,}024\), the moment-matched region has mean posterior probability \(0.767\) (limit \(0.763\)) and frequentist coverage \(0.299\), compared with \(0.707\) coverage for the exact region. Matching the prior before updating gives probability \(0.708\) and coverage \(0.098\). The adjusted and exact regions agree on inclusion of \(f\) for all \(512\) samples. Across the four widths at \(n=4{,}096\), the adjusted region has mean posterior probability \(0.899\)--\(0.901\), while exact coverage ranges from \(0.148\) to \(0.887\). Tables~\ref{tab:width-prob} and~\ref{tab:width-disagree} give posterior probabilities and paired disagreement rates for all configurations.

For the same local mean and \(m/n\to0.25\), limiting coverage is \(0.289\) for moment matching and \(0.711\) for both exact and adjusted regions. The adjustment recovers hierarchical coverage, which remains below the nominal \(0.90\).

\paragraph*{A fixed lognormal hyperprior}
Keep \(K=0.25 I_n\), \(W=I_n\) and \(\|f\|^2=0.25n+b\sqrt n\), and replace the network scale by a fixed hyperprior \(\log S\sim\N(0,1)\). Proposition~\ref{prop:flat}(ii) gives limiting frequentist coverage of \(0.622\) for posterior moment matching and \(0.900\) for both the hierarchical and corrected regions at level \(0.90\). Here the correction restores nominal coverage for every fixed \(b\), without optimizing the local mean parameter. Table~\ref{tab:supp-fixed} reports the finite-sample results for \(b=0\).

\paragraph*{Sensitivity to the regression mean}
Table~\ref{tab:local-gap} shows how coverage varies with \(b\) in the network with \(m/n\to0.25\). At \(b=0\) both regions exceed nominal coverage, with a gap of about 7 percentage points. At \(b=1\) both fall below nominal coverage and the gap exceeds 41 points. Thus the discrepancy depends on the regression mean even when the limiting posterior probability of the Gaussian region stays at \(0.763\). Proposition~\ref{prop:flat}(ii) gives these limits.

\begin{table}[!htbp]
\centering\small
\caption{Limiting frequentist coverage at level \(0.90\) for \(K=0.25 I_n\), \(m/n\to0.25\) and \(\|f\|^2=0.25n+b\sqrt n\). Hierarchical and adjusted regions have the same limit. The last column gives hierarchical coverage minus Gaussian coverage, computed before rounding. The maximum occurs at \(b_*\simeq0.9167583\).}
\label{tab:local-gap}
\begin{tabular}{@{}lrrr@{}}
\toprule
\(b\) & Posterior moment match & Hierarchical & Difference \\
\midrule
0 & 0.920 & 0.994 & 0.074 \\
0.5 & 0.632 & 0.926 & 0.295 \\
\(b_*\) & 0.289 & 0.711 & 0.422 \\
1 & 0.231 & 0.647 & 0.416 \\
1.5 & 0.035 & 0.244 & 0.209 \\
\bottomrule
\end{tabular}
\end{table}

\subsection{Two-group Fourier networks and region geometry}\label{sec:numerical-fourier-network}

We also use the bivariate Fourier network in Section~\ref{sec:multiscale}. There are four frequency bands, two independent groups of hidden units, and \(m/D=1/8\) within each group. For the prescribed population scales \(a=(1.12,1.08)^\top\), the stationarity equation gives \(\delta=(0.589974,0.260641)^\top\), and the eigenvalues of \(J_f/D\) are \(0.062409\) and \(0.083949\). The smaller eigenvalue of the scale contribution to the covariance of the two broad losses accounts for \(4.2\%\) of its trace. The two groups therefore contribute in two distinct directions.

\begin{figure}[!htbp]
\centering
\includegraphics[width=.82\linewidth]{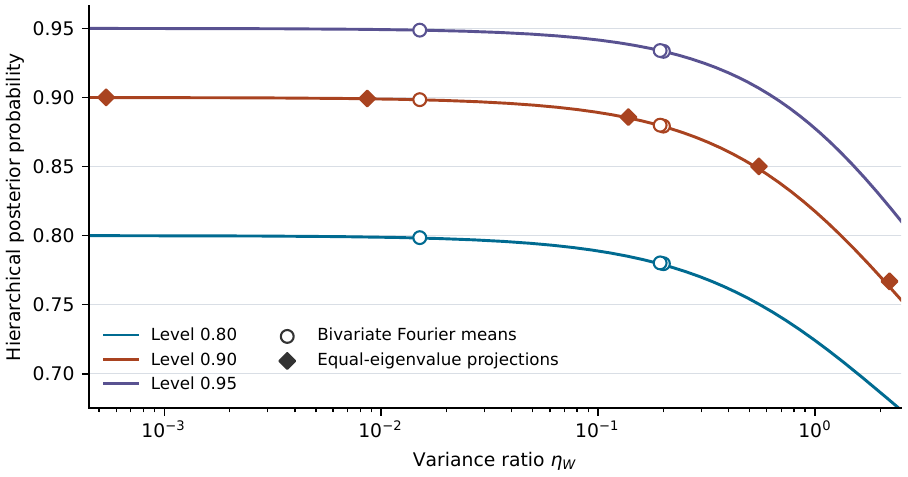}
\caption{Posterior probability of the moment-matched Gaussian region as a function of \(\eta_W\). Curves give \(\Phi(z_\gamma/\sqrt{1+\eta_W})\). Circles average \(1{,}024\) data vectors per weight in the two-group Fourier network with \(J=2{,}048\) frequencies. Diamonds at level \(0.90\) use projections of ranks \(1,16,256,1{,}024,4{,}096\) in the equal-eigenvalue network. The ranks \(1\) and \(16\) are finite-rank comparisons outside the growing-variance hypothesis of Theorem~\ref{thm:classification}.}
\label{fig:content}
\end{figure}

At \(J=2{,}048\) and level \(0.90\), the mean network posterior probabilities for the two broad Gaussian regions are \(0.8792\) and \(0.8799\). For the weight restricted to the first \(J/32\) frequencies the mean is \(0.8984\). The adjusted region and the exact network region give the same coverage indicators for both broad weights over the \(1{,}024\) data vectors. The moment-matched Gaussian region disagrees with the exact region in \(20\) and \(23\) draws, respectively. Figure~\ref{fig:content} shows how these comparisons change with the weight and the level. The other ranks and the integration checks are given in \suppsec{app:numerical-fourier}. A fixed-hyperprior comparison and the reaction-time illustration are reported in \suppsec{app:numerical-fixed} and \suppsec{app:numerical-sleep}.
\FloatBarrier
\section{Discussion}\label{sec:discussion}
Theorem~\ref{thm:global} gives the same transition for moment matching and the Kass--Steffey approximation. When both fail for joint probabilities, the log-scale Laplace mixture remains accurate. For \(o(\nu)\) linear summaries, Corollary~\ref{cor:projections} still justifies moment matching.

A possible combination with skew-symmetric approximation is to approximate the low-dimensional posterior of the log scales and then retain the conditional Gaussian mixture. The total variation contraction used in Proposition~\ref{prop:approximations} bounds the induced error for \(F\) by the error in the scale approximation. Obtaining an improved rate from the methods in \cite{durante2024skewed,pozza2026skew} would require verifying their additional regularity conditions for this scale posterior.

For a quadratic region, \(\eta_W\) measures sensitivity to scale uncertainty. Proposition~\ref{prop:cone} identifies the most sensitive weights. The adjustment in \eqref{eq:correction} restores posterior probability, while nominal frequentist coverage at two levels requires the two additional conditions of Corollary~\ref{cor:nominal}.

The theory requires a fixed number of scales and an interior population minimum. In the Sobolev example with a fixed lognormal prior, every population minimizer is positive for finite \(n\) and approaches zero as \(n\) grows (Proposition~\ref{prop:sobolev}(i)). A boundary analysis would have to account for the distance to zero relative to posterior scale fluctuations. Random covariance eigenspaces in nonlinear feature models present a separate problem.

\begin{acks}[Acknowledgments]
Emilio Porcu and Antonello Maruotti are also affiliated with the Center for Biotechnology, Khalifa University. Antonello Maruotti is also affiliated with the Department of GEPLI, LUMSA University. Marcos L\'opez de Prado is also affiliated with the Strategy and Planning Department, Abu Dhabi Investment Authority.
\end{acks}

\section*{Software and data}
The repository contains the simulation scripts, data and instructions for reproducing the numerical results. See \cite{paperreproduction}.

\section*{Statement on AI use}
ChatGPT was used to assist with the writing of the manuscript, proof verification, and coding.

\begin{appendix}
\numberwithin{table}{section}
\section{Supporting results for the total variation comparison}\label{app:joint-tools}
The first lemma supplies bounds on the derivatives of the conditional Gaussian mean and covariance. The second justifies the passage from weak convergence of likelihood ratios to convergence of expected absolute differences in the proof of Theorem~\ref{thm:global}.
\begin{lemma}[Bounds for derivatives after standardization]\label{lem:relative}
Under the hypotheses of Proposition~\ref{prop:fit}, restrict the matrices to \(\mathcal H\), let \(R_0=R_{\hat s}|_{\mathcal H}\), and extend products by zero when applied to \(Y\). For \(k=1,2\), \(\partial^k\) denotes any mixed derivative of order \(k\). Uniformly in \(s\in\mathcal S\),
\begin{align}
 \|C^{-1/2}(\partial^k H_s)C^{-1/2}\|_{\op}&\lesssim1,&
 \|C^{-1/2}(\partial^k H_s)C^{-1/2}\|_{\Frob}&\lesssim\sqrt{r_{\rm res}},\label{eq:relative}\\
 \|C^{-1/2}(\partial^k H_s)Y\|&=O_{P_f}(\sqrt D), && k=1,2 .
 \notag
\end{align}
In addition,
\begin{equation}\label{eq:E-sum}
 0\preceq E_j\preceq\hat s_j^{-1}R_0,\qquad
 \sum_j\hat s_jE_j=R_0,\qquad
 \sum_j\|E_j\|_{\Frob}^2\asymp r_{\rm res}.
\end{equation}
All bounds are uniform.
\end{lemma}
\begin{proof}
\textit{Bounds on the standardized derivatives.} Work on \(\mathcal H\), so \(C=I_{\mathcal H}-R_0\) is positive definite and commutes with \(R_0\). Set \(K_j^0=R_0^{1/2}K_jR_0^{1/2}\). Since \(\sum_j\hat s_j K_j^0=C\), \(T_j=C^{-1/2}K_j^0 C^{-1/2}\) has bounded norm. For \(s\in\mathcal S\), write
\[
 B_s=\sum_j(s_j-\hat s_j)T_j,\qquad
 J_s=\left(I+C^{1/2}B_s C^{1/2}\right)^{-1},\qquad
 R_s=R_0^{1/2}J_sR_0^{1/2}.
\]
Both \(B_s\) and \(J_s\) are bounded, the latter by comparability of \(I+K_s\) and \(I+K_{\hat s}\). The identity
\[
 C^{-1/2}J_sC^{1/2}=I-B_s C^{1/2}J_s C^{1/2}
\]
and its transpose give uniform bounds on the conjugated resolvents. For a fixed ordering, the product in \eqref{eq:ordered} is
\[
 R_0^{1/2}J_s K_{j_1}^0 J_s\cdots K_{j_k}^0 J_s R_0^{1/2}.
\]
Upon multiplication by \(C^{-1/2}\) on both sides, \(R_0^{1/2}\) commutes with the adjacent \(C^{-1/2}\). Substituting \(K_j^0=C^{1/2}T_jC^{1/2}\) leaves the two conjugated inverses at the ends and bounded factors \(C^{1/2}J_sC^{1/2}\) between the \(T_j\). Each term therefore has the form \(R_0^{1/2}BR_0^{1/2}\), where \(\|B\|_{\op}\lesssim1\). Its operator norm is bounded and its Frobenius norm is at most \(\|B\|_{\op}\sqrt{\tr R_0^2}\). Since \(R_0\asymp R|_{\mathcal H}\), this gives the two matrix bounds in \eqref{eq:relative}. For the Frobenius norm inequality, take an eigenbasis of \(R_0\), with eigenvalues \(r_i\). The squared norm is \(\sum_{ij} r_i r_j|B_{ij}|^2\). Bound \(r_i r_j\) by \((r_i^2+r_j^2)/2\) and use that every row and column has squared norm at most \(\|B\|_{\op}^2\). For the mean derivative, first do the same factorization around \(\mathbf1\). At the right end of the product Lemma~\ref{lem:box} bounds \(\|H^{1/2}J_s^0R^{1/2}Y\|\) by \(O_{P_f}(\sqrt D)\). The left normalization \(H^{-1/2}\) can be replaced by \(C^{-1/2}\), since \(C\asymp H\) on \(\mathcal H\).

\textit{Bounds at \(\hat s\).} Since \(\partial_jH_{\hat s}=R_0K_jR_0\), the sum \(\sum_j\hat s_j\partial_jH_{\hat s}\) equals \(R_0 C\). Multiplying by \(C^{-1/2}\) on both sides gives \(\sum_j\hat s_jE_j=R_0\). As each summand is positive semidefinite, \(0\preceq E_j\preceq \hat s_j^{-1}R_0\). The upper Frobenius bound follows by eigenvalue monotonicity. For the lower bound, use \(\|R_0\|_{\Frob}\le\sum_j\hat s_j\|E_j\|_{\Frob}\), with fixed \(p\) and bounded \(\hat s\).

\textit{Control outside \(\mathcal S\).} For \(s\notin\mathcal S\), \(H_s\preceq(1+c^{-1}\|s\|)C\), where \(c\) is a lower bound for the fitted scales. This follows from the comparison of \(K_s\) to \(K_{\hat s}\), monotonicity, and scalar rescaling of \(H_s\). Thus the standardized covariance norm outside \(\mathcal S\) is bounded by a constant times \((1+\|s\|)\sqrt n\) in Frobenius norm or \(1+\|s\|\) in operator norm. The norm of the standardized mean outside \(\mathcal S\) is bounded by a constant times \((1+\|s\|)\|Y\|\), by factoring \(C^{-1/2}H_sY=(C^{-1/2}H_sC^{-1/2})C^{1/2}Y\). These bounds and \eqref{eq:tail} bound the contributions of \(S\notin\mathcal S\) to the corresponding posterior moments.
\end{proof}

\begin{lemma}[Convergence of expected absolute differences]\label{lem:ratio}
Suppose nonnegative random pairs \((L_{1,n},L_{2,n})\) converge in distribution to \((L_1,L_2)\) and \(\E L_{j,n}\to\E L_j<\infty\) for \(j=1,2\). Then \(\E|L_{1,n}-L_{2,n}|\to \E|L_1-L_2|\).
\end{lemma}
\begin{proof}
For either coordinate \(Z_n\), the expectations of \(Z_n\wedge a\) converge for each \(a>0\) by bounded continuity. Subtracting them from the full expectations gives convergence of \(\E(Z_n-a)_+\). The latter tends to zero as \(a\to\infty\) after the limit in \(n\). The inequality \(Z_n\mathbf1_{\{Z_n>2a\}}\le2(Z_n-a)_+\) and integrability of the finitely many initial terms give uniform integrability. The sum of the two coordinates is uniformly integrable. Apply weak convergence to the bounded truncations of the absolute difference, using that sum to control their tails.
\end{proof}

\section{Further examples}\label{sec:examples}
\subsection{A network with equal nonzero prior eigenvalues}\label{sec:flat-example}

For a covariance with a single positive eigenvalue of growing multiplicity, all the posterior variances on \(\mathcal H\) respond to the same parameter. This model gives explicit comparisons of projections, total variation, and coverage.

\begin{proposition}[Projection and coverage limits]\label{prop:flat}
Suppose the following conditions hold.
\begin{enumerate}
 \item[\textup{(b.1)}] \(K=\lambda P_{\mathcal H}\) with \(\lambda>0\) fixed,
 \(r=\dim\mathcal H\to\infty\), \(D=r\), and \(\log n=o(r)\).
 \item[\textup{(b.2)}] \(f\in\mathcal H\) with \(\|f\|^2=r\lambda+b\sqrt r\) for fixed \(b\in\R\).
 \item[\textup{(b.3)}] \(S\sim\chi_m^2/m\), \(m/r\to\kappa\in(0,\infty)\), and
 the probability level \(\gamma\in(0,1)\) is fixed.
\end{enumerate}
Set \(h=\lambda/(1+\lambda)\), \(q=1-h\), \(\tau=q^2/(\kappa+h^2)\), and \(\jmath=2hq/(\kappa+h^2)\).
\begin{enumerate}
\item[(i)] The scalar projections of \(\Pi_Y\) and \(Q_Y^{\mathrm{MM}}\) differ by \(o_{P_f}(1)\) in Kolmogorov distance uniformly over unit directions in \(\mathcal H\). For orthogonal projections \(W\) onto subspaces of \(\mathcal H\) of rank \(k\to\infty\), \(\eta_W=(k/r)\tau+o_{P_f}(1)\) uniformly, including weights selected from the data.
\item[(ii)] For \(W=P_{\mathcal H}\), put \(c=h^2q^2/(\kappa+h^2)\), \(\beta_0=q^2-c\), and \(\sigma_0^2=2(h^2-c)^2+4\lambda(hq+c)^2\). The limits of the frequentist coverage probabilities of \(B_{\mathrm{MM},\gamma}\) and \(B_{\Pi,\gamma}\) are respectively
\[
 \Phi\left(\frac{-b\beta_0+z_\gamma\sqrt{2h^2}}{\sigma_0}\right),
 \qquad
 \Phi\left(\frac{-b\beta_0+z_\gamma\sqrt{2h^2(1+\tau)}}{\sigma_0}\right).
\]
The corrected region has the latter limit and its coverage indicator agrees with that of \(B_{\Pi,\gamma}\) with probability tending to one.
\item[(iii)] Consider the mean and covariance scores \((U,V)\) of Section~\ref{sec:global}. After scaling them by their limiting standard deviations under \(Q_Y^{\mathrm{MM}}\), their posterior distributions converge weakly in \(P_f\)-probability to centered Gaussians. The limiting covariance under \(\Pi_Y\) is
\(\left(\begin{smallmatrix}1&\sqrt{\jmath\tau/(1+\jmath)}\\
 \sqrt{\jmath\tau/(1+\jmath)}&1+\tau\end{smallmatrix}\right)\), and under \(Q_Y^{\mathrm{MM}}\) it is \(I_2\).
\end{enumerate}
Under (b.1)--(b.2) and the fixed prior \(\log S\sim\N(0,1)\), the same conclusions hold with \(\kappa=0\) at each fixed level \(\gamma\in(0,1)\).
\end{proposition}
\begin{proof}
\textit{1. Expansion of the covariance scale estimator.}
In this proof \(Y\) and \(\xi\) denote their projections onto \(\mathcal H\). The orthogonal complement adds a term independent of \(s\) to the marginal log-likelihood. Write \(h_s=s\lambda/(1+s\lambda)\). Up to an additive constant independent of \(s\), the negative marginal log-likelihood is
\[
   -\ell_Y(s)=\tfrac12\{r\log(1+s\lambda)+\|Y\|^2/(1+s\lambda)\}.
\]
The derivative \(V_f'(s)/r\) of the expected negative log posterior converges locally uniformly, with its derivative, to
\[
 (s-1)\left\{\frac{\kappa}{2s}+\frac{\lambda^2}{2(1+s\lambda)^2}\right\}.
\]
For a fixed lognormal hyperprior, \(U_n'(s)/r\) tends to zero. The limit gives the population separation in (a.3) and \(V_f''(1)/r\to(\kappa+h^2)/2\). Condition (a.1) follows from the equal nonzero eigenvalues and stated norm of \(f\). The concentrating prior yields (a.2) with a sufficiently large compact rectangle. For the fixed prior, the \(r\) coordinates in \(\mathcal H\) form one group of univariate observations, with average squared mean tending to \(\lambda\). Apply Proposition~\ref{prop:groups} to this group, since terms independent of \(s\) cancel in \eqref{eq:fixed-gap}. The dimension condition \(\log n=o(r)\) also gives the required log growth on the original observation space. \par Putting \(Z_r=(\|\xi\|^2-r)/\sqrt r\) and \(A_r=f^\top\xi/\sqrt r\), we have
\(\|Y\|^2=r(1+\lambda)+\sqrt r(b+Z_r+2A_r)\).
Projection onto the span of \(f\) gives the joint limit of \(Z_r,A_r\) as independent normals of variances \(2,\lambda\), since the one projected square contributes \(o_{P_f}(1)\) to \(Z_r\). At \(s=1\), the marginal log-likelihood score equals \(hq\sqrt r(b+Z_r+2A_r)/2\). Both choices of hyperprior satisfy \(U_n'(1)=0\), so \(V_Y'(1)\) is the negative of this score and \(V_f'(1)=-bhq\sqrt r/2\). Taylor expansion at one and Proposition~\ref{prop:fit} yield
\[
 \begin{aligned}
  a&=1+\frac{bhq}{(\kappa+h^2)\sqrt r}+o(r^{-1/2}),\\
  \hat s&=1+\frac{(b+Z_r+2A_r)hq}{(\kappa+h^2)\sqrt r}
                       +o_{P_f}(r^{-1/2}),\\
  J_Y/r&\pto(\kappa+h^2)/2 .
 \end{aligned}
\]

\textit{2. Linear projections and proof of (i).}
Since \(\nu\) has order \(r\), Corollary~\ref{cor:projections} with \(k_n=1\) bounds the total variation error for scalar projections by \(O_{P_f}(r^{-1/2})\), uniformly over unit directions. The same bound holds for Kolmogorov distance because each half-line is a Borel set.

For a rank-\(k\) projection onto a subspace of \(\mathcal H\), \(t_W=kh_{\hat s}, v_W=2kh_{\hat s}^2\), and \(g_W=kh'_{\hat s}\). Hence
\[
 \eta_W=\frac{k}{r}\frac{r}{2J_Y}\left(\frac{1-h_{\hat s}}{\hat s}\right)^2.
\]
The multiplier tends to \(\tau\) and \(k/r\le1\), so the remainder is uniform. If \(k/r\to0\) and \(k\to\infty\), Theorem~\ref{thm:classification} therefore gives asymptotically nominal posterior probability for these regions. An ambient projection entirely in the null space has zero posterior variance and an undefined variance ratio.

\textit{3. Sampling expansion and proof of (ii).}
For \(W=P_{\mathcal H}\),
\(M_f(s)=r(h_s-h_s^2)-(1-h_s)^2\|f\|^2\).
At one, \(M_f(1)=-bq^2\sqrt r\), \(M_f'(1)/r\to hq\), and \(U_f(1)=\sqrt r(h^2 Z_r-2hqA_r)\) by \eqref{eq:centered-sampling-loss}. Inserting the expansion for \(a-1\) yields \(M_f(a)/\sqrt r=-b\beta_0+o(1)\). The first-order contribution of \(\hat s-a\) to \(M_f(\hat s)\) is \(c(Z_r+2A_r)\sqrt r\). This term is subtracted from \(U_f(a)\) in the centered statistic \(T_f\). Hence
\[
      T_f/\sqrt r=(h^2-c)Z_r-2(hq+c)A_r+o_{P_f}(1).
\]
Its limiting variance is \(\sigma_0^2>0\). The same limit for \(\sigma_f^2/r\) follows from \eqref{eq:sampling-coefficients}, whose coefficients in this scalar model converge to those of the displayed form. Direct substitution gives \(v_a/r\to2h^2\) and \(e_a/v_a\to\tau\). Theorem~\ref{thm:sampling} now gives both limits and the assertion on equality of coverage indicators.

\textit{4. Joint score distribution and proof of (iii).}
Here \(M=h'_{\hat s}Y\), \(E_1=(h'_{\hat s}/h_{\hat s})I_{\mathcal H}\), and \(\|Y\|^2/r\pto1+\lambda\). Substitution in \eqref{eq:scoremat} gives \(J_\mu\pto\jmath\) and \(J_\Sigma\pto\tau\), so the finite-ratio calculation in Theorem~\ref{thm:global} applies. Under \(Q_Y^{\mathrm{MM}}\) the two marginal variances before standardization are \(\jmath+\jmath^2\) and \(\tau\). Inserting the two information limits in \eqref{eq:raw-score-laws}, and dividing by these marginal standard deviations, gives the stated covariance matrices.
\end{proof}

\paragraph*{Choice of the local mean in Table~\ref{tab:local-gap}}
For \(\kappa>0\) and \(\gamma>1/2\), write \(u=z_\gamma\sqrt{2h^2}\) and \(v=u\sqrt{1+\tau}\). Then \(v>u\) and \(\beta_0=q^2\kappa/(\kappa+h^2)>0\). By Proposition~\ref{prop:flat}(ii) the difference in limiting coverage is
\[
 G(b)=\Phi((v-b\beta_0)/\sigma_0)-\Phi((u-b\beta_0)/\sigma_0).
\]
This is the standard normal probability of an interval of fixed length \((v-u)/\sigma_0\). Symmetry and strict decrease of the density on the positive half-line give a unique maximum when the midpoint is zero. Hence
\[
 b_*=\frac{u+v}{2\beta_0},\qquad G(b_*)=2\Phi((v-u)/(2\sigma_0))-1.
\]
At \(\lambda=\kappa=0.25\) and \(\gamma=0.90\), these values are \(0.9167583082\) and \(0.422200\) to the precision shown. The optimization is over \(b\) alone. For the other width ratios in Section~\ref{sec:numerical-coverage} we use the same mean specification.

\paragraph*{Numerical limits} For \(\lambda=\kappa=0.25\), \(\tau=0.64/0.29\), and the \(Q_Y^{\mathrm{MM}}\) credible region at level \(0.90\) has limiting posterior probability under \(\Pi_Y\) given by \(\Phi\{z_{0.90}/\sqrt{1+\tau}\}=0.763\) to three decimals. At \(b=0.9167583\) the two coverage limits are \(0.289\) and \(0.711\). The limiting posterior correlation of the two standardized scores is \(0.601\). \suppsec{app:numerical-tv} compares the corresponding limits with the finite-dimensional posterior distances. To compute their TV comparison, let \(a_1,a_2\) be the eigenvalues of the limiting covariance of the standardized scores under \(\Pi_Y\) in part (iii). Relative to independent standard normal coordinates \(x_1,x_2\), the log density ratio is
\[
 \log \rho(x)=-\tfrac12\log(a_1a_2)
            +\tfrac12\{(1-a_1^{-1})x_1^2+(1-a_2^{-1})x_2^2\}.
\]
The TV distance equals the difference of probabilities of \(\{\rho(x)>1\}\) under the two Gaussian laws, obtained by one-dimensional integration after conditioning on \(x_1\). This gives \(0.322\). For the covariance score alone, compare variances \(1\) and \(s_0^2=1+\tau\). The Gaussian densities cross at \(|x|=u_0=\{s_0^2\log(s_0^2)/(s_0^2-1)\}^{1/2}\), and the distance is \(2\{\Phi(u_0)-\Phi(u_0/s_0)\}=0.274\). 
\paragraph*{Nominal coverage under the fixed prior}
For \(\kappa=0\), \(c=q^2\), \(\beta_0=0\) and \(\tau=q^2/h^2\). Since \(h+q=1\) and \(\lambda=h/q\),
\[
 \sigma_0^2=2(h-q)^2+4hq=2(h^2+q^2)=2h^2(1+\tau).
\]
By Step 3 of the proof of Proposition~\ref{prop:flat}, \(M_f(a)/\sigma_f\to0\) for every fixed \(b\) and \((v_a+e_a)/\sigma_f^2\to1\). Thus Corollary~\ref{cor:nominal} applies to both the hierarchical and corrected regions. For posterior moment matching the variance ratio is instead \(v_a/\sigma_f^2\to1/(1+\tau)\). At \(\lambda=0.25\) we have \(h=0.2\), \(q=0.8\), \(\tau=16\) and \(\sigma_0^2=1.36\). The limiting coverage at level \(0.90\) is therefore \(\Phi(z_{0.90}/\sqrt{17})\simeq0.6220\) for posterior moment matching and \(0.9000\) for the other two regions, as in Table~\ref{tab:supp-fixed}.

\subsection{A two-group network for bivariate periodic regression}\label{sec:multiscale}

Consider two responses observed at \(N\) equally spaced sites on a periodic grid, with \(n=2N\). Retain the sine and cosine terms of the first \(J\) positive frequencies, where \(J\) is even, \(N>2J\) and \(\log N=o(J)\). In the orthonormal real Fourier basis, the observation errors are independent standard normals. The mean vector and the prior covariance are zero on the coordinates outside the retained frequencies. Each retained frequency \(j\) contains two bivariate observations. In both blocks at frequency \(j\) use \(K_{i,j}=\omega_i(j/J)Q_i\) for \(i=1,2\), with positive definite, linearly independent, noncommuting \(Q_i\) and bounded positive weight functions bounded away from zero. Write \(K_{s,j}=\sum_i s_iK_{i,j}\) and \(R_{s,j}=(I_2+K_{s,j})^{-1}\). This is a linear model of coregionalization \cite{alvarez}. Nonproportional \(\omega_i\) produce distinct spatial covariance kernels. For the network \eqref{eq:network-readout}, use two independent groups, each of width \(m\). Index the feature rows by site and response index, and let \(\Psi_i\) be a factor of the \(i\)th covariance component. In the Fourier basis these factors can be constructed by taking the two copies of \(\{\omega_i(j/J)Q_i\}^{1/2}\) at each frequency \(j\), with zero rows in the remaining frequencies, and then transforming back to the observed coordinates. Equation~\eqref{eq:network-scale} gives the two independent covariance scales. The covariance range has dimension \(r=4J\), and we set \(D=4J\). The commutator \(K_1K_2-K_2K_1\) is a direct sum of positive scalar multiples of \([Q_1,Q_2]\). For noncommuting symmetric \(2\times2\) matrices this commutator has rank two. Thus it has rank of order \(D\).

\begin{proposition}[Population minimum and joint covariance of the losses]\label{prop:fourier}
Use independent \(\chi_m^2/m\) priors with \(m\asymp D\). For \(a\) in a fixed compact subset of \((0,\infty)^2\), choose the sine and cosine mean vectors at each frequency so that their outer products sum to \(2(K_{a,j}+\Delta_j)\), where
\[
 \Delta_j=0\quad(j\le J/2),\qquad
 \Delta_j=\sum_{i=1}^2\delta_iK_{i,j}\quad(j>J/2)
\]
and \(\delta=(\delta_1,\delta_2)^\top\) is fixed and positive. Let
\[
 [G_{\mathrm{up}}(a)]_{ik}=\sum_{j>J/2}\tr(R_{a,j}K_{i,j}R_{a,j}K_{k,j}).
\]
\begin{enumerate}
\item[(i)] If \(G_{\mathrm{up}}(a)\delta=(m/2)(\mathbf1-a^{-1})\), with componentwise reciprocal \(a^{-1}\), then (a.1)--(a.3) hold for a sufficiently large compact rectangle containing \(a\) in its interior, with \(a\) the population minimizer. For sufficiently small fixed positive \(\delta\), this equation has a solution \(a\) near \(\mathbf1\).
\item[(ii)] Assume the stationarity equation in \textup{(i)} holds. For weights \(W_i\) with blocks \(R_{a,j}^{-1}Q_iR_{a,j}^{-1}\) in both real lower-half coefficients and zero elsewhere, \(M_f(a)=0\), \(v_a\asymp D\), and \(\sigma_f^2\asymp D\) for both. Scalar rescaling of each weight to meet (F1) does not affect these orders or the variance ratio \(\eta_W\). The \(2\times2\) matrix of additional covariance terms \(g_{W_i}^\top\Omega g_{W_j}/D\) in \eqref{eq:joint} has both eigenvalues bounded away from zero in probability. \item[(iii)] Under the same stationarity equation, if a weight from \textup{(ii)} is restricted to \(k\) of the lower-half frequencies, \(e_W\asymp k^2/m\) and \(v_W\asymp k\) with sampling probability tending to one.
\end{enumerate}
\end{proposition}
\begin{proof}
\textit{Proof of (i).} For each frequency, the two columns of \(\{2(K_{a,j}+\Delta_j)\}^{1/2}\) give mean vectors with the required outer products. For each real Fourier coefficient the negative marginal log-likelihood has the factor \(1/2\). Differentiating the expected sum of the two contributions in \(s_i\) at \(a\) gives \(-\tr(R_{a,j}K_{i,j}R_{a,j}\Delta_j)\). The gradient of the prior term at \(a\) is \((m/2)(\mathbf1-a^{-1})\), with the reciprocal taken componentwise. The displayed equation therefore sets the gradient of \(V_f\) to zero at \(a\). \(G_{\mathrm{up}}(a)\) is a Gram matrix of order \(D\) with smallest eigenvalue bounded below by a positive multiple of \(D\) by linear independence, the uniform bounds on \(\omega_i\), and comparability of \(R_{a,j}\) to \(I_2\). For the equation written as \((\mathbf1-a^{-1})/2-G_{\mathrm{up}}(a)\delta/m=0\), the derivative of the left side in \(a\) at \((a,\delta)=(\mathbf1,0)\) is \(I_2/2\), and the component derivatives remain bounded uniformly on a fixed neighborhood. The implicit function theorem gives the solution for sufficiently small \(\delta\). For a prescribed \(a\), one can instead solve the linear equation for \(\delta\), provided its entries are positive, as in Section~\ref{sec:numerical-fourier-network} and \suppsec{app:numerical-fourier}.

To verify population separation, put \(A_{s,j}=R_{a,j}^{1/2}(K_{s,j}-K_{a,j})R_{a,j}^{1/2}\), \(\Delta_j^\circ=R_{a,j}^{1/2}\Delta_jR_{a,j}^{1/2}\). The increase in the expected negative log-likelihood from \(a\) to \(s\) with its first-order Taylor term at \(a\) subtracted equals
\[
 \sum_j\{\log\det(I+A_{s,j})+\tr((I+A_{s,j})^{-1}-I)
       +\tr[A_{s,j}^2(I+A_{s,j})^{-1}\Delta_j^\circ]\}.
\]
Indeed, the expected observation second-moment matrix after standardization is \(I+\Delta_j^\circ\), and
\((I+A)^{-1}-I+A=A^2(I+A)^{-1}\). The first two terms give a sum of \(\log x+x^{-1}-1\) and the last term has nonnegative trace as the trace of a product of positive semidefinite matrices. The prior term, after subtracting its first-order expansion at \(a\), contributes \((m/2)\sum_i\{s_i/a_i-1-\log(s_i/a_i)\}\). This contributes a Hessian bounded below by a constant times \(m I_2\) at \(a\) and a strictly positive separation of order \(m\) outside each fixed neighborhood of \(a\) in \(\mathcal S\). The first-order terms in the likelihood and prior cancel by stationarity. The likelihood difference after this subtraction is nonnegative by the preceding display. These facts give (a.3). The bounded block covariances and \(\|f\|^2=O(D)\) give (a.1). The chi-square hyperprior satisfies (a.2) for a sufficiently large compact rectangle.

\textit{Proof of (ii)--(iii).} By (i), the prescribed \(a\) is the population minimizer. Proposition~\ref{prop:fit} gives \(\hat s-a=O_{P_f}(D^{-1/2})\) and \(\Omega\asymp m^{-1}I_2\) with probability tending to one. In the lower-band blocks \(H_a-H_a^2=R_aK_aR_a\). The sum of squared biases of the two fitted means equals \(2\tr(WR_aK_aR_a)\) in each frequency block, by the prescribed sum of mean outer products. Thus \(M_f(a)=0\). Bounded nondegenerate component matrices and \(D/2\) coordinates in the retained lower-frequency subspace give \(v_a\asymp D\). The two gradients of the conditional means of the quadratic losses form the rows of
\[
    2(\tr(Q_iQ_j))_{i,j=1}^2
       \diag\!\left(\sum_{k\le J/2}\omega_1(k/J),\
                     \sum_{k\le J/2}\omega_2(k/J)\right).
\]
The matrix \((\tr(Q_iQ_j))\) is positive definite by linear independence, so both singular values of the derivative matrix are of order \(D\). The gradients at \(\hat s\) differ from the population gradients by \(o_{P_f}(D)\), and \(\Omega\asymp m^{-1}I_2\), so the two eigenvalues of the additional covariance matrix of the normalized quadratic losses are bounded away from zero. A lower-band subset of size \(k\) replaces the gradient sums by order \(k\) and the fitted variance by order \(k\).

Finally, in \eqref{eq:sampling-coefficients} the matrix \(H_aWH_a\) is zero in the upper half, whereas the squared Frobenius norm of the linear combination of marginal score coefficients there is at least \(cD\|J_f^{-1}d_f\|^2\), by the upper-band Gram bound. For small \(\|J_f^{-1}d_f\|\) the norm of \(Q_f\) on the lower band is bounded below by the order-\(\sqrt D\) norm of \(H_aWH_a\) minus a smaller term. For its complement the upper half gives the lower bound. The upper bound follows from \eqref{eq:sampling-coefficients}, \eqref{eq:absolute-derivs}, and the bound on \(\|J_f^{-1}d_f\|\) from the proof of Theorem~\ref{thm:sampling}. This proves (F1) after rescaling. Equation~\eqref{eq:gap} then gives a nonzero difference between the Gaussian and full posterior coverage probabilities at each fixed level other than \(1/2\) when the limiting spectral averages and \(m/D\) exist. The positive lower bounds on the variance ratios, \(M_f(a)=0\), and bounded sampling variance ratios also give a positive lower bound on the absolute coverage differences. For \(k\to\infty\) with \(k/J\to0\), the smaller regions instead have \(\eta_W\to0\), so the posterior probability under \(\Pi_Y\) tends to the nominal level.
\end{proof}

\subsection{Grouped variance components under a fixed hyperprior}\label{sec:fixed}

Let \(g\) index finitely many groups. In group \(g\), observe independent \(Y_{gi}\sim\N(f_{gi},I_{d_g})\), \(1\le i\le n_g\), with independence across groups, fixed \(d_g\), and \(n_g\asymp D\). The hierarchical model uses independent Gaussian mean vectors given \(s\), with group covariance \(K_{s,g}=\sum_{j=1}^p s_jK_{g,j}\) and fixed \(K_{g,j}\succeq0\). Thus the covariance of \(Y_{gi}\) given \(S=s\) is \(A_g(s)=I_{d_g}+K_{s,g}\). The full \(K_s\) is block diagonal over observations.

\begin{proposition}[Consistency and curvature for an identifiable grouped covariance model]\label{prop:groups}
Suppose \(s\mapsto(K_{s,g})_g\) is injective and \(a_0\) is positive with
\(n_g^{-1}\sum_{i=1}^{n_g} f_{gi}f_{gi}^\top=K_{a_0,g}+o(1)\) uniformly over the truth class. Use a fixed proper prior with positive \(C^3\) density in log coordinates. Then (a.1)--(a.3) hold for a compact rectangle chosen to contain \(\mathbf1\) and \(a_0\) in its interior, with \(\nu=D\) and \(a\to a_0\). Condition \eqref{eq:fixed-gap} holds with \(w(s)=4\log(1+\|s\|)\). If the empirical second-moment matrix of the means equals \(K_{a_0,g}\) exactly in each group, \(a-a_0=O(D^{-1})\). The entries of the Hessian of the expected negative marginal log-likelihood at \(a_0\), up to \(o(D)\), are
\[
      \tfrac12\sum_g n_g\tr(A_g(a_0)^{-1}K_{g,j}A_g(a_0)^{-1}K_{g,k}).
\]
\end{proposition}
\begin{proof}
\textit{Population criterion and identifiability.}
If the empirical second-moment matrix of the means is \(K_{a_0,g}\), then \(n_g^{-1}\sum_i \E_f(Y_{gi}Y_{gi}^\top)=A_g(a_0)\). For group \(g\), the increase in the expected negative marginal log-likelihood from \(a_0\) to \(s\) is \(n_g/2\) times
\[
 \log\det\{A_g(s)A_g(a_0)^{-1}\}
       +\tr\{A_g(s)^{-1}A_g(a_0)\}-d_g.
\]
Let \(x\) range over the eigenvalues of \(A_g(a_0)^{-1/2}A_g(s)A_g(a_0)^{-1/2}\). Each contribution is \(\log x+x^{-1}-1\ge0\), with equality precisely at \(x=1\). Injectivity gives a unique joint minimum even on the nonnegative orthant. Expanding \(\log x+x^{-1}-1\) to second order at one gives the stated Hessian. For a direction \(v\), its quadratic form is
\(\tfrac12\sum_g n_g\|A_g(a_0)^{-1/2}(\sum_j v_jK_{g,j})A_g(a_0)^{-1/2}\|_{\Frob}^2\).
Injectivity of \(s\mapsto(K_{s,g})_g\) means that the corresponding sum of squared Frobenius norms over groups is positive in every nonzero direction \(v\). By compactness of the unit sphere and \(n_g\asymp D\), the displayed quadratic form is bounded below by \(cD\|v\|^2\). The \(o(1)\) perturbation of the empirical second-moment matrix changes the criterion and its derivatives through order three on compact rectangles in the nonnegative orthant by \(o(D)\), since inverse covariances there have norm at most one. A fixed smooth prior has \(O(1)\) derivatives on compact rectangles in the positive orthant. The population minimizer on a rectangle containing \(a_0\) is consequently interior, tends to \(a_0\), has a Hessian of order \(D\), and satisfies the separation in (a.3). When the second moments match exactly, its gradient at \(a_0\) is the derivative of \(U_n\), so the displacement is \(O(D^{-1})\). The dimension and the squared Euclidean norm of \(f\) are \(O(D)\), and the log determinant bound in (a.1) follows directly from the fixed blocks.

\textit{Log-likelihood separation outside \(\mathcal S\).}
On a compact rectangle including zero, the empirical second-moment matrices of the observations differ from their expectations by \(O_{P_f}(D^{-1/2})\) entrywise, by independent Gaussian second moments and the bound on the average squared norms of the means. This gives a uniform \(o_{P_f}(D)\) log-likelihood fluctuation on that rectangle, including its boundary. The strict minimum in the population calculation and the uniform \(o(D)\) perturbation give a positive lower bound of order \(D\) on the part of this rectangle outside \(\mathcal S\). For large maximum coordinate \(s_j\), some group has \(K_{g,j}\ne0\) by injectivity. Its contribution to the log determinant is bounded below by \(c D\log(1+c\max_j s_j)\) with uniform positive constants, because \(K_{s,g}\succeq s_j K_{g,j}\). The quadratic terms are nonnegative and \(-\ell_Y(a)\) has a fixed order-\(D\) upper bound with probability tending to one by the empirical second-moment bounds. Taking a sufficiently large cutoff in \(\max_j s_j\), the lower bound dominates \(c_1D+4\log(1+\|s\|)\) for the difference \(\ell_Y(a)-\ell_Y(s)\). This proves \eqref{eq:fixed-gap} with \(w(s)=4\log(1+\|s\|)\). The prior density in log coordinates is smooth and positive for lognormal, half-\(t\), half-Cauchy, and inverse-gamma priors on the scales.
\end{proof}

The second-moment condition also holds with high probability for Gaussian random effects, as in replicated variance-component models \cite{harville,jiang}. If \(K_{g,j}=L_{g,j}L_{g,j}^\top\) and \(f_{gi}=\sum_j\sqrt{a_{0j}}L_{g,j}Z_{gi,j}\) for independent standard normal coefficient vectors of the loading dimensions, under the random-effects distribution \(\mathbb P\), the empirical second-moment matrix differs from \(K_{a_0,g}\) by \(O_{\mathbb P}(n_g^{-1/2})\) entrywise. Thus the conditional theory applies on deterministic classes of tolerance \(D^{-1/4}\) with probability tending to one over the random effects.

\paragraph*{A trivariate random-effects model}
Take identical dimension-three blocks with components
\[
 Q_1=\diag(1.20,0.22,0.06),\qquad
 Q_2=\begin{pmatrix}.13&.05&.06\\.05&.28&.07\\.06&.07&1.10\end{pmatrix}.
\]
Both are positive definite, as is seen for \(Q_2\) by strict diagonal dominance. The distinct diagonal entries of \(Q_1\) and all nonzero off-diagonal entries of \(Q_2\) rule out a common proper invariant subspace. For \(a_0=\mathbf1\), cycle through columns of \(\sqrt3(Q_1+Q_2)^{1/2}\), with a number of replicates divisible by three, to obtain the required empirical second-moment matrix. With \(R_b=(I_3+Q_1+Q_2)^{-1}\), define \(J_b\) by \((J_b)_{jk}=\tr(R_bQ_jR_bQ_k)/2\). Let the \(j\)th column of \(B_b\) consist of the first and third diagonal entries of \(R_bQ_jR_b\). Use weights projecting onto those coordinates separately in every block. If there are \(n_1\) blocks then \(D=3n_1\). By Proposition~\ref{prop:groups} and \eqref{eq:quadobjects}, the limits of the information and the additional covariance of the quadratic losses, each divided by \(D\), are \(J_b/3\) and \(B_bJ_b^{-1}B_b^\top/3\). Substitution of the two matrices gives eigenvalues \(0.03741,0.06038\) for information and \(0.11034,0.13284\) for the additional covariance. The smaller covariance eigenvalue accounts for \(45.4\%\) of its trace. Here \(D\) is proportional to the number of blocks and \(\tr(H^2)\asymp D\).

\paragraph*{A fixed-prior Fourier model}
The construction also gives a fixed-prior example. Choose the \(\omega_i\) to be constant on finitely many frequency bands, each containing a positive fraction of the retained frequencies, with the lower and upper halves unions of bands. Fix \(a_0\in(0,\infty)^2\), for example \(a_0=(1.12,1.08)^\top\). In each band, choose the sine and cosine means with empirical second-moment matrix \(K_{a_0,j}\), which is constant within that band. The bivariate observations in a band form a group in Proposition~\ref{prop:groups}. The coordinates outside the retained frequencies contribute only terms independent of \(s\). With independent fixed lognormal priors, the proposition gives \(a=a_0+O(D^{-1})\) and \(\nu=D\).

Take the weights defined using \(a_0\), so they are also constant within each band. The within-band second-moment identities then give \(M_f(a_0)=0\), and the derivative bound for \(M_f\) gives \(M_f(a)=O(1)\). Replacing \(a_0\) by \(a\) in the information and derivative matrices changes them by \(o(D)\). Thus the lower bounds for the two loss gradients and for the sampling variance continue to hold, and \(M_f(a)\) is negligible relative to \(\sqrt D\) in the coverage formula.

\subsection{Joint separation and Gaussian approximation of linear projections}

The next model has many directions with small positive prior variances. The full posterior separates from every Gaussian even though Corollary~\ref{cor:projections} applies to projections of growing dimension.

\begin{proposition}[Two eigenspaces and a fixed hyperprior]\label{prop:twoblock}
Let \(D\to\infty\) through integers, \(K=\diag(I_D,D^{-2}I_{D^2})\), and \(n=D+D^2\). Take one scale with \(\log S\sim\N(0,1)\). The true mean vector has squared norm \(D\) in the unit-eigenvalue subspace and is zero in its orthogonal complement. Then (a.1)--(a.3) hold with \(\nu=D\), \(a=1+O(D^{-3})\), and \(J_f/D\to1/8\). Uniformly over these truths, the infimum of the total variation distances from \(\Pi_Y\) over Gaussian distributions tends to one in probability, whereas for every deterministic sequence of nonnegative integers \(k_n=o(D)\),
\[
 \sup_{P\in\mathcal P_{n,k_n}}\TV(P_\#\Pi_Y,P_\#Q_Y^{\mathrm{MM}})
     =O_{P_f}\!\left(\sqrt{k_n/D}+D^{-1/2}\right).
\]
In particular, the Kolmogorov distance for scalar projections tends to zero uniformly over directions.
\end{proposition}
\begin{proof}
\textit{Population minimizer.} The log determinant is \(D\log2+D^2\log(1+D^{-2})=D\log2+1+o(1)\) and \(f^\top Rf=D/2\), giving (a.1). Put \(\epsilon_D=D^{-2}\). The derivatives of the expected negative marginal log-likelihood contributions from the two eigenspaces are \(D(s-1)/(2(1+s)^2)\) and \(D^2s\epsilon_D^2/(2(1+s\epsilon_D)^2)\), respectively. The latter is \(O(D^{-2})\) on compact positive intervals. The prior term \(U_n(s)=(\log s)^2/2\) has derivative zero at one and bounded derivatives on these intervals. The limit of \(V_f'(s)/D\) changes sign at one, with derivative \(1/8\) there. Thus the minimizer is interior, \(a=1+O(D^{-3})\) by the order of \(V_f'(1)\), \(J_f/D\to1/8\), and (a.3) holds.

\textit{Likelihood separation.} To verify \eqref{eq:fixed-gap}, let \(B_1,B_2\) denote the squared norms of the observations projected onto the two eigenspaces. Then \(B_1/D\to2\) since it has mean \(2D\) and variance \(6D\), and \(B_2\sim\chi^2_{D^2}\). On bounded nonnegative \(s\), the increase in the negative log-likelihood for the first eigenspace from \(a\) to \(s\), divided by \(D\), tends uniformly to \((\log x+x^{-1}-1)/2\) with \(x=(1+s)/2\). This has a strictly positive infimum away from a fixed neighborhood of one. For arbitrarily large \(s\) the negative log-likelihood for the first eigenspace is at least \((D/2)\log(1+s)\), whereas its value at \(a\) is \(O_{P_f}(D)\) with a fixed bound on high-probability events. The negative log-likelihood for the second eigenspace is bounded below over \(s>0\) by its minimum over variances \(x>0\), which is attained at \(\hat x=B_2/D^2\). With \(x_a=1+a\epsilon_D\), the maximal decrease in its negative log-likelihood from \(a\) is at most
\[
             \tfrac12D^2\{\log(x_a/\hat x)+\hat x/x_a-1\}=O_{P_f}(1).
\]
The order follows from \(\hat x=1+O_{P_f}(D^{-1})\) and the second-order zero of \(\log x+x^{-1}-1\) at one. Together the two eigenspaces give \eqref{eq:fixed-gap} with \(w(s)=4\log(1+s)\). The log growth part of (a.2) follows from \(n+\|f\|^2=O(D^2)\). These estimates are uniform over the specified class of true mean vectors.

\textit{Joint and projected laws.} The spectral sum is
\(r_{\rm res}=D/4+D^2/(1+\epsilon_D)^2\sim D^2\).
Since \(\nu=D\), Theorem~\ref{thm:global}(iii) gives separation from every Gaussian. Corollary~\ref{cor:projections} gives the displayed bound. Each nonzero linear functional factors through a rank-one projection, and its Kolmogorov distance is bounded by the total variation distance of the projected laws.

\end{proof}

\subsection{Euclidean and Mahalanobis credible regions}\label{sec:wasserstein-example}

For probability measures \(P,Q\) on \(\R^n\) with finite second moments, let \(\mathcal C(P,Q)\) be the set of couplings, that is, joint laws having marginals \(P,Q\). The quadratic Wasserstein distance is
\[
 W_2(P,Q)=\left\{\inf_{\zeta\in\mathcal C(P,Q)}
   \int\|x-x'\|^2\,\zeta(dx,dx')\right\}^{1/2}.
\]
We use Euclidean distance without a dimension factor.

\begin{proposition}[Posterior probabilities, total variation and Wasserstein distance]\label{prop:two-metrics}
Let \(K\) have \(D\) eigenvalues one and \(r_{\mathrm w}\) eigenvalues \(D/r_{\mathrm w}\), with \(D\ll m\ll r_{\mathrm w}\ll D^2\). Take \(f=0\), \(n=D+r_{\mathrm w}\), and one \(\chi_m^2/m\) scale. At each fixed interior level \(\gamma\), construct the region from \(Q_Y^{\mathrm{MM}}\) using either \(W=I_n\) or \(W=c_{\min}C^{-1}\), where \(c_{\min}\) is the smallest eigenvalue of \(C\). Under \(\Pi_Y\), their limiting probabilities are \(\gamma\) for the Euclidean weight and \(1/2\) for the Mahalanobis weight. Meanwhile \(\TV(\Pi_Y,Q_Y^{\mathrm{MM}})\to1\), both \(Q_Y^{\mathrm{Lap}}\) and \(Q_Y^{\mathrm{lin}}\) have vanishing TV error, and \(W_2(\Pi_Y,Q_Y^{\mathrm{MM}})=O_{P_f}(\sqrt{D/m})\to0\).
\end{proposition}
\begin{proof}
The log determinant is \(D\log2+r_{\mathrm w}\log(1+D/r_{\mathrm w})=O(D)\), while \(f^\top Rf=0\). Use (a.2) and Proposition~\ref{prop:fit} to give \(\hat s\to1\), \(J_Y/m\to1/2\). For an eigenvalue \(x>0\), the posterior variance and its scale derivative are
\[
        h_s(x)=\frac{sx}{1+sx},\qquad
        h_s'(x)=h_s(x)\frac{1-h_s(x)}{s}.
\]
\textit{Posterior probabilities.} For \(W=I_n\), the unit-eigenvalue coordinates give \(v_W\asymp D\), since the contribution from the smaller eigenvalues to the variance is \(O(D^2/r_{\mathrm w})=o(D)\). Each group of coordinates contributes order \(D\) to \(g_W\). Thus \(\eta_W\asymp D/m\to0\).

For the other weight set \(W=c_{\min}C^{-1}\) with \(c_{\min}\) the smallest fitted covariance eigenvalue. This scaling gives \(0\preceq W\preceq I\) and \(A_W=c_{\min}I\). Therefore \(v_W=2c_{\min}^2 n\asymp D^2/r_{\mathrm w}\to\infty\). Holding \(W\) fixed in differentiation gives \(g_W=c_{\min}\sum_i(1-h_{\hat s}(x_i))/\hat s\sim c_{\min}r_{\mathrm w}\) in probability, so \(\eta_W\sim r_{\mathrm w}/m\to\infty\). Both weights are admissible, \(b_n=o(D^2/r_{\mathrm w})\) being sufficient for the latter. Theorem~\ref{thm:classification} gives these posterior probabilities and the quantile adjustment in \eqref{eq:correction} applies to both weights. \par\textit{Total variation.} For fixed \(\epsilon\in(0,1/2)\), the set between the two Mahalanobis quantiles of the loss at levels \(\epsilon\) and \(1-\epsilon\) has probability \(1-2\epsilon\) under \(Q_Y^{\mathrm{MM}}\) and vanishing probability under \(\Pi_Y\). Letting \(\epsilon\downarrow0\) gives \(\TV(\Pi_Y,Q_Y^{\mathrm{MM}})\to1\), also implied by \(r_{\rm res}\asymp r_{\mathrm w}\) and Theorem~\ref{thm:global}. Proposition~\ref{prop:approximations} gives vanishing total variation error for both mixture approximations because \(r_{\mathrm w}\ll m^2\).

\textit{Wasserstein comparison.} Given \(Y\), let \(S\sim\pi_n(ds\mid Y)\), and couple a random vector \(H_SY+H_S^{1/2}Z\) and a vector from the plug-in posterior \(H_{\hat s}Y+H_{\hat s}^{1/2}Z\) using the same standard normal. Conditional on \(S\), their expected squared distance is the squared mean difference plus \(\|H_S^{1/2}-H_{\hat s}^{1/2}\|_{\Frob}^2\). The first is \(O_{P_f}(D)(S-\hat s)^2\) on \(\mathcal S\) by Lemma~\ref{lem:box}. For the second, \(|\partial_s\sqrt{h_s(x)}|\lesssim\sqrt{h_1(x)}\) there, so it is at most \(C\tr H\,(S-\hat s)^2=O(D)(S-\hat s)^2\). Average using \eqref{eq:scalemoments} and \eqref{eq:tail} to obtain \(W_2(\Pi_Y,Q_Y^{\mathrm{plug}})=O_{P_f}(\sqrt{D/m})\). To compare with the moment-matched Gaussian, use the Gaussian moment bound for \(W_2\) \cite{gelbrich}. For any coupling of \(\Pi_Y\) and \(Q_Y^{\mathrm{plug}}\), the joint Gaussian with the same first two joint moments couples \(Q_Y^{\mathrm{MM}}\) and \(Q_Y^{\mathrm{plug}}\). The expected squared distance is unchanged, because it depends only on those joint moments. Taking infima gives \(W_2(Q_Y^{\mathrm{MM}},Q_Y^{\mathrm{plug}})\le W_2(\Pi_Y,Q_Y^{\mathrm{plug}})\). The triangle inequality yields the result.
\end{proof}

\subsection{A spherical Student distribution}\label{sec:student}

\begin{proposition}[Gaussian approximation of a spherical Student mixture]\label{prop:student}
Let \(Z\sim\N(0,I_d)\) and \(A_b\sim\chi_b^2/b\) be independent, and put \(T_{d,b}=Z/\sqrt{A_b}\), with \(b\) degrees of freedom. As \(d,b\to\infty\),
\begin{enumerate}
 \item[(i)] \(\TV\{\law(T_{d,b}),\N(0,I_d)\}\to0\) if \(d/b\to0\).
 \item[(ii)] \(\TV\{\law(T_{d,b}),\N(0,I_d)\}\to1\) if \(d/b\to\infty\).
\end{enumerate}
\end{proposition}
\begin{proof}
\textit{Proof of (i).} Given \(A_b\), the Student vector has covariance \(A_b^{-1}I_d\) and mean zero. On \(A_b\in[1/2,2]\), Lemma~\ref{lem:gaussian} bounds the total variation distance to \(\N(0,I_d)\) by \(C\sqrt d\,|A_b-1|\). Integrating over \(A_b\) and using \(\E|A_b-1|\le\sqrt{2/b}\) and \(\Pr\{A_b\notin[1/2,2]\}\to0\) gives the claim.

\textit{Proof of (ii).} Let \(X_d=\|Z\|^2\sim\chi_d^2\). Write
\[
 \frac{X_d/A_b-d}{d\sqrt{2/b}}
   =\frac{X_d-d}{A_b\,d\sqrt{2/b}}+\frac{A_b^{-1}-1}{\sqrt{2/b}}.
\]
Since \(A_b\to1\) in probability and \(\Var(X_d)=2d\), the first term converges to zero in probability when \(d/b\to\infty\). The second term is asymptotically \(\N(0,1)\) by the chi-squared central limit theorem and the delta method \cite[Chapter~3]{vaart} at \(A_b=1\). On the other hand, the standard deviation of \(X_d\) is \(\sqrt{2d}=o(d\sqrt{2/b})\). For any fixed \(M>0\), the interval of half-width \(M\sqrt{2d}\) about \(d\) contains \(X_d\) with probability at least \(1-M^{-2}\) and \(X_d/A_b\) with probability tending to zero. Apply the definition of total variation to the corresponding set of squared norms and let \(M\to\infty\).
\end{proof}

\section{Numerical methods and supporting tables}\label{app:numerical}

\subsection{Width-grid computation}\label{app:width-numerics}

For a single-group network with \(K=\lambda I_n\), write \(h_s=s\lambda/(1+s\lambda)\) and \(z=\|Y\|^2\). In \(t=\log s\), the exact log posterior kernel is
\[
 \frac12\{m(t-e^t)-n\log(1+\lambda e^t)-z/(1+\lambda e^t)\}.
\]
For each response we bracket and solve the stationarity equation for its log-coordinate mode. In scale coordinates, after multiplication by \(2s(1+\lambda s)^2\), the derivative of the negative log posterior is the polynomial
\[
 m(s-1)(1+\lambda s)^2+n\lambda s(1+\lambda s)-z\lambda s .
\]
For the values of \(\lambda\) used here the leading and quadratic coefficients are positive and the constant term is negative. There is exactly one positive root by Descartes' rule of signs. The log-scale Laplace distribution is centered at this mode with variance \((\hat s^2J_Y)^{-1}\).

\paragraph*{Total variation}
Write \(h_*=h_{\hat s}\). For a posterior vector \(F\), consider
\[
 X=\frac{Y^\top(F-h_*Y)}{\|Y\|\sqrt{h_*}},\qquad
 U=\frac{\|(I_n-YY^\top/\|Y\|^2)F\|^2}{h_*}.
\]
The event \(\|Y\|=0\) has probability zero in the simulations. The direction orthogonal to \(Y\) given \((X,U)\) is uniform under each comparison. Consequently the joint total variation distance for \((X,U)\) equals that for \(F\). Conditional on \(s,Y\), the two coordinates are independent with
\[
 X\sim\N\left((h_s-h_*)\sqrt{z/h_*},\,h_s/h_*\right),
 \qquad U\sim(h_s/h_*)\chi_{n-1}^2 .
\]
The posterior-matched Gaussian uses variance \((\bar h+z\Var(h_S\mid Y))/h_*\) in the parallel direction and variance \(\bar h/h_*\) in the remaining \(n-1\) directions, where \(\bar h=\E[h_S\mid Y]\). The other Gaussian comparisons set \(s=1\) or \(s=\hat s\).

We standardize \(U\) by subtracting \(n-1\) and dividing by \(\sqrt{2(n-1)}\). Baseline integrals use 144 Gauss--Legendre scale nodes within 14 log-scale standard deviations and 144 Gauss--Hermite nodes for the log-scale Laplace law. The integral of the absolute density difference uses 352 Gauss--Legendre nodes per coordinate. The parallel coordinate runs over \([-10,10]\). The second interval is \([-b,b]\) intersected with the support of the standardized squared norm, where \(b=\max(24,11\sqrt{1+n/m})\). We use seed \(200618+n\). At each \((n,m)\) we refine the first two draws and the draws with the smallest and largest \(\|Y\|^2\), using 196 scale nodes, a 17-standard-deviation window, 616 nodes per outer coordinate, and interval half-width multipliers \(1.20\) and \(1.18\). Across these refinements, the largest distance changes for the prior, plug-in, posterior-matched and log-scale mixtures were \(3.6\times10^{-5}\), \(2.6\times10^{-5}\), \(7.7\times10^{-4}\) and \(1.1\times10^{-7}\), respectively. The checked integrated density masses differ from one by less than \(9\times10^{-12}\).

\begin{table}[htbp]
\centering\small
\caption{Mean total variation and Monte Carlo standard error in parentheses for the single-group width grid. Values printed as \(0.0000\) for standard errors round to zero at this precision.}
\label{tab:width-tv}
\begin{tabular}{@{}rrrrrr@{}}
\toprule
$n$ & $m$ & Prior match & Plug-in & Posterior match & Log-Laplace \\
\midrule
256 & 256 & 0.1666 (0.0002) & 0.1650 (0.0002) & 0.1641 (0.0001) & 0.0104 (0.0000) \\
256 & 1,024 & 0.0541 (0.0000) & 0.0536 (0.0001) & 0.0533 (0.0001) & 0.0037 (0.0000) \\
256 & 4,096 & 0.0147 (0.0000) & 0.0146 (0.0000) & 0.0145 (0.0000) & 0.0010 (0.0000) \\
256 & 16,384 & 0.0038 (0.0000) & 0.0037 (0.0000) & 0.0037 (0.0000) & 0.0003 (0.0000) \\
1,024 & 256 & 0.3705 (0.0003) & 0.3690 (0.0001) & 0.3690 (0.0001) & 0.0116 (0.0000) \\
1,024 & 1,024 & 0.1663 (0.0001) & 0.1657 (0.0001) & 0.1655 (0.0000) & 0.0052 (0.0000) \\
1,024 & 4,096 & 0.0540 (0.0000) & 0.0538 (0.0000) & 0.0537 (0.0000) & 0.0018 (0.0000) \\
1,024 & 16,384 & 0.0147 (0.0000) & 0.0146 (0.0000) & 0.0146 (0.0000) & 0.0005 (0.0000) \\
4,096 & 256 & 0.5915 (0.0002) & 0.5907 (0.0000) & 0.5934 (0.0000) & 0.0118 (0.0000) \\
4,096 & 1,024 & 0.3699 (0.0001) & 0.3696 (0.0000) & 0.3696 (0.0000) & 0.0058 (0.0000) \\
4,096 & 4,096 & 0.1661 (0.0000) & 0.1660 (0.0000) & 0.1659 (0.0000) & 0.0026 (0.0000) \\
4,096 & 16,384 & 0.0539 (0.0000) & 0.0539 (0.0000) & 0.0539 (0.0000) & 0.0009 (0.0000) \\
\bottomrule
\end{tabular}

\end{table}

\paragraph*{Posterior probabilities and coverage}
Use \(f=\|f\|e_1\) with the norm specified in Section~\ref{sec:numerical-coverage}. We draw \(Y_1=\|f\|+Z_1\) with \(Z_1\sim\N(0,1)\) and independently draw \(\sum_{i=2}^n Y_i^2\sim\chi_{n-1}^2\), with seed \(200918+n\). Conditional on \(s,Y\), the squared loss about \(a_Y Y\) has a scaled noncentral chi-squared distribution with scale \(h_s\), \(n\) degrees of freedom and noncentrality \(z(h_s-a_Y)^2/h_s\). Thus evaluation of a region under the exact posterior uses one integral of this distribution function against the exact scale posterior. For the posterior-matched Gaussian, the loss is the sum of independent chi-squared terms with coefficients \(\bar h+z\Var(h_S\mid Y)\) and \(\bar h\), and degrees of freedom 1 and \(n-1\). For the log-scale Laplace mixture, the center uses its own posterior average of \(h_s\). Its quantile is evaluated using that mixture, and the resulting region is evaluated under the exact posterior. Coverage is obtained from the true losses about the respective centers.

Coverage computations use 72 Gauss--Legendre nodes at 12 fitted log-scale standard deviations and 72 Gauss--Hermite nodes for the log-scale mixture and the Gaussian parallel coordinate. We bisect the distribution functions to obtain the two nontrivial Gaussian or mixture quantiles. For the first twelve draws at each configuration and the minimum and maximum parallel noise values, we repeat the calculation with 128 nodes and 16 log-scale standard deviations. The maximum checked change in posterior probabilities is \(6.5\times10^{-6}\), with identical coverage indicators on those draws. Marginal coverage estimates have Monte Carlo standard error at most \(0.023\).

\begin{table}[htbp]
\centering\small
\caption{Mean probability of each nominal \(0.90\) Euclidean region under the exact network posterior.}
\label{tab:width-prob}
\begin{tabular}{@{}rrrrrrrr@{}}
\toprule
$n$ & $m$ & Prior match & Plug-in & Posterior match & Log-Laplace & Adjusted & Exact \\
\midrule
1,024 & 256 & 0.713 & 0.772 & 0.771 & 0.908 & 0.899 & 0.900 \\
1,024 & 1,024 & 0.829 & 0.845 & 0.845 & 0.903 & 0.899 & 0.900 \\
1,024 & 4,096 & 0.880 & 0.883 & 0.883 & 0.901 & 0.900 & 0.900 \\
1,024 & 16,384 & 0.895 & 0.896 & 0.896 & 0.900 & 0.900 & 0.900 \\
4,096 & 256 & 0.574 & 0.697 & 0.692 & 0.909 & 0.901 & 0.900 \\
4,096 & 1,024 & 0.708 & 0.768 & 0.767 & 0.904 & 0.899 & 0.900 \\
4,096 & 4,096 & 0.827 & 0.844 & 0.844 & 0.901 & 0.899 & 0.900 \\
4,096 & 16,384 & 0.879 & 0.883 & 0.883 & 0.900 & 0.900 & 0.900 \\
\bottomrule
\end{tabular}

\end{table}

\begin{table}[htbp]
\centering\small
\caption{Proportion of data vectors for which each procedure's coverage indicator differs from that of the exact network region.}
\label{tab:width-disagree}
\begin{tabular}{@{}rrrrrrrr@{}}
\toprule
$n$ & $m$ & Prior match & Plug-in & Posterior match & Log-Laplace & Adjusted & Exact \\
\midrule
1,024 & 256 & 0.600 & 0.402 & 0.406 & 0.029 & 0.004 & 0.000 \\
1,024 & 1,024 & 0.184 & 0.135 & 0.135 & 0.018 & 0.002 & 0.000 \\
1,024 & 4,096 & 0.035 & 0.021 & 0.021 & 0.002 & 0.000 & 0.000 \\
1,024 & 16,384 & 0.012 & 0.008 & 0.008 & 0.000 & 0.000 & 0.000 \\
4,096 & 256 & 0.789 & 0.375 & 0.381 & 0.020 & 0.002 & 0.000 \\
4,096 & 1,024 & 0.609 & 0.408 & 0.408 & 0.010 & 0.000 & 0.000 \\
4,096 & 4,096 & 0.207 & 0.156 & 0.156 & 0.008 & 0.000 & 0.000 \\
4,096 & 16,384 & 0.051 & 0.045 & 0.045 & 0.000 & 0.000 & 0.000 \\
\bottomrule
\end{tabular}

\end{table}

\subsection{Flat-spectrum credible regions}\label{app:numerical-flat}
These calculations evaluate Proposition~\ref{prop:flat} for the projection and full-ball comparisons discussed in Section~\ref{sec:numerics}.
The flat-spectrum region design uses \(4{,}096\) independent responses per rank, \(\lambda=\kappa=0.25\), \(b=0.9167583082\), level \(0.90\), and seed \(86432+r\), where \(r=\dim\mathcal H\). Write \(h_s=s\lambda/(1+s\lambda)\) and \(\bar h=\E[h_S\mid Y]\). We integrate the conditional noncentral chi-squared distribution over the log scale. Under \(Q_Y^{\mathrm{MM}}\), the quadratic loss about \(\bar\mu\) has distribution \(\bar h\chi^2_{r-1}+(\bar h+\Var(h_S\mid Y)\|Y\|^2)\chi^2_1\), with independent terms. The baseline quadrature uses 120 Gauss--Legendre scale nodes within 12 fitted standard deviations and 48 Gauss--Hermite nodes for the Gaussian radius. Refinement on 256 responses per rank uses 180 scale nodes within 16 standard deviations and 80 Hermite nodes. The largest change in a checked cumulative distribution function was below \(4.1\times10^{-13}\). At rank \(4{,}096\), 512 additional responses gave mean posterior probabilities \(0.90004,0.89924,0.88580,0.85007,0.76686\) for coordinate projections of ranks \(1,16,256,1024,4096\). The rank-one calculation uses the exact scalar radial law. A check on 256 responses, five directions relative to \(Y\) and 161 standardized thresholds gave median maximum projection errors of \(0.01151\) at rank \(256\) and \(0.00145\) at rank \(16{,}384\).

An independent calculation integrates the scalar limiting normal probabilities and gives \(0.762893\) for the posterior probability under the hierarchical model of the Gaussian region, and \(0.288900\) and \(0.711100\) for Gaussian and hierarchical frequentist coverage. With \(8{,}192\) new responses at rank \(16{,}384\) (seed \(20261216\)), direct scalar posterior integration gives \(0.764865\), \(0.303589\), and \(0.709229\), respectively. Their Monte Carlo standard errors are \(0.000006\), \(0.005081\), and \(0.005018\). The finite-rank estimates are comparable to the original rank-\(16{,}384\) results in Table~\ref{tab:supp-flat}. Recomputing the first \(256\) archived responses gives a maximum CDF difference of \(1.93\times10^{-11}\). The independent calculation uses direct integration of the conditional loss distribution.

\begin{table}[htbp]
\centering\small
\caption{Flat spectrum at level \(0.90\). The posterior-probability column refers to the moment-matched Gaussian region, evaluated under the hierarchical posterior. Coverage and disagreement with the full region are paired across responses.}
\label{tab:supp-flat}
\begin{tabular}{rccccc}
\toprule
Rank & Posterior prob. & Gaussian cov. & Hier. cov. & Gaussian disc. & Corrected disc. \\
\midrule
256 & 0.779 & 0.327 & 0.702 & 0.375 & 0.0066 \\
1,024 & 0.771 & 0.312 & 0.706 & 0.395 & 0.0056 \\
4,096 & 0.767 & 0.304 & 0.695 & 0.390 & 0.0022 \\
16,384 & 0.765 & 0.306 & 0.715 & 0.408 & 0.0005 \\
Limit & 0.763 & 0.289 & 0.711 & 0.422 & 0.0000 \\
\bottomrule
\end{tabular}

\end{table}
\subsection{Fourier simulations}\label{app:numerical-fourier}
The comparison in Section~\ref{sec:numerical-fourier-network} uses the bivariate design from Section~\ref{sec:multiscale} and the quadratic regions from Section~\ref{sec:conditional}.
In the bivariate model we use \(N=4J+1\) grid points per output, \(m=J/2\) and \(a=(1.12,1.08)\). Computation uses the retained Fourier coefficients. The output covariance matrices are
\[
 Q_1=\operatorname{diag}(0.50,0.05),\qquad
 Q_2=\begin{pmatrix}0.225&-0.15\\-0.15&0.225\end{pmatrix}.
\]
The ordered band weights are \((1.45,0.65),(0.90,1.40),(1.25,0.90),(0.65,1.25)\) on four equal consecutive frequency bands. The population stationarity equation in Proposition~\ref{prop:fourier} gives \(\delta=(0.589974,0.260641)\) to six decimal places. The eigenvalues of \(J_f/D\) are \(0.062409\) and \(0.083949\). The two columns of \(\{2(K_{a,j}+\Delta_j)\}^{1/2}\) give the sine and cosine mean vectors at frequency \(j\). The narrow weight uses the first \(J/32\) frequencies. The analytic variance ratios for the two broad metrics are \(0.1999474\) and \(0.1931882\). The narrow region has variance ratio \(0.01504035\). In the unscaled metrics, the additional covariance of the two broad quadratic losses divided by \(D\) is asymptotically
\[
 \begin{pmatrix}
 0.0793144&0.0456734\\
 0.0456734&0.0326712
 \end{pmatrix}.
\]
Its eigenvalues are approximately \(0.004710\) and \(0.107276\). The smaller eigenvalue accounts for \(4.2\%\) of the trace. Figure~\ref{fig:content} uses the fitted variance ratio averaged over responses for each displayed Fourier metric.

For each \(J\), \(1{,}024\) responses use seed \(532800+J\). The posterior mode is computed in log-scale coordinates using analytic gradients. For scale integration we evaluate the density over a \(33\)-by-\(33\) Gauss--Legendre grid in coordinates standardized by the fitted information, with each axis extending 11 local standard deviations. Characteristic function inversion uses 72 Gauss--Legendre nodes up to \(22/\sqrt{v_W}\). For the first 32 responses per rank we use a \(51\)-by-\(51\) grid, 14 local standard deviations, 108 inversion nodes and cutoff \(32/\sqrt{v_W}\). The largest difference between the checked conditional distribution function evaluations is \(9.3\times10^{-7}\). No checked coverage indicator changes. We report these as numerical sensitivity checks.

In a frequency group let \(n_g\) be the number of real bivariate coefficients sharing the covariance, \(Y_g\) their response matrix with observations as rows, and \(L_g=W_g^{1/2}\). Conditional on scale \(s\), diagonalize \(L_g H_{s,g}L_g\) with eigenvalues \(\lambda_{gi}\) and eigenvectors \(u_{gi}\). For the mixture center use \(b_{gi}=\|Y_g(H_{s,g}-\bar H_g)L_g u_{gi}\|^2\), where \(\bar H_g=\E[H_{S,g}\mid Y]\). Here \(H_{s,g}=I_2-(I_2+K_{s,g})^{-1}\) is the conditional covariance matrix and \(W_g\) the weight block in group \(g\). With \(t\) the real transform argument and \(\mathrm i^2=-1\), the log characteristic function of the group's conditional squared loss is
\[
 \sum_i\left\{-\frac{n_g}{2}\log(1-2\mathrm{i}t\lambda_{gi})
              +\frac{\mathrm{i}tb_{gi}}{1-2\mathrm{i}t\lambda_{gi}}\right\}.
\]
The fitted-center version replaces \(\bar H_g\) by \(H_{\hat s,g}\). The mixture characteristic function is the posterior scale average of the exponentiated sum of the group expressions. To obtain the moment-matched Gaussian comparator, rotate the rows of each \(Y_g\) so that only the first two rows in group \(g\) can be nonzero. Conditional-mean shifts act only on those rows, where we add their full cross-group covariance to the block covariance of the averaged conditional Gaussian. The remaining rows have covariance blocks \(L_g\bar H_g L_g\) with multiplicities \(n_g-2\). Each \(Y_g\) has rank two almost surely in the numerical design. The resulting Gaussian radial law is inverted on the same grid for characteristic function inversion.

\begin{table}[htbp]
\centering\scriptsize
\caption{Paired comparisons for \(J=128\). Content is mean full-posterior probability, gap is full minus moment-matched Gaussian frequentist coverage, and disagreement is the fraction of different coverage indicators relative to the full region.}
\label{tab:supp-fourier-128}
\begin{tabular}{llrrrrrr}
\toprule
Weight & Level & Gauss. prob. & Corr. prob. & Hier. cov. & Gauss. gap (SE) & Gauss. disc. & Corr. disc. \\
\midrule
Low, first metric & 0.5 & 0.506 & 0.507 & 0.450 & -0.013 (0.004) & 0.013 & 0.012 \\
Low, first metric & 0.8 & 0.782 & 0.803 & 0.819 & +0.027 (0.005) & 0.027 & 0.000 \\
Low, first metric & 0.9 & 0.880 & 0.900 & 0.910 & +0.015 (0.004) & 0.015 & 0.001 \\
Low, first metric & 0.95 & 0.933 & 0.948 & 0.962 & +0.016 (0.004) & 0.016 & 0.004 \\
Low, second metric & 0.5 & 0.505 & 0.507 & 0.453 & -0.006 (0.002) & 0.006 & 0.007 \\
Low, second metric & 0.8 & 0.783 & 0.803 & 0.818 & +0.022 (0.005) & 0.022 & 0.003 \\
Low, second metric & 0.9 & 0.881 & 0.900 & 0.916 & +0.021 (0.004) & 0.021 & 0.001 \\
Low, second metric & 0.95 & 0.934 & 0.949 & 0.965 & +0.016 (0.004) & 0.016 & 0.000 \\
Narrow, first metric & 0.5 & 0.502 & 0.502 & 0.480 & -0.005 (0.002) & 0.005 & 0.006 \\
Narrow, first metric & 0.8 & 0.799 & 0.801 & 0.821 & +0.001 (0.001) & 0.001 & 0.002 \\
Narrow, first metric & 0.9 & 0.899 & 0.900 & 0.930 & +0.002 (0.001) & 0.002 & 0.000 \\
Narrow, first metric & 0.95 & 0.949 & 0.950 & 0.972 & +0.001 (0.001) & 0.001 & 0.000 \\
\bottomrule
\end{tabular}

\end{table}
\begin{table}[htbp]
\centering\scriptsize
\caption{Paired comparisons for \(J=512\), with definitions as in the preceding table.}
\label{tab:supp-fourier-512}
\begin{tabular}{llrrrrrr}
\toprule
Weight & Level & Gauss. prob. & Corr. prob. & Hier. cov. & Gauss. gap (SE) & Gauss. disc. & Corr. disc. \\
\midrule
Low, first metric & 0.5 & 0.503 & 0.504 & 0.494 & -0.001 (0.001) & 0.001 & 0.001 \\
Low, first metric & 0.8 & 0.780 & 0.801 & 0.828 & +0.020 (0.004) & 0.020 & 0.002 \\
Low, first metric & 0.9 & 0.880 & 0.900 & 0.930 & +0.020 (0.004) & 0.020 & 0.000 \\
Low, first metric & 0.95 & 0.933 & 0.949 & 0.975 & +0.013 (0.004) & 0.013 & 0.000 \\
Low, second metric & 0.5 & 0.503 & 0.503 & 0.503 & -0.003 (0.002) & 0.003 & 0.005 \\
Low, second metric & 0.8 & 0.781 & 0.801 & 0.828 & +0.018 (0.004) & 0.018 & 0.000 \\
Low, second metric & 0.9 & 0.880 & 0.900 & 0.935 & +0.021 (0.004) & 0.021 & 0.000 \\
Low, second metric & 0.95 & 0.934 & 0.949 & 0.978 & +0.012 (0.003) & 0.012 & 0.002 \\
Narrow, first metric & 0.5 & 0.501 & 0.501 & 0.512 & -0.002 (0.001) & 0.002 & 0.002 \\
Narrow, first metric & 0.8 & 0.799 & 0.800 & 0.843 & +0.004 (0.002) & 0.004 & 0.000 \\
Narrow, first metric & 0.9 & 0.898 & 0.900 & 0.937 & +0.001 (0.001) & 0.001 & 0.000 \\
Narrow, first metric & 0.95 & 0.949 & 0.950 & 0.976 & +0.002 (0.001) & 0.002 & 0.000 \\
\bottomrule
\end{tabular}

\end{table}
\begin{table}[htbp]
\centering\scriptsize
\caption{Paired comparisons for \(J=2{,}048\), with definitions as in the preceding tables.}
\label{tab:supp-fourier-2048}
\begin{tabular}{llrrrrrr}
\toprule
Weight & Level & Gauss. prob. & Corr. prob. & Hier. cov. & Gauss. gap (SE) & Gauss. disc. & Corr. disc. \\
\midrule
Low, first metric & 0.5 & 0.501 & 0.502 & 0.461 & +0.000 (0.000) & 0.000 & 0.000 \\
Low, first metric & 0.8 & 0.780 & 0.801 & 0.824 & +0.024 (0.005) & 0.024 & 0.001 \\
Low, first metric & 0.9 & 0.879 & 0.900 & 0.924 & +0.020 (0.004) & 0.020 & 0.000 \\
Low, first metric & 0.95 & 0.933 & 0.949 & 0.971 & +0.018 (0.004) & 0.018 & 0.000 \\
Low, second metric & 0.5 & 0.501 & 0.502 & 0.479 & -0.001 (0.001) & 0.001 & 0.001 \\
Low, second metric & 0.8 & 0.780 & 0.801 & 0.836 & +0.029 (0.005) & 0.029 & 0.001 \\
Low, second metric & 0.9 & 0.880 & 0.900 & 0.938 & +0.022 (0.005) & 0.022 & 0.000 \\
Low, second metric & 0.95 & 0.934 & 0.950 & 0.974 & +0.013 (0.004) & 0.013 & 0.001 \\
Narrow, first metric & 0.5 & 0.500 & 0.501 & 0.468 & +0.000 (0.000) & 0.000 & 0.000 \\
Narrow, first metric & 0.8 & 0.798 & 0.800 & 0.824 & +0.003 (0.002) & 0.003 & 0.001 \\
Narrow, first metric & 0.9 & 0.898 & 0.900 & 0.925 & +0.000 (0.000) & 0.000 & 0.000 \\
Narrow, first metric & 0.95 & 0.949 & 0.950 & 0.964 & +0.000 (0.000) & 0.000 & 0.000 \\
\bottomrule
\end{tabular}

\end{table}

\subsection{Fixed-hyperprior simulations}\label{app:numerical-fixed}
For the fixed-hyperprior flat model, take \(\lambda=0.25\), \(b=0\), and \(2{,}048\) independent responses per rank with seed \(154320+r\). The baseline quadrature uses 160 log-scale Gauss--Legendre nodes within 14 curvature-standardized units of the fitted mode and 64 Gauss--Hermite nodes for the moment-matched Gaussian radius. On 64 responses per rank, refinement uses 256 nodes within 18 units and 100 Hermite nodes. The largest CDF change was \(7.94\times10^{-6}\), with zero checked changes in coverage indicators. At rank \(16{,}384\) the moment-matched Gaussian disagreement is \(0.2813\) and the corrected disagreement is \(0.0059\), each relative to the hierarchical posterior region on the same data. The paired Monte Carlo standard errors for the signed coverage differences there are \(0.0099\) and \(0.0017\).
\begin{table}[!htbp]
\centering\small
\caption{Flat spectrum with a fixed lognormal hyperprior at level \(0.90\). The posterior-probability column refers to the moment-matched Gaussian region, evaluated under the hierarchical posterior.}
\label{tab:supp-fixed}
\begin{tabular}{@{}rrrrr@{}}
\toprule
Rank & Posterior prob. & Gaussian cov. & Hier. cov. & Corrected cov. \\
\midrule
1,024 & 0.6380 & 0.5669 & 0.8682 & 0.8936 \\
4,096 & 0.6285 & 0.5684 & 0.8750 & 0.8872 \\
16,384 & 0.6254 & 0.6050 & 0.8862 & 0.8921 \\
Limit & 0.6220 & 0.6220 & 0.9000 & 0.9000 \\
\bottomrule
\end{tabular}

\end{table}

\subsection{Additional comparisons at fixed width ratios}\label{app:numerical-tv}

\begin{figure}[!htbp]
\centering
\includegraphics[width=.86\linewidth]{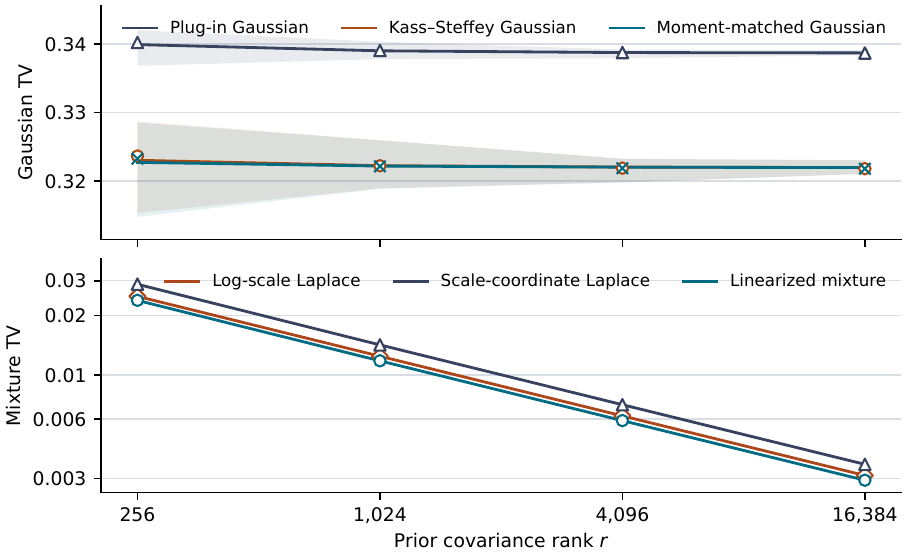}
\caption{Conditional total variation across ranks in the equal-eigenvalue model. Lines show means over \(64\) data vectors per rank, shaded ranges show empirical 10th and 90th percentiles, and markers give values for the fixed data norm. The Kass--Steffey and moment-matched distances nearly coincide at the displayed scale.}
\label{fig:tv}
\end{figure}

For \(\lambda=\kappa=0.25\), we compute total variation by integrating the projection parallel to \(Y\) and the squared norm on its orthogonal complement. Rotational invariance about \(Y\) makes their joint distance equal to the distance for the full vector. All six approximations use the same data, hierarchical posterior, fitted scale and observed Hessian. Table~\ref{tab:tv-numeric} fixes \(\|Y\|^2=r(1+\lambda)\), giving \(\hat s=1\). Figure~\ref{fig:tv} gives the mean and middle \(80\%\) of the conditional distances across \(64\) independent data vectors per rank.

\begin{table}[!htbp]
\centering\small
\caption{Total variation from \(\Pi_Y\) in the equal-eigenvalue model at \(\|Y\|^2=r(1+\lambda)\), with \(\lambda=\kappa=0.25\). Both Laplace mixtures use the exact conditional distribution of \(F\).}
\label{tab:tv-numeric}
\begin{tabular}{@{}rrrrrrr@{}}
\toprule
Rank & \(Q_Y^{\mathrm{plug}}\) & \(Q_Y^{\mathrm{KS}}\) & \(Q_Y^{\mathrm{MM}}\) & \(Q_Y^{\mathrm{Lap}}\) & \(Q_Y^{\mathrm{Lap},s}\) & \(Q_Y^{\mathrm{lin}}\) \\
\midrule
256 & 0.34022 & 0.32367 & 0.32328 & 0.02501 & 0.02883 & 0.02388 \\
1,024 & 0.33905 & 0.32225 & 0.32216 & 0.01246 & 0.01422 & 0.01181 \\
4,096 & 0.33876 & 0.32190 & 0.32188 & 0.00622 & 0.00708 & 0.00589 \\
16,384 & 0.33868 & 0.32182 & 0.32182 & 0.00311 & 0.00354 & 0.00294 \\
\bottomrule
\end{tabular}

\end{table}

At rank \(16{,}384\), the mean distances over the repeated data vectors are \(0.003540\) for the scale-coordinate Laplace mixture, \(0.003110\) for the log-scale Laplace mixture, and \(0.002942\) for the linearized mixture. The mean paired difference between the first two is \(0.000430\), with Monte Carlo standard error \(1.63\times10^{-6}\). The mean paired difference between the last two is \(0.000168\), with Monte Carlo standard error \(1.41\times10^{-7}\). Thus the coordinate change accounts for most of the difference between the scale-coordinate and linearized approximations in this design. The linearized mixture also changes the conditional mean and covariance. The comparison measures its net error. Proposition~\ref{prop:approximations} gives the log-scale mixture bound for general \(r_{\rm res}\). The integration and refinement checks follow here.

Here we give the calculation behind Figure~\ref{fig:tv} and the limiting score comparison in Proposition~\ref{prop:flat}.
In the full-posterior comparison, the fixed response has \(\|Y\|^2=r(1+\lambda)\). The repeated-response design uses \(\lambda=\kappa=0.25\), 64 draws per rank and seed \(82491+r\). The squared norm of the observed vector on the prior support is drawn from \(\chi^2_r(r\lambda)\), where \(\chi^2_d(\delta)\) denotes a noncentral chi-square law with \(d\) degrees of freedom and noncentrality \(\delta\). All six approximations use the same positive stationary fit and observed curvature. The exact posterior and all comparison laws are invariant under rotations fixing \(Y\). Conditional on the parallel projection and orthogonal squared norm, the orthogonal direction is uniform. Their joint two-coordinate TV distance equals the full-law distance. In the coordinates \(X=C^{-1/2}(F-\hat\mu)\), the parallel conditional density is normal and the squared orthogonal norm has a scaled \(\chi^2_{r-1}\) law. We standardize the latter by subtracting \(r-1\) and dividing by \(\sqrt{2(r-1)}\).

The full law uses a Gauss--Legendre integral on the log scale. The scale-coordinate Laplace mixture uses Gauss--Legendre integration on the intersection of the fixed interval \([1/16,16]\) with a standardized normal window. Its density is divided by the exact Gaussian probability of the truncation interval. The log-scale Laplace and the linearized mixture use Gauss--Hermite nodes. Base calculations use 240 Legendre scale nodes, log-scale half-width 17 fitted standard deviations, scale-coordinate Laplace half-width 12 and 100 Hermite nodes. Refinement uses 320 and 128 nodes, with corresponding half-widths 20 and 14. We integrate the two-coordinate densities on \([-14,14]\times[-26,26]\) and compare 384 with 640 outer nodes per axis for all fixed responses, and 256 with 512 for the first eight repeated responses per rank. The maximum refinement changes for the Gaussian laws were \(1.2\times10^{-4}\) on fixed responses and \(4.1\times10^{-4}\) on checked repeated responses. For the three mixture laws they were \(5.4\times10^{-7}\) and \(4.2\times10^{-6}\), respectively. The largest refined integrated-mass discrepancy was below \(4.5\times10^{-12}\).

For the limiting flat score comparison, the standardized linear score has the same marginal law under the full posterior and moment-matched Gaussian. Conditional on that score, integrate the difference of the two normal densities over the set on which the hierarchical limiting density is larger. Integrating over the linear score gives \(0.32178\). The quadratic score alone gives \(0.274\), and the plug-in comparison gives \(0.33866\). Extending integration from eight to ten standard deviations and tightening quadrature changes the first value by less than \(10^{-10}\).

\begin{table}[!t]
\centering\small
\caption{Joint total variation over the 64 paired responses per rank. MCSE is the Monte Carlo standard error of the mean. Differences subtract log-scale Laplace TV from the stated comparator's TV.}
\label{tab:supp-tv-sampling}
\begin{tabular}{@{}rlrrrr@{}}
\toprule
Rank & Approximation & Mean TV & MCSE & 10th pct. & 90th pct. \\
\midrule
256 & \(Q_Y^{\mathrm{plug}}\) & 0.339913 & \(2.73\times10^{-4}\) & 0.336823 & 0.342016 \\
 & \(Q_Y^{\mathrm{KS}}\) & 0.323046 & \(6.85\times10^{-4}\) & 0.315382 & 0.328707 \\
 & \(Q_Y^{\mathrm{MM}}\) & 0.322739 & \(7.04\times10^{-4}\) & 0.314801 & 0.328543 \\
 & \(Q_Y^{\mathrm{Lap}}\) & 0.025005 & \(3.40\times10^{-5}\) & 0.024693 & 0.025382 \\
 & \(Q_Y^{\mathrm{Lap},s}\) & 0.028788 & \(5.89\times10^{-5}\) & 0.028129 & 0.029276 \\
 & \(Q_Y^{\mathrm{lin}}\) & 0.023857 & \(2.53\times10^{-5}\) & 0.023620 & 0.024128 \\
1,024 & \(Q_Y^{\mathrm{plug}}\) & 0.339004 & \(1.17\times10^{-4}\) & 0.337797 & 0.340317 \\
 & \(Q_Y^{\mathrm{KS}}\) & 0.322261 & \(3.24\times10^{-4}\) & 0.318952 & 0.325984 \\
 & \(Q_Y^{\mathrm{MM}}\) & 0.322203 & \(3.26\times10^{-4}\) & 0.318892 & 0.325948 \\
 & \(Q_Y^{\mathrm{Lap}}\) & 0.012455 & \(8.41\times10^{-6}\) & 0.012353 & 0.012536 \\
 & \(Q_Y^{\mathrm{Lap},s}\) & 0.014217 & \(1.31\times10^{-5}\) & 0.014084 & 0.014369 \\
 & \(Q_Y^{\mathrm{lin}}\) & 0.011806 & \(6.54\times10^{-6}\) & 0.011726 & 0.011868 \\
4,096 & \(Q_Y^{\mathrm{plug}}\) & 0.338750 & \(6.77\times10^{-5}\) & 0.337928 & 0.339198 \\
 & \(Q_Y^{\mathrm{KS}}\) & 0.322059 & \(1.84\times10^{-4}\) & 0.319837 & 0.323269 \\
 & \(Q_Y^{\mathrm{MM}}\) & 0.322043 & \(1.85\times10^{-4}\) & 0.319810 & 0.323260 \\
 & \(Q_Y^{\mathrm{Lap}}\) & 0.006221 & \(2.32\times10^{-6}\) & 0.006206 & 0.006248 \\
 & \(Q_Y^{\mathrm{Lap},s}\) & 0.007085 & \(3.67\times10^{-6}\) & 0.007041 & 0.007110 \\
 & \(Q_Y^{\mathrm{lin}}\) & 0.005887 & \(1.80\times10^{-6}\) & 0.005876 & 0.005908 \\
16,384 & \(Q_Y^{\mathrm{plug}}\) & 0.338697 & \(3.63\times10^{-5}\) & 0.338364 & 0.339081 \\
 & \(Q_Y^{\mathrm{KS}}\) & 0.321982 & \(9.99\times10^{-5}\) & 0.321072 & 0.323047 \\
 & \(Q_Y^{\mathrm{MM}}\) & 0.321978 & \(1.00\times10^{-4}\) & 0.321066 & 0.323043 \\
 & \(Q_Y^{\mathrm{Lap}}\) & 0.003110 & \(6.35\times10^{-7}\) & 0.003103 & 0.003116 \\
 & \(Q_Y^{\mathrm{Lap},s}\) & 0.003540 & \(9.91\times10^{-7}\) & 0.003531 & 0.003550 \\
 & \(Q_Y^{\mathrm{lin}}\) & 0.002942 & \(4.94\times10^{-7}\) & 0.002936 & 0.002946 \\
256 & \(Q_Y^{\mathrm{Lap},s}\) minus \(Q_Y^{\mathrm{Lap}}\) & 0.003783 & \(9.23\times10^{-5}\) &  &  \\
256 & \(Q_Y^{\mathrm{lin}}\) minus \(Q_Y^{\mathrm{Lap}}\) & -0.001148 & \(9.06\times10^{-6}\) &  &  \\
1,024 & \(Q_Y^{\mathrm{Lap},s}\) minus \(Q_Y^{\mathrm{Lap}}\) & 0.001762 & \(2.15\times10^{-5}\) &  &  \\
1,024 & \(Q_Y^{\mathrm{lin}}\) minus \(Q_Y^{\mathrm{Lap}}\) & -0.000649 & \(1.88\times10^{-6}\) &  &  \\
4,096 & \(Q_Y^{\mathrm{Lap},s}\) minus \(Q_Y^{\mathrm{Lap}}\) & 0.000864 & \(5.98\times10^{-6}\) &  &  \\
4,096 & \(Q_Y^{\mathrm{lin}}\) minus \(Q_Y^{\mathrm{Lap}}\) & -0.000334 & \(5.23\times10^{-7}\) &  &  \\
16,384 & \(Q_Y^{\mathrm{Lap},s}\) minus \(Q_Y^{\mathrm{Lap}}\) & 0.000430 & \(1.63\times10^{-6}\) &  &  \\
16,384 & \(Q_Y^{\mathrm{lin}}\) minus \(Q_Y^{\mathrm{Lap}}\) & -0.000168 & \(1.41\times10^{-7}\) &  &  \\
\bottomrule
\end{tabular}

\end{table}

\subsection{Analysis of repeated reaction times}\label{app:numerical-sleep}

We use 144 reaction times on days 2--9 from 18 subjects in the \texttt{lme4} sleep-restriction dataset \cite{lme4,belenky}. The Gaussian model has independent subject-specific level and trend effects, with time centered at the mean study day. Orthogonal within-subject projections retain the level and trend coordinates and provide an independent residual-variance estimate under the model. Contrasts across subjects remove the two common regression coefficients, leaving 34 coordinates. We use reference standard deviations of 30 ms for the level and 5 ms/day for the trend. We compare independent lognormal scale priors with log standard deviation two and independent \(\chi^2_{34}/34\) scale priors. Tables~\ref{tab:sleepstudy} and~\ref{tab:sleepstudy-regions} use the same estimated residual standard deviation of \(25.53\) ms. In each row, \(\Pi_Y\) denotes the hierarchical posterior under the indicated prior.

For each subject define \(\boldsymbol t=(2,3,\ldots,9)^\top\) and \(\bar t=5.5\), the mean of these study days. An orthonormal basis for the within-subject intercept and trend is \(8^{-1/2}\mathbf1_8\) and \((\boldsymbol t-\bar t\mathbf1_8)/\sqrt{42}\), where \(\mathbf1_8\) is the eight-dimensional vector of ones. An orthonormal contrast across the 18 subjects removes the shared mean and trend, leaving two vectors of length 17. Under independent Gaussian subject level and slope effects at the centered day, the two response vectors, divided by the residual standard deviation \(\sigma>0\), have the hierarchical Gaussian block model in Section~\ref{sec:observation-model}. Their prior reference eigenvalues are \(8(30\,\mathrm{ms})^2/\sigma^2\) and \(42(5\,\mathrm{ms/day})^2/\sigma^2\), respectively, with the days in the design measured in days. The residual sum of squares from the \(18(8-2)=108\) orthogonal within-subject residual coordinates estimates \(\sigma^2\) independently of the two projected responses in this model. We condition all fits on this plug-in value and repeat the fixed-prior analysis at its endpoints of the \(95\%\) chi-squared interval for \(\sigma\) obtained by taking square roots of the endpoints for \(\sigma^2\).

\FloatBarrier
\begin{table}[!htbp]
\centering\small
\caption{Reaction-time analysis at the common plug-in residual standard deviation. The variance ratios refer to the level, trend and joint Euclidean regions, respectively. The final four columns give total variation from the hierarchical posterior under the indicated prior.}
\label{tab:sleepstudy}
\begin{tabular}{@{}lrrrrrrr@{}}
\toprule
Prior & \(\eta_{\rm lev}\) & \(\eta_{\rm tr}\) & \(\eta_{\rm joint}\) & \(Q_Y^{\mathrm{plug}}\) & \(Q_Y^{\mathrm{KS}}\) & \(Q_Y^{\mathrm{MM}}\) & \(Q_Y^{\mathrm{Lap}}\) \\
\midrule
Fixed lognormal & 0.0021 & 0.1142 & 0.0442 & 0.1493 & 0.0791 & 0.0750 & 0.0194 \\
\(\chi^2_{34}/34\) & 0.0012 & 0.0457 & 0.0156 & 0.0679 & 0.0424 & 0.0327 & 0.0171 \\
\bottomrule
\end{tabular}

\par\medskip
\caption{Hierarchical posterior probabilities of nominal \(90\%\) Euclidean credible regions for the reaction times. Level and trend each use 17 contrasts. The joint region uses all 34. Moment matching centers the region at \(\bar\mu\). The other three methods use \(\hat\mu\).}
\label{tab:sleepstudy-regions}
\begin{tabular}{@{}llrrrr@{}}
\toprule
Prior & Region & Plug-in & Kass--Steffey & Moment match & Adjusted \\
\midrule
Fixed lognormal & Level & 0.8969 & 0.9000 & 0.8999 & 0.8971 \\
 & Trend & 0.8758 & 0.9003 & 0.8939 & 0.8860 \\
 & Joint & 0.8842 & 0.9009 & 0.8970 & 0.8885 \\
\midrule
\(\chi^2_{34}/34\) & Level & 0.8988 & 0.9006 & 0.8999 & 0.8989 \\
 & Trend & 0.8934 & 0.9014 & 0.8963 & 0.8973 \\
 & Joint & 0.8961 & 0.9017 & 0.8985 & 0.8975 \\
\bottomrule
\end{tabular}
\end{table}

Under the fixed lognormal prior, the moment-matched region has posterior probability \(0.8999\) for the level, \(0.8939\) for the trend and \(0.8970\) for the joint vector (Table~\ref{tab:sleepstudy-regions}). The trend illustrates the distinction between the two tables. Moment matching gives a slightly smaller joint total variation distance than Kass--Steffey (\(0.0750\) versus \(0.0791\)), yet the Kass--Steffey trend region is closer to the nominal probability (\(0.9003\) versus \(0.8939\)). For the same trend, the plug-in and adjusted regions have posterior probabilities \(0.8758\) and \(0.8860\). Under the \(\chi^2_{34}/34\) prior, the moment-matched trend probability rises to \(0.8963\). These probabilities condition on the observed data and the estimated noise level.

At the endpoints of the residual standard deviation sensitivity interval, the fixed-prior distances range from \(0.051\) to \(0.136\) for Kass--Steffey and \(0.016\) to \(0.040\) for the log-scale Laplace mixture. These are posterior comparisons at each common plug-in noise level.

The posterior scales are independent conditional on the projected responses. We integrate each on the log-scale interval \([-28,12]\) using 360 Gauss--Legendre nodes and compare with 240 nodes. For each vector, the direction conditional on its parallel coordinate and orthogonal squared norm cancels from TV. Write \(p_i\) for the hierarchical density and \(q_i\) for the comparison density of the two retained statistics in block \(i=1,2\). To integrate the smaller of the two product densities pointwise, sort the second-block ratios \(p_2/q_2\) and locate the crossing \(q_1/p_1\) for each first-block grid point. Cumulative quadrature masses then integrate \(\min(p_1p_2,q_1q_2)\) over the product grid. Its complement to one gives total variation. We use 448 nodes per reduced coordinate and compare with 256. The code checks the sorted calculation against direct summation on a small tensor grid. Across the fits and noise sensitivities the maximum refined integrated-mass discrepancy is below \(3\times10^{-7}\), and the maximum quadrature change is below \(3.4\times10^{-6}\).

\paragraph*{Calculation of region probabilities}
For either block, let \(y\) denote the standardized contrast vector and \(\lambda\) the corresponding reference eigenvalue. Put \(h=s\lambda/(1+s\lambda)\), \(\bar h=\E[h\mid Y]\) and \(u_h=\Var(h\mid Y)\). The moment-matched block has mean \(\bar h y\) and covariance \(\bar h I_{17}+u_h yy^\top\). Its squared distance from \(\bar h y\) therefore has distribution
\[
 \bar h\, X_{16}+(\bar h+u_h\|y\|^2)X_1,
 \qquad X_{16}\sim\chi^2_{16},\quad X_1\sim\chi^2_1,
\]
with independent summands. We compute each Gaussian threshold from its weighted chi-squared law and obtain the adjusted threshold from \eqref{eq:correction}.

To evaluate the resulting region under \(\Pi_Y\), keep its center \(c\) fixed. Conditional on \(s,Y\), the squared distance from \(c\) in this block has law \(h\chi^2_{17}(\|hy-c\|^2/h)\), where the argument is the noncentrality parameter. We integrate over the scale posterior. For the joint region we convolve the independent block losses, using a single threshold for their sum. Refining the log-scale and convolution quadratures from \(240\) and \(128\) nodes to \(360\) and \(192\), respectively, changed the entries of Table~\ref{tab:sleepstudy-regions} by less than \(2\times10^{-6}\). As a check, we repeated the probability calculation with eight independent Sobol scrambles of \(2^{16}\) points each. The largest absolute difference from quadrature was below \(0.00025\). The computational results include the standard errors across scrambles.
\FloatBarrier

\section{Proofs of the main results}\label{app:proofs}

\subsection{Posterior moments and fitted scales}\label{app:proof-scales}

\begin{details}
\begin{proof}[Derivation of the posterior moments]
Given \(S=s\), \((F^\top,Y^\top)^\top\) is centered Gaussian with covariance
\[
 \begin{pmatrix}K_s&K_s\\ K_s&I_n+K_s\end{pmatrix}.
\]
The lower-right block gives the marginal density \(p_s\), so Bayes' formula yields \(\pi_n(ds\mid Y)\). By Gaussian conditioning, the conditional mean and covariance of \(F\) are \(K_sR_sY\) and \(K_s-K_sR_sK_s\). Since \(K_sR_s=I_n-R_s\), these are \(H_sY\) and \(H_s\). This calculation uses the inverse of \(I_n+K_s\), which exists for singular \(K_s\) as well.

Integrating the conditional Gaussian probability of each Borel set against \(\pi_n(ds\mid Y)\) gives the first line of \eqref{eq:posterior-mixture}. Iterated expectation gives the second. For the third, use
\[
 F-\bar\mu=(F-H_SY)+(H_SY-\bar\mu).
\]
The conditional expectation of the first summand given \((Y,S)\) is zero. Consequently the cross-covariance vanishes and the two covariance terms are as stated.
\end{proof}
\end{details}

\begin{details}
\paragraph*{Bounds for the fitted scales}
Throughout the proofs, (a.1)--(a.3) denote the conditions preceding Theorem~\ref{thm:global}. We repeat them at Proposition~\ref{prop:fit} for the scale calculations.
\paragraph*{Gaussian probability tools}
\begin{lemma}[Quadratic forms and comparison of Gaussian laws]\label{lem:gaussian}
Let \(Z\sim\N(0,I_d)\) and let \(A,B\) be symmetric \(d\times d\) matrices. Then
\[
 \E(Z^\top AZ)=\tr A,\qquad
 \Cov(Z^\top AZ,Z^\top BZ)=2\tr(AB).
\]
The centered quadratic forms have zero covariance with \(b^\top Z\) for every \(b\in\R^d\). For positive definite \(C_1,C_2\) and means \(m_1,m_2\), the Gaussian relative entropy is
\begin{equation}\label{eq:entropy}
 2\KL\{\N(m_1,C_1)\|\N(m_2,C_2)\}
 =\tr(C_2^{-1}C_1)-d-\log\det(C_2^{-1}C_1)
       +\|C_2^{-1/2}(m_1-m_2)\|^2 .
\end{equation}
If the eigenvalues of \(C_1\) and \(C_2\) lie in a common compact subset of \((0,\infty)\), their Gaussian distributions have total variation distance bounded by a constant times
\(\|C_1-C_2\|_{\Frob}+\|m_1-m_2\|\). The constant is independent of \(d\).
\end{lemma}
\begin{proof}
For the first identity use \(\E[ZZ^\top]=I_d\). The fourth Gaussian moment is \(\E[Z_iZ_jZ_kZ_l]=\delta_{ij}\delta_{kl}+\delta_{ik}\delta_{jl}+\delta_{il}\delta_{jk}\), where \(\delta_{ij}=\mathbf1_{\{i=j\}}\). The first pairing gives the product of the traces and the other two give \(\tr(AB)\) each. The covariance with \(b^\top Z\) vanishes by symmetry. Equivalently \(Z^\top AZ\) has the law \(\sum_i\lambda_i Z_i^2\), where \(\lambda_i\) are the eigenvalues of \(A\), also when \(A\) is indefinite. To get \eqref{eq:entropy}, take the expectation of the difference of the two log Gaussian densities under the first law. The trace and determinant contribution is the sum of \(x-1-\log x\) over the eigenvalues \(x\) of \(C_2^{-1/2}C_1C_2^{-1/2}\). On a compact positive interval this quantity is bounded by a constant times \((x-1)^2\). Pinsker's inequality, \(\TV\le\sqrt{\KL/2}\), gives the stated bound. For completeness, at any event the log-sum inequality bounds the relative entropy below by the relative entropy between the two Bernoulli event probabilities. As a function of its first probability this Bernoulli entropy has second derivative \(1/[x(1-x)]\ge4\) and has minimum zero at the second probability. It is therefore at least twice the squared probability gap. Taking the supremum over events proves the inequality.
\end{proof}

\paragraph*{Normal approximation for Gaussian quadratic forms}
Let \(\lambda_i\) be the eigenvalues of the coefficient matrix. The centered quadratic form is distributed as \(\sum_i\lambda_i(Z_i^2-1)\), for independent \(Z_i\sim\N(0,1)\). Its characteristic function is the product of \(e^{-it\lambda_i}(1-2it\lambda_i)^{-1/2}\). When \(\max_i|\lambda_i|\to0\) and \(\sum_i\lambda_i^2=O(1)\), its logarithm at any fixed \(t\) equals \(-t^2\sum_i\lambda_i^2+O_t(\max_i|\lambda_i|\sum_i\lambda_i^2)\). This follows by expanding the logarithm term by term. It yields a centered normal limit whenever the variance \(2\sum_i\lambda_i^2\) converges, including the point mass at zero. For a scalar standardized form with variance \(2\sum_i\lambda_i^2>0\), the Berry--Esseen inequality bounds the Kolmogorov distance to the standard normal by a constant times \(\max_i|\lambda_i|/(\sum_i\lambda_i^2)^{1/2}\), since \(\E|Z_i^2-1|^3\) is finite and \(\sum_i|\lambda_i|^3\le\max_i|\lambda_i|\sum_i\lambda_i^2\).
\begin{lemma}[Uniform likelihood and posterior mean bounds]\label{lem:box}
Suppose (a.1) holds. Then the derivatives of \(\ell_Y\)
of orders one to three are \(O_{P_f}(D)\) uniformly on \(\mathcal S\), with expectations \(O(D)\).
At each deterministic \(s\in\mathcal S\), the centered derivatives are
\(O_{P_f}(\sqrt D)\). In addition,
\begin{equation}\label{eq:objective-box}
 \sup_{s\in\mathcal S}\left|\ell_Y(s)-\ell_Y(\mathbf1)-\E_f\{\ell_Y(s)-\ell_Y(\mathbf1)\}\right|
 =o_{P_f}(D).
\end{equation}
The derivatives of \(H_s\) and the error of the conditional posterior mean satisfy
\begin{align}
 \|\partial^k H_s\|_1&=O(D),&
 \|(\partial^k H_s)Y\|&=O_{P_f}(\sqrt D),&
 \|(\partial^k H_s)f\|&=O(\sqrt D)
 \quad(k=1,2),\label{eq:absolute-derivs}
\end{align}
\begin{equation}\label{eq:estimator-envelope}
               \sup_{s\in\mathcal S}\|H_sY-f\|=O_{P_f}(\sqrt D).
\end{equation}
Here \(\partial^k\) stands for any mixed derivative of order \(k\), and the norm bounds for \(H_s\) are uniform on \(\mathcal S\).
\end{lemma}
\begin{proof}
\textit{Derivative bounds.}
To compare derivatives at different values of \(s\), we use \(I_n+K_s\asymp I_n+K\) for \(s\in\mathcal S\). Put \(B_j=R^{1/2}K_jR^{1/2}\), \(z=R^{1/2}Y\), and
\[
  J_s^0=\left(I+\sum_j(s_j-1)B_j\right)^{-1},\qquad
  R_s=R^{1/2}J_s^0R^{1/2}.
\]
The matrices \(B_j\) are positive semidefinite with \(\sum_jB_j=H\) and \(B_j\preceq H\). The resolvent \(J_s^0\) is uniformly bounded in operator norm. Write \(\sum_j(s_j-1)B_j=H^{1/2}B_s^\circ H^{1/2}\) where \(B_s^\circ\) has bounded norm on \(\mathcal H\). Multiplying \(J_s^0=I-J_s^0H^{1/2}B_s^\circ H^{1/2}\) on the left by \(H^{1/2}\) shows that
\[
                \|H^{1/2}J_s^0z\|\lesssim\|H^{1/2}z\|.
\]
The derivative in a coordinate is \(\partial_jR_s=-R_sK_jR_s\). Repeated differentiation sums over all permutations \(\sigma\) of \((1,\ldots,k)\).
\begin{equation}\label{eq:ordered}
 \partial_{j_1}\cdots\partial_{j_k}R_s
 =(-1)^k\sum_{\sigma} R_s K_{j_{\sigma(1)}}R_s
                           \cdots K_{j_{\sigma(k)}}R_s .
\end{equation}
The products have the indicated order even when the components do not commute. After standardization at \(s=\mathbf1\) each such product has the form \(R^{1/2}J_s^0 B_{j_1}J_s^0\cdots B_{j_k}J_s^0 R^{1/2}\) with the corresponding ordering. Factor the first and last components as \(B_j=H^{1/2}T_jH^{1/2}\), with \(0\preceq T_j\preceq I\) on \(\mathcal H\). In a product applied to \(Y\), the rightmost \(H^{1/2}\) acts on \(J_s^0 z\), so the norm of the product is bounded by a constant times \(\|H^{1/2}z\|\). The same argument with \(R^{1/2}f\) in place of \(z\) gives the deterministic vector bound. Each product has trace norm \(O(D)\) since one component contributes \(\tr B_j\le\tr H\le\log\det(I+K)=O(D)\) and the other factors have bounded norm. Also \(\E_f(z^\top Hz)=O(D)\) by (a.1). Its variance is \(O(D)\) by Lemma~\ref{lem:gaussian}, since the quadratic coefficient has bounded operator norm and trace \(O(D)\) and the linear coefficient has norm \(O(\sqrt D)\). These give the stated orders for the vector products, including with \(Y\) replaced by \(f\).

\textit{Centering and uniformity.}
The first log determinant derivative is \(\tr(R_sK_j)\). Higher derivatives insert further factors from \eqref{eq:ordered}. Their traces contain at least one \(B_j\), so all orders under consideration are \(O(D)\). The absolute values of quadratic derivatives are bounded by a constant times \(z^\top Hz\) by factoring the first and last \(B_j\) matrices in each product. Each centered derivative evaluated at fixed \(s\) has variance \(O(D)\), using the bounded operator norm, trace-norm bound, and \(\|R^{1/2}f\|^2\lesssim D\) in the quadratic and linear parts. The same pointwise variance bound applies to the centered log-likelihood difference relative to \(\mathbf1\), using \(J_s^0-I=-J_s^0H^{1/2}B_s^\circ H^{1/2}\), which again contains a trace-norm factor of order \(D\). On a finite \(\epsilon\)-net of \(\mathcal S\) the maximum of these differences is \(O_{P_f}(\sqrt D)\) for fixed \(\epsilon\). The first derivative bound makes the log-likelihood increment to the nearest net point \(O_{P_f}(D\epsilon)\), also after centering. Divide by \(D\), send \(n\) to infinity, then send \(\epsilon\) to zero to get \eqref{eq:objective-box}.

\textit{Estimation error.} Since \(H_s=I_n-R_s\), \(H_sY-f=H_s\xi-R_sf\). On \(\mathcal S\) \(R_s\preceq cR\) and \(R_s^2\preceq R_s\), so \(\|R_sf\|=O(\sqrt D)\) uniformly. The bounds \(0<l_j\le s_j\le u_j\) give \(H_s\preceq c'H\) by the monotonicity and scalar rescaling of \(K\mapsto I-(I+K)^{-1}\). Thus \(\|H_s\xi\|^2\le \xi^\top H_s\xi\le c'\xi^\top H\xi=O_{P_f}(D)\), which proves \eqref{eq:estimator-envelope}.
\end{proof}

\begin{proposition}[Sampling expansion of the covariance scale estimator]\label{prop:fit}
Suppose the following conditions hold.
\begin{enumerate}
 \modelhypothesis
 \priorhypothesis
 \populationhypothesis
\end{enumerate}
With sampling probability tending uniformly to one, \(V_Y\) has a unique minimizer \(\hat s\) in the interior of \(\mathcal S\) and \(J_Y\) is positive definite. The following bounds hold uniformly.
\begin{align}
 \hat s-a&=J_f^{-1}\{\nabla\ell_Y(a)-\E_f\nabla\ell_Y(a)\}
                +O_{P_f}(D/\nu^2),\label{eq:fit}\\
 \|\hat s-a\|&=O_{P_f}(\sqrt D/\nu),\qquad
 \|J_Y-J_f\|_{\op}=O_{P_f}(\sqrt D),\qquad J_Y\asymp\nu I_p .\label{eq:fit-rates}
\end{align}
The matrix comparison \(J_Y\asymp\nu I_p\) holds with probability tending uniformly to one. In the concentrating prior case, if \(m/D\to\infty\) then (a.3) follows from (a.1)--(a.2), and \(\|a-\mathbf1\|=O(D/m)\) and \(J_Y/m\pto I_p/2\).
\end{proposition}
\begin{proof}
\textit{Localization.} After subtracting the respective values at \(\mathbf1\), the sample criterion \(V_Y\) and the population criterion \(V_f\) differ by \(o_{P_f}(D)=o_{P_f}(\nu)\) uniformly by \eqref{eq:objective-box}. The population separation condition in (a.3) implies that all sample minimizers converge to \(a\) in probability. At \(a\), \(\nabla^2 V_Y(a)-J_f=O_{P_f}(\sqrt D)\) by Lemma~\ref{lem:box}, since the prior term is deterministic. The proof of Lemma~\ref{lem:box} bounds the third derivative of \(\ell_Y\) uniformly by a constant times \(D+z^\top Hz\). Since \(\E_f(z^\top Hz)=O(D)\) and \(\Var_f(z^\top Hz)=O(D)\), this bound is at most a fixed multiple of \(D\) with probability tending to one. The third derivatives of \(U_n\) on \(\mathcal S\) are \(O(\nu)\). On a fixed small convex neighborhood of \(a\) the sample Hessian is therefore bounded above and below by positive multiples of \(\nu I_p\). The bound is uniform on this neighborhood, while all global minimizers on \(\mathcal S\) are in it with probability tending to one. This proves uniqueness and interiority.

\textit{Expansion at the population minimizer.} Because \(\nabla V_f(a)=0\), \(\nabla V_Y(a)=-\{\nabla\ell_Y(a)-\E_f\nabla\ell_Y(a)\}\). Its norm is \(O_{P_f}(\sqrt D)\). Strong convexity applied to the first-order condition at \(\hat s\) gives \(\|\hat s-a\|\lesssim \|\nabla V_Y(a)\|/\nu\). Expanding that condition about \(a\) gives
\[
 0=-\{\nabla\ell_Y(a)-\E_f\nabla\ell_Y(a)\}+J_f(\hat s-a)
       +O_{P_f}\{\sqrt D\,\|\hat s-a\|+\nu\|\hat s-a\|^2\}.
\]
Both remainder terms are \(O_{P_f}(D/\nu)\). Inversion of \(J_f\) proves \eqref{eq:fit}. The Hessian changes from \(a\) to \(\hat s\) by \(O_{P_f}(\nu\|\hat s-a\|)\), which proves \eqref{eq:fit-rates}.

\textit{The case \(m/D\to\infty\).} For independent \(\chi_m^2/m\) scales, \(U_n(s)=(m/2)\sum_j(s_j-\log s_j)\) up to a constant. The Hessian of \(U_n\) has order \(m\) on \(\mathcal S\), and its gradient vanishes at \(\mathbf1\). Both derivatives of the expected log-likelihood are \(O(D)\). When \(D/m\to0\), \(V_f\) is strongly convex on \(\mathcal S\) with Hessian at least \(c m I_p\). Its gradient at \(\mathbf1\) has order \(D\). For the minimizer on the closed rectangle, \(V_f(a)\le V_f(\mathbf1)\); the strong convexity bound therefore gives
\[
  \tfrac12 c m\|a-\mathbf1\|^2
  \le -\nabla V_f(\mathbf1)^\top(a-\mathbf1)
  \le C D\|a-\mathbf1\|.
\]
Hence \(\|a-\mathbf1\|=O(D/m)\) uniformly. The point \(\mathbf1\) is a fixed positive distance from the boundary, so \(a\) is interior for all sufficiently large \(n\). Strong convexity gives the separation in (a.3). Inserting \(\hat s\to\mathbf1\) in the Hessian of \(U_n\) and applying the log-likelihood derivative bound gives the limit for \(J_Y/m\).
\end{proof}

\begin{proposition}[Laplace approximation and posterior moment bounds]\label{prop:scalelaplace}
Suppose the scale prior and the population criterion satisfy (a.1)--(a.3) of Proposition~\ref{prop:fit}. Let \(p_{\Delta\mid Y}\) be the conditional density of \(\Delta_n=\sqrt\nu(S-\hat s)\) given \(Y\), and let \(\varphi_{0,\nu\Omega}\) be the density of \(\N(0,\nu\Omega)\). Then, for \(0\le k\le4\), uniformly in \(f\),
\begin{equation}\label{eq:weighted}
 \int(1+\|w\|^k)|p_{\Delta\mid Y}(w)-\varphi_{0,\nu\Omega}(w)|\,dw=O_{P_f}(\nu^{-1/2}).
\end{equation}
In particular,
\begin{align}
 \E[S-\hat s\mid Y]&=O_{P_f}(\nu^{-1}),&
 \E[\|S-\hat s\|^k\mid Y]&=O_{P_f}(\nu^{-k/2})\quad (1\le k\le4),\label{eq:scalemoments}\\
 \Cov(S\mid Y)&=\Omega+O_{P_f}(\nu^{-3/2}).\notag
\end{align}
With \(\hat t=\log\hat s\), \(\Lambda=\diag(\hat s)\), and \(J_{Y,t}=\Lambda J_Y\Lambda\), one has
\begin{equation}\label{eq:loglaplace}
 \TV\{\law(\log S\mid Y),\N(\hat t,J_{Y,t}^{-1})\}
 =O_{P_f}(\nu^{-1/2}).
\end{equation}
The same assumptions give
\begin{equation}\label{eq:momentbounds}
 \|\bar\mu-H_{\hat s}Y\|=O_{P_f}(\sqrt D/\nu),\qquad
 \|\bar C-H_{\hat s}\|_1=O_{P_f}(D/\nu).
\end{equation}
\end{proposition}
\begin{proof}
\textit{1. Posterior mass outside the parameter rectangle.}
For the concentrating prior, Chernoff's bound for \(\chi_m^2/m\) gives \(\pi_n(\mathcal S^c)\le2p e^{-mI_*}\) with \(I_*\) from (a.2). The prior has uniformly bounded moments through order eight. Define \(A_Y=\int p_s(Y)/p_f(Y)\,\pi_n(ds)\) and
\[
 B_{Y,k}=\int_{\mathcal S^c}(1+\|s\|^k)p_s(Y)/p_f(Y)\,\pi_n(ds).
\]
Then \(\E_f B_{Y,k}\lesssim e^{-mI_*/2}\) by Cauchy--Schwarz and \(\E_f[p_s(Y)/p_f(Y)]=1\). The prior puts probability bounded below on the ball of radius \(m^{-1/2}\) about \(\mathbf1\), by the fixed-dimensional chi-square central limit theorem. On this ball Lemma~\ref{lem:box} gives \(p_s(Y)/p_{\mathbf1}(Y)\ge e^{-CD/\sqrt m}\) with probability tending to one. Moreover, direct subtraction of the two Gaussian log densities gives
\[
 \log\frac{p_{\mathbf1}(Y)}{p_f(Y)}
 =-\tfrac12\log\det(I+K)-\tfrac12 f^\top Rf-\xi^\top Rf+\tfrac12\xi^\top H\xi.
\]
The linear term has standard deviation at most \((f^\top Rf)^{1/2}=O(\sqrt D)\), while the last term is nonnegative. Thus \(A_Y\ge e^{-(C_0+2)D}\) with probability tending to one. Condition (a.1) also implies \(\|f\|^2\le(f^\top Rf)\det(I+K)\), as the largest eigenvalue of \(I+K\) is at most its determinant. Hence \(1+n+\|Y\|^2\le e^{(C_0+2)D}\) with probability tending to one. By the strict inequality on \(I_*\) in (a.2) and Markov's inequality,
\begin{equation}\label{eq:tail}
 (1+n+\|Y\|^2)\int_{\mathcal S^c}(1+\|s\|^k)\pi_n(ds\mid Y)
                 =O_{P_f}(e^{-c'\nu}),\qquad k\le4 ,
\end{equation}
for some \(c'>0\). This follows by taking \(c'<I_*/2-2(C_0+2)/c_0\).

For the fixed prior, a ball of radius \(D^{-1/2}\) about \(\hat s\) contributes at least \(cD^{-p/2}e^{\ell_Y(a)}\) to the likelihood integrated against the prior. The Hessian and the third derivatives bound the increase in \(V_Y\) on this ball. Use \(V_Y(\hat s)\le V_Y(a)\), boundedness of \(U_n(a)\), and the factor \(\prod_j s_j^{-1}\), which is bounded below on the ball. The log-likelihood separation in \eqref{eq:fixed-gap} makes the weighted numerator at most a constant times \(e^{\ell_Y(a)-c_1D}\). When \(w=0\) use the prior fourth moment. When \(w(s)=4\log(1+\|s\|)\), use \((1+\|s\|^k)e^{-w(s)}\le2\). Since \(\E_f\|Y\|^2=n+\|f\|^2\), the assumed logarithmic growth and Markov's inequality give \(P_f\{\log(1+n+\|Y\|^2)>\epsilon D\}\to0\) for every \(\epsilon>0\). Taking \(\epsilon<c_1/4\) gives \eqref{eq:tail} also in this regime.

\textit{2. Laplace approximation in \(s\).}
Let \(w=\sqrt\nu(s-\hat s)\) and restrict first to a sufficiently small fixed ball about \(\hat s\). By Proposition~\ref{prop:fit}, this ball is contained in \(\mathcal S\) with probability tending to one. The first derivative vanishes at \(\hat s\), so Taylor expansion gives
\[
 V_Y(s)-V_Y(\hat s)
   =\tfrac12 w^\top(J_Y/\nu)w+O(\nu^{-1/2}\|w\|^3).
\]
The factor \(\prod_j s_j^{-1}\) in the density in \(ds\) changes by at most \(O(\nu^{-1/2}\|w\|)\) from its value at \(\hat s\). On a sufficiently small fixed ball in \(s\), both the exact and quadratic exponents are bounded below by \(c\|w\|^2\). Apply \(|e^{-x}-e^{-y}|\le|x-y|(e^{-x}+e^{-y})\), then integrate against \(1+\|w\|^k\). The error is \(O_{P_f}(\nu^{-1/2})\). On the part of \(\mathcal S\) outside that neighborhood, (a.3), \eqref{eq:objective-box}, and consistency imply \(V_Y(s)-V_Y(\hat s)\gtrsim\nu\) with probability tending to one. The corresponding weighted posterior integral is exponentially small, even after dividing by a normalizing integral of order \(\nu^{-p/2}\) in \(s\). Equation~\eqref{eq:tail} controls the part outside \(\mathcal S\). The Gaussian integral in \(w\) is bounded above and away from zero by \(J_Y\asymp\nu I_p\). The same bounds hold for the local posterior integral by the approximation just established. The error in the normalizing constants is at most the unweighted integral error and the two tail errors. Dividing by the normalizers therefore gives \eqref{eq:weighted}. Taking moments in \(w\), then scaling back to \(s\), gives \eqref{eq:scalemoments}. In particular the normal in \(w\) is centered, so only the weighted density error contributes to the mean of \(S-\hat s\), giving order \(\nu^{-1}\).

\textit{3. Laplace approximation in \(t=\log s\).}
For \(t=\log s\) the density in \(dt\) is proportional to \(e^{-V_Y(e^t)}\). The Hessian is
\[
 \diag(s)\nabla^2 V_Y(s)\diag(s)+\diag\{s_j\partial_j V_Y(s)\}_{j=1}^p .
\]
The last diagonal term vanishes at the interior minimizer \(\hat s\). Thus the curvature there is \(J_{Y,t}\), with \(J_{Y,t}^{-1}=\Lambda^{-1}\Omega\Lambda^{-1}\). In these coordinates the factor \(\prod_j s_j^{-1}\) has already been absorbed into the measure. The same Taylor integration with \(k=0\) applies on a small fixed log-scale ball, since the third derivatives in \(t\) are \(O_{P_f}(\nu)\) there and the tails are controlled as in Step 2. This gives \eqref{eq:loglaplace}.

\textit{4. Posterior moments of \(F\).}
Taylor-expand \(H_SY\) and \(H_S\) about \(\hat s\) on \(\mathcal S\). For the mean, the first and second derivatives have norm \(O_{P_f}(\sqrt D)\) by \eqref{eq:absolute-derivs}. Their integrated linear and second-order contributions are \(O_{P_f}(\sqrt D/\nu)\) by \eqref{eq:scalemoments}. For the posterior expectation \(\E[H_S\mid Y]\) the same calculation in trace norm gives \(O_{P_f}(D/\nu)\), since the derivatives of \(H_s\) have trace norm \(O(D)\). The covariance of the conditional means has trace at most \(\E[\|(H_S-H_{\hat s})Y\|^2\mid Y]=O_{P_f}(D/\nu)\). Equation~\eqref{eq:tail} bounds the contributions outside \(\mathcal S\), using \(0\preceq H_s\preceq I_n\). Substitute these bounds into \eqref{eq:posterior-mixture}.
\end{proof}

\end{details}

\subsection{Joint approximation in total variation}\label{app:proof-global}

\begin{details}
Let \(Q_Y^{\mathrm{Lap},s}\) be the mixture of \(\Pi_{Y,s}\) with \(s\sim\N(\hat s,\Omega)\) conditioned to lie in a fixed compact rectangle in \((0,\infty)^p\). Define \(Q_Y^{\mathrm{lin}}\) as the conditional distribution given \(Y\) of
\begin{equation}\label{eq:linearized-law}
 \hat\mu+M\delta+C^{1/2}\left(I+\tfrac12\sum_{j=1}^p\delta_j E_j\right)Z ,
 \qquad \delta\sim\N(0,\Omega),\quad Z\sim\N(0,I_{\mathcal H})
\end{equation}
where \(\delta\) and \(Z\) are independent given \(Y\). This approximation uses the first derivatives of the conditional mean and of the square root of the standardized conditional covariance at \(s=\hat s\).
\end{details}

\begin{details}
\begin{proof}[Proof of Theorem~\ref{thm:global}]
The final bound between the two approximations is Proposition~\ref{prop:approximations}(ii), proved below without using this theorem. We prove (i) in Steps 1--3, (iii) in Steps 4--5, and (ii) in Step 6. All probabilities in Steps 1--3 until the uniformity argument refer to distributions conditional on the chosen observations. We use the derivative bounds of Lemma~\ref{lem:relative} and the approximation and information bounds proved in Steps 1--4 of the proof of Proposition~\ref{prop:approximations}.

\textit{1. Conditional log-density expansion.}
For \(r_{\rm res}=O(\nu)\), first fix a sequence of observations along which the preceding bounds hold and \(J_\mu\to A\), \(J_\Sigma\to B\). We return to sampling probability at the end of Step 3. Put \(\theta=\Omega^{-1/2}(s-\hat s)\). The posterior law of this standardized displacement is within \(o(1)\) in total variation of \(\N(0,I_p)\) by \eqref{eq:weighted}. Restrict for now to \(\|\theta\|\le T\) with \(T\) fixed. The excluded posterior probability is bounded by the corresponding Gaussian tail plus \(o(1)\). Let \(\Xi(\theta)=\sum_j\theta_j\Xi_j\). Lemma~\ref{lem:relative}, Taylor expansion, and \(\Omega\asymp\nu^{-1}I_p\) show that the conditional Gaussian at \(s=\hat s+\Omega^{1/2}\theta\), in \(X\) coordinates, differs by \(o(1)\) in TV from
\[
                 \N(L\theta,I+\Xi(\theta)).
\]
Indeed the Frobenius covariance remainder is \(O(\sqrt{r_{\rm res}}/\nu)=o(1)\), the mean remainder is \(O(\sqrt D/\nu)=o(1)\), and the approximating covariance is positive definite since \(\|\Xi(\theta)\|_{\op}\lesssim_T\nu^{-1/2}\).

Write \(Q_{\rm ref}=\N(0,I_{\mathcal H})\). The log ratio for this component under \(Q_{\rm ref}\) is
\[
 -\tfrac12\log\det(I+\Xi(\theta))
 -\tfrac12(X-L\theta)^\top(I+\Xi(\theta))^{-1}(X-L\theta)
 +\tfrac12X^\top X .
\]
Expanding the determinant and inverse yields
\begin{equation}\label{eq:local-score-ratio}
     \theta^\top(U+V)-\tfrac12\theta^\top(J_\mu+J_\Sigma)\theta+o_{Q_{\rm ref}}(1)
\end{equation}
uniformly on the ball. To see the quadratic covariance coefficient, the determinant contributes \(+\tr(\Xi(\theta)^2)/4\) and the second-order inverse term contributes \(-X^\top\Xi(\theta)^2X/2\). Their deterministic sum is \(-\tr(\Xi(\theta)^2)/4=-\theta^\top J_\Sigma\theta/2\). The centered part has standard deviation \(O(\|\Xi(\theta)\|_{\op}\|\Xi(\theta)\|_{\Frob})=o(1)\), since the Frobenius norms are bounded by the score bounds. The third-order determinant remainder is \(O(\|\Xi(\theta)\|_{\op}\|\Xi(\theta)\|_{\Frob}^2)\). The third-order quadratic remainder is bounded by a constant times \(\|\Xi(\theta)\|_{\op}X^\top\Xi(\theta)^2X\). The latter quadratic form is uniformly \(O_{Q_{\rm ref}}(1)\) because it is bounded by \(T^2\sum_j\|\Xi_jX\|^2\). To bound the mixed term uniformly, put \(b=L\theta\) and \(G=\Xi(\theta)\). Use
\[
 X^\top\{(I+G)^{-1}-I\}b=-X^\top Gb+X^\top G(I+G)^{-1}Gb .
\]
The first term is a polynomial with \(p^2\) coefficients of the form \(X^\top\Xi_jL_{\cdot k}\), each with variance \(O(\nu^{-1})\). The second term is bounded in absolute value by
\(\|GX\|\|(I+G)^{-1}\|_{\op}\|G\|_{\op}\|b\|\), which is \(O_{Q_{\rm ref}}(\nu^{-1/2})\) uniformly on the ball. The change in \(b^\top(I+G)^{-1}b\) from \(b^\top b\) is \(O(\nu^{-1/2})\) there. The centered second-order quadratic term also has finitely many polynomial coefficients, each with variance \(o(1)\). These bounds give the asserted uniform remainder.

\textit{2. Joint limiting distribution of the scores under the reference law.}
Let \(P_L^\circ\) be the orthogonal projection onto \(\ran L\). The difference
\(\Xi_j-(I-P_L^\circ)\Xi_j(I-P_L^\circ)\) has rank at most \(2p\) and operator norm \(O(\nu^{-1/2})\). Its centered quadratic contribution therefore tends to zero in second moment by Lemma~\ref{lem:gaussian}. The remaining quadratic terms are exactly independent of \(U\). For any fixed coefficient vector \(b\in\R^p\), the matrix of the remaining quadratic form for \(b^\top V\) has operator norm tending to zero and bounded Frobenius norm. Its variance converges to \(b^\top B b\), since the discarded terms vanish in \(L^2(Q_{\rm ref})\). The characteristic function calculation in Section~\ref{sec:model} gives the limit \(\N(0,b^\top B b)\), including a point mass when \(b^\top B b=0\). The linear part is exactly Gaussian with covariance \(J_\mu\), and is independent of the quadratic form on the orthogonal complement. Therefore \((U,V)\) converges in distribution under \(Q_{\rm ref}\) to independent \(\N(0,A)\) and \(\N(0,B)\) vectors.

\textit{3. From weak convergence of density ratios to total variation.}
The density ratio for the distribution of \(X\) under \(Q_Y^{\mathrm{KS}}\) against \(Q_{\rm ref}\) is exactly
\[
      \det(I_p+J_\mu)^{-1/2}
         \exp\{\tfrac12 U^\top(I_p+J_\mu)^{-1}U\}.
\]
It follows by integrating the shifted normal \(\N(L\theta,I)\) against the standard Gaussian on \(\theta\). Its expectation under \(Q_{\rm ref}\) is one. For the mixture in Step 1, integrate the component density ratios against the \(\N(0,I_p)\) measure restricted to \(\{\|\theta\|\le T\}\), keeping its mass \(\Pr(\|\Theta\|\le T)\), where \(\Theta\sim\N(0,I_p)\). Since each ratio integrates to one under \(Q_{\rm ref}\), the resulting mixture ratio has expectation \(\Pr(\|\Theta\|\le T)\). By \eqref{eq:local-score-ratio}, tightness of the scores, and continuity of the integral over the fixed ball in \(\theta\), these two ratios converge jointly in distribution to their analogues for the limiting Gaussian scores. The limiting integrated density ratio has the same expectation, since for each \(\theta\) the expectation of the limiting Gaussian exponential tilt equals one. The density ratio for the plug-in posterior is identically one. Lemma~\ref{lem:ratio} shows that expected absolute differences converge. For fixed \(T\), the normal approximation to \(\theta\) and the component approximation in Step 1 give an \(o(1)\) error in the \(L^1(Q_{\rm ref})\) distance between the restricted densities. Omitting the rest of the exact mixture costs its tail mass in \(L^1\), which is at most \(\Pr(\|\Theta\|>T)+o(1)\). The limiting mixture has the same omitted mass \(\Pr(\|\Theta\|>T)\). The Gaussian comparator is a full probability law throughout. The triangle inequality for the half-\(L^1\) differences therefore permits \(T\to\infty\) after \(n\to\infty\). Convergence of these expected absolute differences yields the TV limit for the full laws.

Let \((U_\infty,V_\infty)\) have the independent reference laws \(\N(0,A)\) and \(\N(0,B)\). For fixed \(\theta\), the limiting likelihood ratio tilts both scores, giving means \(A\theta,B\theta\) and unchanged covariances \(A,B\). The Kass--Steffey comparison tilts only \(U_\infty\), giving means \(A\theta,0\). To check this also for singular \(A,B\), represent the reference scores as \(A^{1/2}Z_1,B^{1/2}Z_2\) for independent standard normal vectors. The two exponential tilts then shift \((Z_1,Z_2)\) by \((A^{1/2}\theta,B^{1/2}\theta)\) and \((A^{1/2}\theta,0)\), respectively. In each pair the null-space coordinates are independent standard normals under both comparisons, so adjoining them preserves total variation. Integrating the shifts over \(\theta\sim\N(0,I_p)\) gives the covariances in \eqref{eq:delta-global}, without requiring \(A\) and \(B\) to commute. Before standardizing the scores, their limits after mixing over \(\theta\) have covariance matrices
\begin{equation}\label{eq:raw-score-laws}
 \begin{pmatrix} A+A^2&AB\\ BA&B+B^2\end{pmatrix}
       \quad\hbox{and}\quad
       \diag(A+A^2,B).
\end{equation}
To obtain the score limits under the mixture and under \(Q_Y^{\mathrm{KS}}\), multiply each corresponding density ratio by a bounded continuous function of \((U,V)\) and take expectation under \(Q_{\rm ref}\). Joint weak convergence and uniform integrability of the ratios justify the passage to the limit, with the truncation then removed. Proposition~\ref{prop:approximations} permits replacing \(Q_Y^{\mathrm{KS}}\) by \(Q_Y^{\mathrm{MM}}\) with \(o_{P_f}(1)\) error. Finally \(\mathcal T\) is continuous on bounded sets of positive semidefinite matrix pairs, by continuity of square roots and the common positive covariance bound. If the remainder failed to converge uniformly, there would be truths \(f_n\) along a subsequence for which the probability of an error exceeding some \(\epsilon>0\) is at least \(\delta>0\). Uniform tightness permits restriction to a fixed bound on the information matrices and on the constants in the stochastic derivative bounds, with sampling probability loss less than \(\delta/3\). The scale approximation, relative Taylor errors, and the error between \(Q_Y^{\rm KS}\) and \(Q_Y^{\rm MM}\) have deterministic vanishing tolerances on events with probability tending uniformly to one. On the intersection with the bad event, choose a deterministic data vector for each \(n\) in the subsequence. Pass to a further subsequence along which the two bounded information matrices converge. Steps 1--3 apply on this deterministic sequence and force the error to tend to zero, contradicting the selection. This proves part (i) for both approximations.

\textit{4. A quadratic form for the diverging-ratio case.}
Set \(R_0=R_{\hat s}|_{\mathcal H}\) and consider the quadratic form \(T_R=X^\top R_0X\). Define
\[
 \sigma_R=(2\tr R_0^2)^{1/2},\quad
 g_j=\tr(R_0 E_j),\quad
 \tau_R=(g^\top\Omega g)^{1/2}.
\]
Under \(Q_Y^{\mathrm{plug}}\), \(T_R\) has standard deviation \(\sigma_R\). From \eqref{eq:E-sum}, \(g_j\ge0\) and \(\sum_j\hat s_jg_j=\tr R_0^2\), so
\[
 \tau_R\asymp r_{\rm res}/\sqrt\nu,\qquad
 \sigma_R\asymp\sqrt{r_{\rm res}},\qquad
 \sigma_R/\tau_R\to0 .
\]
Here and below in this step the bounds are on sampling events of probability tending to one. We now show that the conditional distribution of \(T_R\) under \(\Pi_Y\) spreads on the larger scale \(\tau_R\).

For given \(s,Y\), write \(X=\mu_s+A_s^{1/2}Z\) with \(Z\sim\N(0,I_{\mathcal H})\), where
\[
 \mu_s=C^{-1/2}(H_sY-\hat\mu),\qquad A_s=C^{-1/2}H_sC^{-1/2}.
\]
 The centered quadratic part of \(T_R\) has variance \(2\tr[(A_s^{1/2}R_0 A_s^{1/2})^2]\), bounded by a constant times \(\sigma_R^2\) for \(s\in\mathcal S\). The linear part has conditional variance at most a constant times \(\|\mu_s\|^2\), and the mean correction \(\mu_s^\top R_0\mu_s\) is bounded by \(\|\mu_s\|^2\). Lemma~\ref{lem:relative} and \eqref{eq:scalemoments} give \(\E[\|\mu_S\|^2\mid Y]=O_{P_f}(D/\nu)\). The contribution of \(S\notin\mathcal S\) is controlled by \eqref{eq:tail}.

The remaining mean term is \(\tr(R_0A_S)\). On \(\mathcal S\), Taylor expansion gives \(\tr R_0+g^\top(S-\hat s)\) with remainder bounded in absolute value by a constant times \(r_{\rm res}\|S-\hat s\|^2\), by the relative Frobenius bound and Cauchy--Schwarz. Its posterior expectation over \(\mathcal S\) is \(O_{P_f}(r_{\rm res}/\nu)\). Discarding \(\mathcal S^c\) costs an exponentially small posterior probability by \eqref{eq:tail}. Conditional on \(Y\), on the retained set the centered quadratic part has root mean square of order at most \(\sigma_R\), and the mean and linear terms involving \(\mu_S\) have first absolute moments of order \(O_{P_f}(1)\). Therefore
\[
 \frac{T_R-\tr R_0}{\tau_R}
   =\frac{g^\top(S-\hat s)}{\tau_R}+\varepsilon_Y ,
 \qquad
 \Pr(|\varepsilon_Y|>\eta\mid Y)=o_{P_f}(1)\quad(\eta>0).
\]
Here the probability refers to the joint posterior of \((F,S)\), and the error bound is uniform in \(f\). The three ratios \(\sigma_R/\tau_R\), \(1/\tau_R\), and \(r_{\rm res}/(\nu\tau_R)\) tend to zero. By \eqref{eq:weighted}, the law of \(g^\top(S-\hat s)/\tau_R\) differs from \(\N(0,1)\) by \(o_{P_f}(1)\) in total variation, conditional on \(Y\). For each \(\eta>0\), the Kolmogorov error of the left side is at most that total variation error plus \(\Pr(|\varepsilon_Y|>\eta\mid Y)+2\eta/\sqrt{2\pi}\). Sending \(\eta\) to zero gives uniform convergence of its distribution function in \(P_f\)-probability. The bounded normal density and \(\sigma_R/\tau_R\to0\) imply, for every fixed \(M>0\),
\begin{equation}\label{eq:radius-small}
               \sup_x \Pi_Y\{|T_R-x|\le M\sigma_R\}=o_{P_f}(1).
\end{equation}
The same conditional representation gives
\(\sup_{\|u\|=1}\E[(u^\top X)^2\mid Y]=O_{P_f}(1)\), using the bound on \(\|A_s\|_{\op}\), the posterior second moment of \(\mu_S\), and \eqref{eq:tail}.

\textit{5. Uniform lower bound on total variation over Gaussian laws.}
Project any candidate Gaussian distribution onto \(\mathcal H\) and apply the standardization defining \(X\). Projection contracts total variation and invertible standardization on \(\mathcal H\) preserves it. Conversely, any Gaussian on the standardized support can be transported back to \(\R^n\) and supported on \(\mathcal H\), preserving the distance. Thus the ambient infimum equals the infimum on the standardized support. Fix \(0<\epsilon<1\) and consider Gaussian laws at total variation distance at most \(1-\epsilon\). Work on data events where the preceding uniform second-moment bound is at most a fixed large constant. By Markov's inequality choose a common \(K_1\) with posterior probability of \(|u^\top X|\le K_1\) at least \(1-\epsilon/4\) for every unit \(u\). Any Gaussian of TV distance at most \(1-\epsilon\) must assign probability at least \(3\epsilon/4\) to \(\{|u^\top X|\le K_1\}\) for every unit \(u\). A normal variable with positive standard deviation \(\sigma\) assigns probability at most \(2K_1/(\sqrt{2\pi}\sigma)\) to \([-K_1,K_1]\). Thus the probability lower bound gives a uniform upper bound on the variances of the projections, including the degenerate ones. In the direction of its mean, the same probability bound and Chebyshev's inequality bound the distance between that mean and \([-K_1,K_1]\) by a constant. Hence the Euclidean norm of the mean is bounded. These bounds are uniform over the Gaussian laws under consideration, conditional on the data event. For a Gaussian law \(Q=\N(m_Q,C_Q)\) with these bounds, the covariance bound is in operator norm. In particular \(0\preceq R_0^{1/2}C_QR_0^{1/2}\preceq\|C_Q\|_{\op}R_0\). Monotonicity of ordered eigenvalues and \(\|R_0\|_{\op}\le1\) give
\[
 \Var_Q(T_R)=2\tr\{(R_0^{1/2}C_QR_0^{1/2})^2\}
                   +4m_Q^\top R_0 C_Q R_0m_Q\lesssim \sigma_R^2 .
\]
An interval centered at \(\E_Q T_R\) with sufficiently large fixed multiple of \(\sigma_R\) as its half-length has \(Q\)-probability at least \(1-\epsilon/4\). By \eqref{eq:radius-small}, its posterior probability under \(\Pi_Y\) tends uniformly to zero. The probability difference on this interval exceeds \(1-\epsilon\) with probability tending to one on the data events under consideration. Given any prescribed probability tolerance, the uniform \(O_{P_f}(1)\) bound permits a fixed directional moment bound with complement probability below that tolerance, uniformly over \(f\) for all sufficiently large \(n\). On this event the window constant depends only on that bound and on \(\epsilon\), so the uniform-in-center estimate \eqref{eq:radius-small} excludes all the candidate Gaussians at once. Sending the probability tolerance to zero gives uniform sampling convergence. The infimum in (iii) is measurable. When \(r>0\), the posterior has a density on \(\mathcal H\) and is mutually singular with every rank-deficient Gaussian on that subspace. Over Gaussians with positive definite covariance on \(\mathcal H\), total variation is continuous in the mean and covariance, by Lemma~\ref{lem:gaussian} in a neighborhood of each such covariance. A countable dense parameter set therefore gives the same infimum. For each candidate from this set the distance is a measurable integral of the absolute difference of densities on \(\mathcal H\), using the mixture formula \eqref{eq:posterior-mixture}. When \(r=0\), the posterior is a point mass at zero. This proves (iii), including for data-selected Gaussians.

\textit{6. Characterization of the zero and unit limits.}
When \(r_{\rm res}/\nu\) has a bounded subsequence, \(J_\mu\) is tight and \(\|J_\Sigma\|_{\op}\asymp r_{\rm res}/\nu\). For finite pairs, \(\mathcal T(A,B)=0\) precisely if \(B=0\) and \(\mathcal T(A,B)<1\), since the two covariances are positive definite. For a positive finite residual ratio along a subsequence, with probability arbitrarily close to one the pair \((J_\mu,J_\Sigma)\) belongs to a bounded set on which \(\|J_\Sigma\|_{\op}\) has a fixed positive lower bound. Continuity of \(\mathcal T\) on the corresponding compact set gives a positive lower bound and an upper bound strictly less than one there. This rules out convergence to either endpoint along that subsequence. Continuity in (i) and \(J_\Sigma\to0\) give a zero limit when the ratio tends to zero. Part (iii) gives a unit limit for both \(Q_Y^{\mathrm{MM}}\) and \(Q_Y^{\mathrm{KS}}\) when the ratio diverges. These statements apply along subsequences as well. These subsequence comparisons prove the necessity and sufficiency in (ii).
\end{proof}
\end{details}

\begin{details}
\begin{proof}[Proof of Corollary~\ref{cor:fitted-tv}]
For the plug-in posterior the density ratio relative to \(Q_{\rm ref}\) is one. Apply Step 3 of the proof of Theorem~\ref{thm:global} with this ratio. In standardized score coordinates the plug-in covariance is \(I_{2p}\), and the mixture covariance is \(I_{2p}+\mathcal B\mathcal B^\top\). The nonzero eigenvalues of \(\mathcal B\mathcal B^\top\) are those of \(\mathcal B^\top\mathcal B=A+B\). Diagonalizing both covariances and integrating out their common standard normal factors gives the \(p\)-dimensional expression. The diverging-ratio conclusion follows from Theorem~\ref{thm:global}(iii).
\end{proof}
\end{details}

\begin{details}
\begin{proof}[Proof of Corollary~\ref{cor:projections}]
We compare each projected posterior and its moment-matched Gaussian with the same auxiliary Gaussian. We retain the first-order change in the conditional mean because this change may contribute a nonvanishing variance even in a single direction.

\textit{1. Reduction to the effective dimension of a projection.}
Fix the observations. Recall \(\hat\mu=H_{\hat s}Y\), \(C=H_{\hat s}\) and \(X=C^{-1/2}(F-\hat\mu)\) on \(\mathcal H=\ran K\). Both \(\Pi_Y\) and \(Q_Y^{\mathrm{MM}}\) are supported on \(\mathcal H\). For a projection \(P\), put \(T=PC^{1/2}|_{\mathcal H}\) and \(d=\rank T\le k_n\). If \(d=0\), both projected laws are the same point mass. Otherwise take an isometry \(U_P:\R^d\to\mathcal H\) whose columns span \((\ker T)^\perp\) in \(\mathcal H\). In particular \(U_P^\top U_P=I_d\) and \(T=TU_PU_P^\top\), so
\[
 PF=P\hat\mu+TU_P(U_P^\top X).
\]
Since \(TU_P\) is injective, this affine transformation preserves total variation. We may therefore compare the distributions of \(U_P^\top X\) under \(\Pi_Y\) and \(Q_Y^{\mathrm{MM}}\) without dividing by the smallest nonzero singular value of \(T\). The estimates below hold simultaneously for all such \(U_P\), including when \(P\mathcal H\) has dimension smaller than \(\rank P\).

\textit{2. Bounds for the conditional mean and covariance.}
Write \(\E_Y\) for posterior expectation given \(Y\), \(\delta=S-\hat s\), and \(B=C^{-1/2}M\), with \(M\) the Jacobian of \(H_sY\) at \(\hat s\). The conditional law of \(X\) at scale \(s\) has mean \(m_s\) and covariance \(A_s\), where
\[
 m_s=C^{-1/2}(H_s-H_{\hat s})Y,\qquad
 A_s=C^{-1/2}H_s C^{-1/2},\qquad
 R^{\mu}_s=m_s-B(s-\hat s).
\]
Lemma~\ref{lem:relative} gives \(\|B\|_{\op}=O_{P_f}(\sqrt D)\). On \(\mathcal S\), Taylor's formula along the segment from \(\hat s\) to \(s\) gives
\[
 \|A_s-I_{\mathcal H}\|_{\op}\lesssim\|s-\hat s\|,\qquad
 \|R^\mu_s\|\le K_Y\sqrt D\,\|s-\hat s\|^2,
 \qquad K_Y=O_{P_f}(1).
\]
Moreover, the eigenvalues of \(A_s\) on \(\mathcal H\) lie in a fixed compact subinterval of \((0,\infty)\). Indeed, for constants \(0<c_1<1<c_2\), we have \(c_1K_{\hat s}\preceq K_s\preceq c_2K_{\hat s}\) throughout the rectangle. Monotonicity of \(K\mapsto I-(I+K)^{-1}\) and the scalar rescaling inequalities for \(x/(1+x)\) yield \(c_1C\preceq H_s\preceq c_2C\).

By \eqref{eq:scalemoments} and \eqref{eq:tail},
\begin{equation}\label{eq:projected-remainders}
 \E_Y\|A_S-I_{\mathcal H}\|_{\op}=O_{P_f}(\nu^{-1/2}),\qquad
 \E_Y\|R^\mu_S\|^2=O_{P_f}(D/\nu^2).
\end{equation}
The first estimate on the rectangle uses the first moment of \(\delta\), and the second uses its fourth moment. Outside it, the final bounds in the proof of Lemma~\ref{lem:relative} give
\(\|A_s\|_{\op}\lesssim 1+\|s\|\) and \(\|m_s\|\lesssim(1+\|s\|)\|Y\|\).
Consequently \eqref{eq:tail} with \(k=2\) makes both omitted contributions exponentially small, since \(\|B\|_{\op}^2=O_{P_f}(D)\) and \(D\lesssim\nu\) by (a.2).

\textit{3. Comparison of the projected mixture with a Gaussian.}
Let \(G_P=\N(0,\Sigma_P)\), where, by \eqref{eq:scoremat},
\[
 \Sigma_P=I_d+U_P^\top B\Omega B^\top U_P=I_d+U_P^\top LL^\top U_P .
\]
First retain the posterior of \(S\) and replace the conditional law of \(U_P^\top X\) by \(\N(U_P^\top B\delta,I_d)\). On \(\mathcal S\) the conditional total variation error is bounded by a constant times
\[
 \|U_P^\top R^\mu_S\|+
 \|U_P^\top(A_S-I_{\mathcal H})U_P\|_{\Frob}
 \le \|R^\mu_S\|+\sqrt d\,\|A_S-I_{\mathcal H}\|_{\op}
\]
by Lemma~\ref{lem:gaussian}. Outside \(\mathcal S\) bound the distance by one. Integrating and using \eqref{eq:projected-remainders} and Cauchy--Schwarz gives an error of order
\(O_{P_f}(\sqrt D/\nu+\sqrt{k_n/\nu})\).
Next replace the mixing law of \(\delta\) by \(\N(0,\Omega)\). The additional error is \(O_{P_f}(\nu^{-1/2})\) by \eqref{eq:weighted} and contraction of total variation under a common probability kernel. Integrating the linear mean against this Gaussian law gives \(G_P\) exactly.

\textit{4. Comparison with the Gaussian matching the posterior moments.}
Let \(\bar m_X\) and \(\bar A_X\) be the mean and covariance of \(X\) under \(\Pi_Y\). By \eqref{eq:scalemoments} and \eqref{eq:projected-remainders},
\[
 \|\bar m_X\|\le \|B\|_{\op}\|\E_Y\delta\|
       +(\E_Y\|R^\mu_S\|^2)^{1/2}=O_{P_f}(\sqrt D/\nu).
\]
The law of total covariance gives
\(\bar A_X=\E_Y A_S+\Cov(m_S\mid Y)\).
By Proposition~\ref{prop:scalelaplace},
\[
 \|B\{\Cov(\delta\mid Y)-\Omega\}B^\top\|_{\op}
        =O_{P_f}(D/\nu^{3/2}).
\]
The second moment \(\E_Y\|B\delta\|^2\) is \(O_{P_f}(D/\nu)\). Hence each cross-covariance between \(B\delta\) and \(R^\mu_S\) has operator norm at most
\((\E_Y\|B\delta\|^2\,\E_Y\|R^\mu_S\|^2)^{1/2}=O_{P_f}(D/\nu^{3/2})\).
The covariance of the remainder has norm \(O_{P_f}(D/\nu^2)\). Combining these bounds and \(D\lesssim\nu\) gives
\[
 \|\bar A_X-I_{\mathcal H}-B\Omega B^\top\|_{\op}
         =O_{P_f}(\nu^{-1/2}).
\]
Moment matching is preserved by affine transformations. Under \(Q_Y^{\mathrm{MM}}\) the law of \(U_P^\top X\) is exactly
\(\N(U_P^\top\bar m_X,U_P^\top\bar A_XU_P)\). In particular,
\[
 \|U_P^\top\bar A_XU_P-\Sigma_P\|_{\Frob}
 \le\sqrt d\,\|\bar A_X-I_{\mathcal H}-B\Omega B^\top\|_{\op}
 =O_{P_f}(\sqrt{k_n/\nu}).
\]
 Since \(\Sigma_P\succeq I_d\) and \(\|B\Omega B^\top\|_{\op}=O_{P_f}(D/\nu)\), both covariance spectra are bounded above in probability and bounded away from zero with probability tending to one, uniformly in \(U_P\). Applying Lemma~\ref{lem:gaussian} on events with a fixed arbitrarily large upper bound yields the rate in \eqref{eq:projection-tv} for this Gaussian comparison. The triangle inequality and Step 3 give \eqref{eq:projection-tv}, since \(\sqrt D/\nu\lesssim\nu^{-1/2}\).

All bounds use the same sampling events for every projection and are uniform in \(f\). For measurability, at fixed \(Y\) the two projected laws vary weakly continuously with \(P\). Total variation is lower semicontinuous for joint weak convergence, by its supremum representation using continuous functions taking values in \([0,1]\) and regularity of Borel probabilities on Euclidean space. Thus a countable dense subset of \(\mathcal P_{n,k_n}\) gives the same supremum. For fixed \(P\) the distance is measurable in \(Y\), since the defining supremum over Borel sets can be restricted to the countable algebra generated by rational rectangles by approximation under the sum of the two laws.
\end{proof}
\end{details}

\paragraph*{Measurability of the infimum in Corollary~\ref{cor:dominated}}
For fixed \(G\), put \(h_Y(G)=\sup_A\{\Pi_Y(A)-\kappa G(A)\}\), with \(A\) ranging over Borel sets. Then
\[
 \inf_{Q\le\kappa G}\TV(\Pi_Y,Q)=h_Y(G),
\]
where the infimum is over probability laws. The inequality \(\ge\) follows by evaluating both sides on each \(A\). For the converse, let \(p,g\) be the densities of \(\Pi_Y,G\) relative to \(\lambda=\Pi_Y+G\). Write \(h=h_Y(G)=\int(p-\kappa g)_+\,d\lambda\) and \(dP_*=\min(p,\kappa g)\,d\lambda\). The mass of \(P_*\) is \(1-h\). Set
\[
 Q=P_*+\alpha(\kappa G-P_*),\qquad
 \alpha=\frac{h}{\kappa-1+h}
\]
with \(0/0=0\). Since \(0\le\alpha\le1\) and \(\kappa G-P_*\) has mass \(\kappa-1+h\), \(Q\) is a probability law dominated by \(\kappa G\). Both \(Q\) and \(\Pi_Y\) dominate \(P_*\), so \(\TV(\Pi_Y,Q)\le h\).

Projecting onto \(\mathcal H\) preserves domination and contracts total variation, so it suffices to minimize \(h_Y\) over Gaussians on \(\mathcal H\). For \(r>0\) a singular Gaussian there has \(h_Y(G)=1\) since \(\Pi_Y\) has a density on \(\mathcal H\). On nonsingular Gaussians, \(|h_Y(G)-h_Y(G')|\le\kappa\TV(G,G')\), so a countable dense set of means and positive definite covariances suffices by Lemma~\ref{lem:gaussian}. For each fixed \(G\) the supremum defining \(h_Y(G)\) can be restricted to the countable algebra generated by rational rectangles, by approximation under \(\Pi_Y+G\). The infimum is therefore measurable. For \(r=0\) it is zero.

\begin{details}
\paragraph*{Accuracy of the mixture approximations}

\begin{proposition}[Total variation bounds for the Laplace mixtures and Gaussian approximations]\label{prop:approximations}
Let the model, scale prior and population criterion satisfy the hypotheses of Proposition~\ref{prop:fit}. The following assertions are uniform in \(f\).
\begin{enumerate}
\item[(i)] For every \(r_{\rm res}\),
\begin{equation}\label{eq:laplace-tv}
 \TV(\Pi_Y,Q_Y^{\mathrm{Lap}})\le
 \TV\{\law(\log S\mid Y),\N(\hat t,J_{Y,t}^{-1})\}=O_{P_f}(\nu^{-1/2}).
\end{equation}
The same rate holds for \(\TV(\Pi_Y,Q_Y^{\mathrm{Lap},s})\) when \(\hat s\) lies in the truncation rectangle at a distance from its boundary bounded below by a positive constant, with probability tending uniformly to one.
\item[(ii)] If \(r_{\rm res}=o(\nu^2)\),
\[
 \begin{aligned}
  \TV(\Pi_Y,Q_Y^{\mathrm{lin}})&=O_{P_f}(\nu^{-1/2}+\sqrt{r_{\rm res}}/\nu),\\
  \TV(Q_Y^{\mathrm{MM}},Q_Y^{\mathrm{KS}})&=O_{P_f}(\nu^{-1/2}+\sqrt{r_{\rm res}}/\nu).
 \end{aligned}
\]

\end{enumerate}
Under these hypotheses \(\|J_\mu\|_{\op}=O_{P_f}(D/\nu)\) and \(\|J_\Sigma\|_{\op}\asymp r_{\rm res}/\nu\) with sampling probability tending to one.
\end{proposition}
\begin{proof}
\textit{1. Contraction under mixing with the conditional posterior.}
For any Borel set \(A\), the function \(s\mapsto \Pi_{Y,s}(A)\) takes values in \([0,1]\). The absolute difference of its integrals under two distributions on \(s\) is bounded by their total variation distance, by integration of the level-set indicators. The bound for \(Q_Y^{\mathrm{Lap}}\) follows from \eqref{eq:loglaplace}. For the scale-coordinate approximation use \eqref{eq:weighted} with \(k=0\). The total variation distance between the Gaussian distribution and its truncation equals its probability outside the truncation rectangle. This probability is exponentially small by \eqref{eq:fit-rates} and the stated lower bound on the distance to the boundary. The delta-method covariance of the conditional mean is the same in log scale, because the derivative changes to \(M\Lambda\) and \(J_{Y,t}^{-1}=\Lambda^{-1}\Omega\Lambda^{-1}\).

\textit{2. Linearization of the conditional distribution.}
On a fixed small neighborhood of the fit, set \(\delta=s-\hat s\) and \(\mathcal E(\delta)=\sum_j\delta_jE_j\). The standardized conditional posterior covariance is \(I+\mathcal E(\delta)\) plus a remainder of Frobenius norm \(O(\sqrt{r_{\rm res}}\|\delta\|^2)\) by Lemma~\ref{lem:relative}. The linearized factor gives covariance \((I+\mathcal E(\delta)/2)^2=I+\mathcal E(\delta)+\mathcal E(\delta)^2/4\). Its extra term has the same bound since \(\|\mathcal E(\delta)\|_{\op}\lesssim\|\delta\|\) and \(\|\mathcal E(\delta)\|_{\Frob}\lesssim\sqrt{r_{\rm res}}\|\delta\|\). The relative mean error has norm \(O_{P_f}(\sqrt D\|\delta\|^2)\). Both conditional covariances on this neighborhood are uniformly bounded above and away from zero. Lemma~\ref{lem:gaussian} converts the Taylor error into a conditional TV bound. Integrating first against the posterior distribution of \(S\) gives an error of order \(O_{P_f}((\sqrt D+\sqrt{r_{\rm res}})/\nu)\) by \eqref{eq:scalemoments}. By \eqref{eq:scalemoments} and Markov's inequality, the complement of the fixed neighborhood has posterior mass \(O_{P_f}(\nu^{-2})\). Replacing the posterior distribution of \(S-\hat s\) by \(\N(0,\Omega)\) contributes \(O_{P_f}(\nu^{-1/2})\) to the total variation bound by \eqref{eq:weighted}.

\textit{3. Total variation between the moment-matched and Kass--Steffey Gaussians.}
In \(X\) coordinates the approximation \(Q_Y^{\mathrm{KS}}\) has mean zero and covariance \(I+LL^\top\). The corresponding exact mean has norm \(O_{P_f}(\sqrt D/\nu)\) by the relative mean derivatives and \eqref{eq:scalemoments}. In the first covariance term in \eqref{eq:posterior-mixture}, the linear derivative is multiplied by the posterior mean of \(S-\hat s\) \(O_{P_f}(\nu^{-1})\), and the quadratic remainder by its second moment of order \(\nu^{-1}\). Thus the average conditional covariance differs from \(I\) by \(O_{P_f}(\sqrt{r_{\rm res}}/\nu)\) in Frobenius norm. For the second term, the covariance of the linear term in the standardized conditional mean is \(LL^\top+O_{P_f}(D/\nu^{3/2})\) in trace norm. Its conditional second moment is \(O_{P_f}(D/\nu)\), and that of the Taylor remainder is \(O_{P_f}(D/\nu^2)\). Cauchy--Schwarz bounds each covariance cross term in trace norm by the product of the square roots of these moments. This gives \(O_{P_f}(D/\nu^{3/2})\) for the error in the second term. Equation~\eqref{eq:tail} bounds the contributions outside \(\mathcal S\). Since \(I+LL^\top\succeq I\), \(\|L\|_{\Frob}^2=O_{P_f}(D/\nu)\), and \(r_{\rm res}=o(\nu^2)\), Lemma~\ref{lem:gaussian} applies. Simplification by \(D\lesssim\nu\) yields the asserted rate.

\textit{4. Orders of the two information matrices.}
The bound on \(L\) just used gives the bound for \(J_\mu\). Set \(\Gamma_{jk}=\tr(E_jE_k)\). Then \(J_\Sigma=\Omega^{1/2}\Gamma\Omega^{1/2}/2\), \(\Gamma\succeq0\), and \(\tr\Gamma\asymp r_{\rm res}\) by \eqref{eq:E-sum}. Fixed \(p\) and \(\Omega\asymp\nu^{-1}I_p\) give the operator norm comparison.

\end{proof}

\end{details}

\subsection{Periodic Sobolev networks}\label{app:proof-sobolev}

\begin{details}
\begin{proof}[Proof of Proposition~\ref{prop:sobolev}]
\textit{1. Discrete Fourier bounds.}
For the principal, unaliased Fourier coefficients, the contribution of mode \(k\) to \(f^\top Rf/D\) is
\[
     (1+\|k\|^2)^\alpha|\theta_k|^2\,\frac{x_k^{1-\beta}}{1+x_k}.
\]
The factor in the fraction is bounded on \([0,\infty)\) and tends to zero for each fixed \(k\). Summation therefore gives \(o(1)\) for a fixed truth and a uniform upper bound on any fixed Sobolev ball. The sampled coefficient also contains aliases \(\theta_{k+Nj}\), \(j\in\mathbb Z^d\setminus\{0\}\). For a principal \(k\), the sum over these indices of \((1+\|k+Nj\|^2)^{-\alpha}\) is \(O(N^{-2\alpha})\), using \(2\alpha>d\). Cauchy--Schwarz within each residue class and Parseval on the grid give an aliased vector of squared norm bounded by \(C nN^{-2\alpha}\|f_0\|_{H^\alpha}^2=o(D)\). Since \(R\preceq I\), its cross term with the principal component is also \(o(D)\). Thus \(f^\top Rf=o(D)\) for each fixed truth, and is \(O(D)\) uniformly on Sobolev balls. If the prior spectrum includes all aliases, the additional covariance eigenvalue in each residue class is \(O(n N^{-q_*})\), nonnegative. The bound on \(f^\top Rf\) still holds and their total log determinant contribution is at most \(O(n^2N^{-q_*})=o(D)\).

\textit{2. Fixed priors and proof of (i).}
For one scale, differentiation of \(-\E_f\ell_Y(s)\) in \eqref{eq:objective} gives
\[
  \frac{1}{2}\{\tr(R_sK)-\tr(R_sKR_s)-f^\top R_sKR_sf\}
    =\frac{1}{2s}\{\tr(H_s^2)-f^\top R_s H_s f\}.
\]
There are order \(D\) modes with \(\|k\|\) of order \(n^{1/q_*}\), on which the prior eigenvalues stay between positive constants. Hence \(\tr(H_s^2)\ge c_\epsilon D\) uniformly on \(s\ge\epsilon>0\). The subtracted quadratic form is at most \(f^\top R_s f\le\max(1,\epsilon^{-1})f^\top Rf=o(D)\) for a fixed truth. On compact positive intervals the derivative of a fixed smooth negative log prior contributes \(O(1)\) to the derivative of \(V_f\). For the lognormal prior \(U_n(s)=(\log s)^2/2\), \(sU_n'(s)=\log s\) is bounded below on \(s\ge\epsilon\), so the population objective is increasing on that half-line for all sufficiently large \(n\). It has a global minimizer because \(U_n(s)\) diverges as \(s\downarrow 0\) and \(s\to\infty\) and \(-\E_f\ell_Y(s)\) is nonnegative up to the omitted constant. Thus for each finite \(n\) all global minimizers belong to \((0,\infty)\). For every \(\epsilon>0\) the derivative is eventually positive on \([\epsilon,\infty)\), so all such minimizers then lie in \((0,\epsilon)\).

\textit{3. Concentrating priors and proof of (ii).}
The log determinant is \(O(D)\) by summing on dyadic shells. Inside the cutoff \(n^{1/q_*}\), counts decay geometrically toward the origin while the logarithm grows at most linearly in the shell index. Outside the cutoff the shell sums of \(x_k\) decay geometrically because \(q_*>d\). The bound on \(f^\top Rf\) verifies (a.1) uniformly on the ball. The chi-square hyperprior satisfies (a.2) for a sufficiently large compact rectangle, and Proposition~\ref{prop:fit} yields (a.3), \(\hat s\to1\) and \(J_Y/m\to1/2\). By \eqref{eq:scoremat}, \(J_\mu=O_{P_f}(D/m)\). For one scale \(E_1=R_{\hat s}/\hat s\). With probability tending to one \(\tr H_{\hat s}=O(D)=o(n)\) and hence \(\tr R_{\hat s}^2\sim n\), so \(J_\Sigma=(2J_Y\hat s^2)^{-1}\tr R_{\hat s}^2\sim n/m\). Theorem~\ref{thm:width} with \(r_{\rm res}\sim n\) gives the finite-ratio comparison with both \(Q_Y^{\mathrm{MM}}\) and \(Q_Y^{\mathrm{KS}}\), joint Gaussian separation when \(n/m\to\infty\), and convergence to zero when \(n/m\to0\).

\end{proof}
\end{details}

\subsection{Posterior probabilities of quadratic credible regions}\label{app:proof-quadratic}

\begin{details}
\begin{proof}[Proof of Theorem~\ref{thm:classification}]
Steps 1 and 2 establish the distributional bound under (Q1). Step 3 uses (Q2) to invert the distribution functions and obtain (ii). Step 4 proves (iii) under (Q3).

\textit{1. Conditional decomposition.}
Condition on \(Y\), take \(Z\sim\N(0,I_n)\) independently of \(S\), and write \(F-c_Y=H_S^{1/2}Z+\Delta_S\), with \(\Delta_S=H_SY-c_Y\). The term \(\Delta_S\) is the conditional posterior mean relative to the chosen center. The derivative bound of Lemma~\ref{lem:box}, the moment bounds in \eqref{eq:scalemoments}, and the tail bound \eqref{eq:tail} give
\(\E[\|\Delta_S\|^2\mid Y]=O_{P_f}(D/\nu)\). For \(c_Y=\bar\mu\), the bound also follows by minimizing \(\E[\|H_SY-c\|^2\mid Y]\) in \(c\), since its minimizer is \(\bar\mu\). Expanding the square and adding and subtracting its conditional trace term gives
\begin{equation}\label{eq:decomp-loss}
 \|F-c_Y\|_W^2-t_W
   =\underbrace{Z^\top H_S^{1/2}WH_S^{1/2}Z-\tr(WH_S)}_{V_S(W)}
      +g_W^\top(S-\hat s)+\mathcal R_Y(W,c_Y).
\end{equation}
In particular,
\[
 \begin{aligned}
 \mathcal R_Y(W,c_Y)
 &=\tr(WH_S)-t_W-g_W^\top(S-\hat s)\\
 &\quad+\Delta_S^\top W\Delta_S+2\Delta_S^\top WH_S^{1/2}Z .
 \end{aligned}
\]
The part \(\tr(WH_S)-t_W\) is expanded at \(\hat s\). Its second-order remainder has posterior mean absolute value \(O_{P_f}(D/\nu)\), since the second derivatives have trace norm \(O(D)\). The other terms in the remainder are \(\Delta_S^\top W\Delta_S\) and \(2\Delta_S^\top WH_S^{1/2}Z\). The former is bounded by \(\|\Delta_S\|^2\). The latter is centered given \(S,Y\) with variance at most \(4\|\Delta_S\|^2\), so its posterior mean absolute value given \(Y\) is \(O_{P_f}(\sqrt{D/\nu})\) by Cauchy--Schwarz. Since \(D\lesssim\nu\),
\[
          \sup_{0\preceq W\preceq I_n}\E[|\mathcal R_Y(W,c_Y)|\mid Y]=O_{P_f}(1).
\]
Equation~\eqref{eq:tail} bounds the contribution from \(S\notin\mathcal S\).

\textit{2. Conditional normal approximation and mixing over \(S\).}
For \(s\) close to \(\hat s\), the lower bounds on the scale parameters give
\((1-c\|s-\hat s\|)H_{\hat s}\preceq H_s\preceq(1+c\|s-\hat s\|)H_{\hat s}\).
To obtain this, first compare \(K_s\) and \(K_{\hat s}\) in the Loewner order with factors \(1\pm c\|s-\hat s\|\). Then use Loewner monotonicity of \(I-(I+K)^{-1}\) and the corresponding scalar rescaling inequalities. Pre- and post-multiplying by \(W^{1/2}\) and taking the trace of the square gives conditional variance \(v_W\{1+O(\|s-\hat s\|)\}\) for \(V_S(W)\). The eigenvalues of \(H_s^{1/2}WH_s^{1/2}\) lie in \([0,1]\). Section~\ref{sec:model} gives a Berry--Esseen bound of order \(v_W^{-1/2}\) for the conditional normal approximation. Replacing its variance by \(v_W\) changes the distribution function by \(O(\|s-\hat s\|)\) uniformly, including after translation by \(g_W^\top(s-\hat s)\). Integrating over the posterior of \(S\) gives a Kolmogorov bound of order \(O_{P_f}(b_n^{-1/2}+\nu^{-1/2})\) for approximation by the sum of an independent \(\N(0,v_W)\) variable and \(g_W^\top(S-\hat s)\). By \eqref{eq:weighted}, approximating the posterior of \(S-\hat s\) by \(\N(0,\Omega)\) adds \(O_{P_f}(\nu^{-1/2})\) in total variation. Under that Gaussian, the linear term has distribution \(\N(0,e_W)\).

To include the error in \eqref{eq:decomp-loss}, use an interval of half-length \(b_n^{1/4}\) around each distribution-function threshold. Markov's inequality bounds the probability of a larger remainder by \(O_{P_f}(b_n^{-1/4})\), and the normal approximation assigns the interval probability \(O(b_n^{-1/4})\) since its variance is at least \(b_n\). Adding these bounds gives \eqref{eq:uniform-W}. The bounds use sampling events of probability tending to one uniformly over the truth class and apply to all admissible weights. The supremum is measurable because the admissible set is measurable and compact in \(W\). At \(v_W>0\), the restriction of the quadratic loss to \(\mathcal H\) is nonconstant under every \(\Pi_{Y,s}\). Its level sets have Lebesgue measure zero on \(\mathcal H\), so its conditional distribution function, and hence the mixture distribution function, is continuous. If \(W^{(k)}\to W\) within the admissible set, the losses with weights \(W^{(k)}\) converge pointwise to the loss with weight \(W\). Continuity of the limiting distribution function gives convergence in Kolmogorov distance.

\textit{3. Quantile inversion and posterior probabilities.}
For a Gaussian with covariance \(\widetilde C\) and its own center, the loss mean and variance are \(\tr(W\widetilde C)\) and \(2\tr[(W^{1/2}\widetilde C W^{1/2})^2]\). For \(\widetilde C=\bar C\), the two differences from \(t_W,v_W\) are \(O_{P_f}(1)\) by \eqref{eq:momentbounds}. Write \(A=W^{1/2}CW^{1/2}\), \(\widetilde A=W^{1/2}\widetilde C W^{1/2}\), and use the identity \(\tr(\widetilde A^2-A^2)=\tr[(\widetilde A-A)(\widetilde A+A)]\) together with \(\|\widetilde A-A\|_1=O_{P_f}(D/\nu)\) and bounded operator norms. For \(C+M\Omega M^\top\) the same estimates use \(\tr(M\Omega M^\top)=O_{P_f}(D/\nu)\). The plug-in posterior has the exact mean and variance \(t_W,v_W\). Berry--Esseen for these Gaussian quadratic forms and the compact level interval yield the three Gaussian quantile expansions, and the scalar approximation of Step 2 gives the quantile under \(\Pi_Y\). More explicitly, on the compact interval of standard normal quantiles the density is bounded below in a fixed neighborhood. A uniform error in the distribution function tending to zero therefore gives a uniform \(o_{P_f}(1)\) error after standardizing each quantile by its own leading standard deviation.

Standardize each Gaussian quantile for comparison under \(\Pi_Y\) by subtracting \(t_W\) and dividing by \(\sqrt{v_W+e_W}\). The result is \(z_\gamma/\sqrt{1+\eta_W}+o_{P_f}(1)\), because its original remainder was \(o_{P_f}(\sqrt{v_W})\). After the same standardization, \eqref{eq:correction} gives \(z_\gamma+o_{P_f}(1)\). Applying the scalar approximation to these thresholds establishes (ii), also when \(e_W/v_W\) diverges.

\textit{4. Joint approximation for finitely many losses.}
Apply \eqref{eq:decomp-loss} componentwise and divide by \(\sqrt D\). The remainders vanish uniformly in conditional probability. For a fixed linear combination of weights, the unscaled coefficient of its centered conditional quadratic form has bounded operator norm and squared Frobenius norm \(O(D)\), since \(\tr H_s=O(D)\) on \(\mathcal S\). After division by \(\sqrt D\), the expansion of the Gaussian quadratic characteristic function has a quadratic term and a uniform \(O(D^{-1/2})\) remainder for each fixed argument. The conditional covariance entries are \(2\tr(W_iH_sW_jH_s)/D\). Derivatives in \eqref{eq:absolute-derivs} and bounded factors give a change \(O(\|s-\hat s\|)\) when replacing \(s\) by \(\hat s\). Thus the covariance in the conditional characteristic function may be evaluated at \(\hat s\) before integrating over the scales. The normal approximation to the posterior of \(S-\hat s\) in \eqref{eq:weighted} gives the second term in \eqref{eq:joint}. These matrices are uniformly bounded by \eqref{eq:quadobjects} and \(\Omega=O_{P_f}(\nu^{-1})\). The scale-moment and conditional-form bounds give tightness. Along any subsequence of data and weights on the common high-probability events, extract a convergent covariance subsequence and compare characteristic functions. This gives the bounded-Lipschitz approximation, including for singular limiting covariances.
\end{proof}
\end{details}

\begin{details}
\begin{proof}[Proof of Corollary~\ref{cor:network}]
For (i), let \(Z\sim\N(0,K)\) be independent of \(S\). The pair \((\sqrt S Z,Z)\) couples the forward distribution and its moment Gaussian. Since \(\E[(S-1)^2]=2/m\) and \((\sqrt S-1)^2\le(S-1)^2\),
\[
 W_2^2\{\law(F),\N(0,K)\}
 \le \tr(K)\E(\sqrt S-1)^2\le 4D/m,
\]
where \(\tr K=2D\).

By \eqref{eq:network-scale}, the model satisfies the hypotheses of Proposition~\ref{prop:two-metrics}, which gives the posterior Wasserstein bound in (ii) and both probability limits in (iii). For separation from the whole Gaussian class, \(\log\det(I_n+K)\le D(\log2+1)\), \(f^\top Rf=0\), and \(\log n=o(D)\). The chi-squared prior satisfies (a.2) for a sufficiently large fixed rectangle, with \(\nu=m\). Since \(m/D\to\infty\), Proposition~\ref{prop:fit} gives (a.3). From \eqref{eq:residual-spectrum},
\[
 r_{\rm res}=\frac D4+\frac{r_{\mathrm w}}{(1+D/r_{\mathrm w})^2}
 \sim r_{\mathrm w}.
\]
Thus \(r_{\rm res}/m\to\infty\), and Theorem~\ref{thm:width}(ii) proves the total variation assertion in (ii).
\end{proof}
\end{details}

\subsection{Frequentist coverage}\label{app:proof-coverage}

\begin{details}
\begin{proof}[Proof of Theorem~\ref{thm:sampling}]
We first expand the coverage inequality at \(a\), then establish (i) and compare the thresholds to prove (ii)--(iii).

\textit{1. Expansion of the coverage statistic.}
Each component of \(\nabla U_f(a)\) has mean zero and variance \(O(D)\). By differentiating \eqref{eq:centered-sampling-loss}, the quadratic coefficients have operator norm \(O(1)\) and trace norm \(O(D)\), using \eqref{eq:absolute-derivs}. Their Frobenius norms are \(O(\sqrt D)\), and the linear coefficients have norms \(O(\sqrt D)\) by the bounds in (a.1) and \eqref{eq:absolute-derivs} for \(R_af\) and \((\partial_j H_a)f\). The same derivative bounds and \eqref{eq:estimator-envelope} give \(\sup_s\|\nabla^2 U_f(s)\|_{\op}=O_{P_f}(D)\) by twice differentiating the squared estimation error and its sampling mean. By \eqref{eq:fit-rates} this proves
\[
 U_f(\hat s)-U_f(a)=O_{P_f}(D/\nu+D^2/\nu^2)=o_{P_f}(\sqrt D).
\]
The first two derivatives of \(M_f(s)\) have order \(D\) by the trace bounds and the vector bounds for \(f\). Inserting \eqref{eq:fit} in the Taylor expansion of \(M_f\) yields
\[
 M_f(\hat s)= M_f(a)+d_f^\top J_f^{-1}\{\nabla\ell_Y(a)-\E_f\nabla\ell_Y(a)\}
                +O_{P_f}(D^2/\nu^2).
\]
Subtracting the centered squared error from this expansion puts the score term in \(T_f\) with the minus sign in \eqref{eq:sample-objects}. In particular,
\begin{equation}\label{eq:margin-expansion}
         M_f(\hat s)-U_f(\hat s)=M_f(a)-T_f+o_{P_f}(\sqrt D).
\end{equation}
Replacing \(\hat\mu\) by \(\bar\mu\) in the squared estimation loss changes it by \(o_{P_f}(\sqrt D)\) by \eqref{eq:momentbounds}, \eqref{eq:estimator-envelope}, and Cauchy--Schwarz.

\textit{2. Sampling variance and proof of (i).}
Let \(u=J_f^{-1}d_f\) and \(H_{a,j}=\partial_jH_s|_{s=a}=R_aK_jR_a\). The \(j\)th component of the centered marginal score, obtained from \eqref{eq:objective}, is
\[
    \tfrac12(\xi^\top H_{a,j}\xi-\tr H_{a,j})+f^\top H_{a,j}\xi.
\]
Inserting it into \eqref{eq:sample-objects} gives \(T_f=\xi^\top Q_f\xi-\tr Q_f+b_f^\top\xi\), with
\begin{equation}\label{eq:sampling-coefficients}
 \begin{aligned}
 Q_f&=H_aWH_a-\tfrac12\sum_j u_j H_{a,j},\\
 b_f&=-2H_aWR_af-\sum_j u_j H_{a,j}f,\qquad
 \sigma_f^2=2\tr(Q_f^2)+\|b_f\|^2 .
 \end{aligned}
\end{equation}
The variance comes from the Gaussian moment identities and zero cross-covariance. From Lemma~\ref{lem:box} and the bound in (a.1), \(\|u\|=O(D/\nu)\), \(\|Q_f\|_{\op}=O(1)\), and \(\|b_f\|=O(\sqrt D)\). If \(b_f\ne0\), let \(P\) be the orthogonal projection onto \(b_f^\perp\), and let \(P=I_n\) if \(b_f=0\). The difference \(Q_f-PQ_fP\) has rank at most two and bounded operator norm. Its centered quadratic form therefore has bounded variance by Lemma~\ref{lem:gaussian}. The retained quadratic term depends only on \(P\xi\), which is independent of \(b_f^\top\xi\). If the compressed quadratic variance is a positive fraction of \(D\) along a subsequence, its standardized normal approximation follows from the bounded eigenvalues and Berry--Esseen. If that variance is \(o(D)\) along a subsequence, the quadratic contribution on scale \(\sigma_f\) vanishes. The linear part is already Gaussian. The variance of the retained quadratic and linear terms, divided by \(\sigma_f^2\), tends to one, since the discarded term has bounded variance and \(\sigma_f^2\asymp D\). Along any sequence of admissible \(f,W\), the variance fractions have convergent subsequences, and the argument gives a standard normal limit on each. As the limit has a continuous distribution function, this proves uniform Kolmogorov convergence. Applying the same projection to each fixed linear combination also gives joint Gaussian limits for \(D^{-1/2}U_f(a)\) and the centered marginal score divided by \(\sqrt D\) along sequences with convergent covariance matrices.

\textit{3. Quantile substitution and proof of (ii)--(iii).}
The derivative bounds for \(H_s\) give \(v_W-v_a=O_{P_f}(D\|\hat s-a\|)\) and \(\|g_W-g_a\|=O_{P_f}(D\|\hat s-a\|)\). The inverse identity
\[
        J_Y^{-1}-J_f^{-1}=J_Y^{-1}(J_f-J_Y)J_f^{-1}
\]
and \eqref{eq:fit-rates} bound the inverse difference by \(O_{P_f}(\sqrt D/\nu^2)\). With \(g_a=O(D)\) it follows that \(e_W-e_a=o_{P_f}(D)\), and also \(v_W-v_a=o_{P_f}(D)\). The lower bound on \(v_a\) implies (Q1) with any deterministic \(b_n\to\infty\) satisfying \(b_n=o(D)\) on common high-probability events for the indicated weights. Theorem~\ref{thm:classification}(i) and the correction in \eqref{eq:correction} give the terms \(z_\gamma\sqrt{v_a+e_a}\) for the hierarchical and corrected regions, and \(z_\gamma\sqrt{v_a}\) for the Gaussian regions, each up to an \(o_{P_f}(\sqrt D)\) error in the quadratic-loss quantile. Combining with \eqref{eq:margin-expansion} gives \eqref{eq:coverage-thresholds} up to perturbations of that order.

For a deterministic threshold \(t\) and an error \(\delta_Y=o_{P_f}(\sqrt D)\), the two events \(\{T_f\le t+\delta_Y\}\) and \(\{T_f\le t\}\) can differ only if \(|\delta_Y|>\epsilon\sqrt D\) or \(|T_f-t|\le\epsilon\sqrt D\). The first probability vanishes. The interval probability is \(O(\epsilon)+o(1)\) uniformly by the standardized sampling limit and (F1). Let \(\epsilon\downarrow0\). This proves \eqref{eq:coverage-thresholds}, and the thresholds are deterministic at each \(f,W,\gamma\). The first two procedures use the same threshold. The remaining comparisons use two nested threshold events for the same \(T_f\), so their disagreement probability is the absolute difference of their probabilities. The sampling normal approximation gives \eqref{eq:gap}.
\end{proof}
\end{details}
\end{appendix}

\bibliographystyle{spr-ims-number}
\bibliography{references}

\begin{thebibliography}{34}
% BibTex style file: spr-ims-number.bst, 2026-09-07

\bibitem{alvarez}
\begin{barticle}
\bauthor{\bsnm{{\'A}lvarez}, \binits{M. A.}},
\bauthor{\bsnm{Rosasco}, \binits{L.}} and
\bauthor{\bsnm{Lawrence}, \binits{N. D.}}
(\byear{2012}).
\batitle{Kernels for vector-valued functions: A review}.
\bjtitle{Found. Trends Mach. Learn.}
\bvolume{4}
\bfpage{195}--\blpage{266}.
\bdoi{10.1561/2200000036}
\end{barticle}
\endbibitem

\bibitem{gmc}
\begin{botherref}
\oauthor{\bsnm{Azz}, \binits{M. E. A.}},
\oauthor{\bsnm{Porcu}, \binits{E.}},
\oauthor{\bsnm{Maruotti}, \binits{A.}} and
\oauthor{\bsnm{{L{\'o}pez de Prado}}, \binits{M.}}
(\byear{2026}).
{Wasserstein Error Bounds for Gaussian Moment Closure in Finite Stochastic
  Neural Networks}.
\url{https://arxiv.org/abs/2612.22212}
\end{botherref}
\endbibitem

\bibitem{azzaliniregoli}
\begin{barticle}
\bauthor{\bsnm{Azzalini}, \binits{A.}} and
\bauthor{\bsnm{Regoli}, \binits{G.}}
(\byear{2012}).
\batitle{Some properties of skew-symmetric distributions}.
\bjtitle{Ann. Inst. Statist. Math.}
\bvolume{64}
\bfpage{857}--\blpage{879}.
\bdoi{10.1007/s10463-011-0338-5}
\end{barticle}
\endbibitem

\bibitem{bassetti}
\begin{barticle}
\bauthor{\bsnm{Bassetti}, \binits{F.}},
\bauthor{\bsnm{Gherardi}, \binits{M.}},
\bauthor{\bsnm{Ingrosso}, \binits{A.}},
\bauthor{\bsnm{Pastore}, \binits{M.}} and
\bauthor{\bsnm{Rotondo}, \binits{P.}}
(\byear{2025}).
\batitle{Feature learning in finite-width {Bayesian} deep linear networks with
  multiple outputs and convolutional layers}.
\bjtitle{J. Mach. Learn. Res.}
\bvolume{26}
\bfpage{1}--\blpage{35}.
\end{barticle}
\endbibitem

\bibitem{lme4}
\begin{barticle}
\bauthor{\bsnm{Bates}, \binits{D.}},
\bauthor{\bsnm{M{\"a}chler}, \binits{M.}},
\bauthor{\bsnm{Bolker}, \binits{B.}} and
\bauthor{\bsnm{Walker}, \binits{S.}}
(\byear{2015}).
\batitle{Fitting linear mixed-effects models using {lme4}}.
\bjtitle{J. Stat. Softw.}
\bvolume{67}
\bfpage{1}--\blpage{48}.
\bdoi{10.18637/jss.v067.i01}
\end{barticle}
\endbibitem

\bibitem{belenky}
\begin{barticle}
\bauthor{\bsnm{Belenky}, \binits{G.}},
\bauthor{\bsnm{Wesensten}, \binits{N. J.}},
\bauthor{\bsnm{Thorne}, \binits{D. R.}},
\bauthor{\bsnm{Thomas}, \binits{M. L.}},
\bauthor{\bsnm{Sing}, \binits{H. C.}},
\bauthor{\bsnm{Redmond}, \binits{D. P.}},
\bauthor{\bsnm{Russo}, \binits{M. B.}} and
\bauthor{\bsnm{Balkin}, \binits{T. J.}}
(\byear{2003}).
\batitle{Patterns of performance degradation and restoration during sleep
  restriction and subsequent recovery: a sleep dose-response study}.
\bjtitle{J. Sleep Res.}
\bvolume{12}
\bfpage{1}--\blpage{12}.
\bdoi{10.1046/j.1365-2869.2003.00337.x}
\end{barticle}
\endbibitem

\bibitem{castillonickl}
\begin{barticle}
\bauthor{\bsnm{Castillo}, \binits{I.}} and
\bauthor{\bsnm{Nickl}, \binits{R.}}
(\byear{2013}).
\batitle{Nonparametric {Bernstein--von Mises} theorems in {Gaussian} white
  noise}.
\bjtitle{Ann. Statist.}
\bvolume{41}
\bfpage{1999}--\blpage{2028}.
\bdoi{10.1214/13-AOS1133}
\end{barticle}
\endbibitem

\bibitem{celli}
\begin{botherref}
\oauthor{\bsnm{Celli}, \binits{L.}} and
\oauthor{\bsnm{Peccati}, \binits{G.}}
(\byear{2025}).
Entropic bounds for conditionally {Gaussian} vectors and applications to neural
  networks.
\url{https://arxiv.org/abs/2504.08335v2}
\end{botherref}
\endbibitem

\bibitem{cox}
\begin{barticle}
\bauthor{\bsnm{Cox}, \binits{D. D.}}
(\byear{1993}).
\batitle{An analysis of {Bayesian} inference for nonparametric regression}.
\bjtitle{Ann. Statist.}
\bvolume{21}
\bfpage{903}--\blpage{923}.
\end{barticle}
\endbibitem

\bibitem{devroye}
\begin{botherref}
\oauthor{\bsnm{Devroye}, \binits{L.}},
\oauthor{\bsnm{Mehrabian}, \binits{A.}} and
\oauthor{\bsnm{Reddad}, \binits{T.}}
(\byear{2018}).
The total variation distance between high-dimensional {Gaussian}s with the same
  mean.
revised 2023.
\url{https://arxiv.org/abs/1810.08693v7}
\end{botherref}
\endbibitem

\bibitem{durante2024skewed}
\begin{barticle}
\bauthor{\bsnm{Durante}, \binits{D.}},
\bauthor{\bsnm{Pozza}, \binits{F.}} and
\bauthor{\bsnm{Szabo}, \binits{B.}}
(\byear{2024}).
\batitle{Skewed {Bernstein--von Mises} theorem and skew-modal approximations}.
\bjtitle{Ann. Statist.}
\bvolume{52}
\bfpage{2714}--\blpage{2737}.
\bdoi{10.1214/24-AOS2429}
\end{barticle}
\endbibitem

\bibitem{freedman}
\begin{barticle}
\bauthor{\bsnm{Freedman}, \binits{D.}}
(\byear{1999}).
\batitle{On the {Bernstein--von Mises} theorem with infinite-dimensional
  parameters}.
\bjtitle{Ann. Statist.}
\bvolume{27}
\bfpage{1119}--\blpage{1140}.
\end{barticle}
\endbibitem

\bibitem{gelbrich}
\begin{barticle}
\bauthor{\bsnm{Gelbrich}, \binits{M.}}
(\byear{1990}).
\batitle{On a formula for the \(L^2\) {Wasserstein} metric between measures on
  {Euclidean} and {Hilbert} spaces}.
\bjtitle{Math. Nachr.}
\bvolume{147}
\bfpage{185}--\blpage{203}.
\end{barticle}
\endbibitem

\bibitem{hanin}
\begin{barticle}
\bauthor{\bsnm{Hanin}, \binits{B.}} and
\bauthor{\bsnm{Zlokapa}, \binits{A.}}
(\byear{2023}).
\batitle{{Bayesian} interpolation with deep linear networks}.
\bjtitle{Proc. Natl. Acad. Sci. USA}
\bvolume{120}
\bfpage{2301345120}.
\bdoi{10.1073/pnas.2301345120}
\end{barticle}
\endbibitem

\bibitem{harville}
\begin{barticle}
\bauthor{\bsnm{Harville}, \binits{D. A.}}
(\byear{1977}).
\batitle{Maximum likelihood approaches to variance component estimation and to
  related problems}.
\bjtitle{J. Amer. Statist. Assoc.}
\bvolume{72}
\bfpage{320}--\blpage{338}.
\bdoi{10.1080/01621459.1977.10480998}
\end{barticle}
\endbibitem

\bibitem{jiang}
\begin{barticle}
\bauthor{\bsnm{Jiang}, \binits{J.}}
(\byear{1996}).
\batitle{{REML} estimation: asymptotic behavior and related topics}.
\bjtitle{Ann. Statist.}
\bvolume{24}
\bfpage{255}--\blpage{286}.
\bdoi{10.1214/aos/1033066209}
\end{barticle}
\endbibitem

\bibitem{johnstone}
\begin{barticle}
\bauthor{\bsnm{Johnstone}, \binits{I. M.}}
(\byear{2010}).
\batitle{High dimensional {Bernstein--von Mises}: simple examples}.
\bjtitle{IMS Collections}
\bvolume{6}
\bfpage{87}--\blpage{98}.
\bdoi{10.1214/10-IMSCOLL607}
\end{barticle}
\endbibitem

\bibitem{kasssteffey}
\begin{barticle}
\bauthor{\bsnm{Kass}, \binits{R. E.}} and
\bauthor{\bsnm{Steffey}, \binits{D.}}
(\byear{1989}).
\batitle{Approximate {Bayesian} inference in conditionally independent
  hierarchical models (parametric empirical Bayes models)}.
\bjtitle{J. Amer. Statist. Assoc.}
\bvolume{84}
\bfpage{717}--\blpage{726}.
\bdoi{10.1080/01621459.1989.10478825}
\end{barticle}
\endbibitem

\bibitem{kleijnvdv}
\begin{barticle}
\bauthor{\bsnm{Kleijn}, \binits{B. J. K.}} and
\bauthor{\bparticle{van~der} \bsnm{Vaart}, \binits{A. W.}}
(\byear{2012}).
\batitle{The {Bernstein--von Mises} theorem under misspecification}.
\bjtitle{Electron. J. Stat.}
\bvolume{6}
\bfpage{354}--\blpage{381}.
\bdoi{10.1214/12-EJS675}
\end{barticle}
\endbibitem

\bibitem{knapik11}
\begin{barticle}
\bauthor{\bsnm{Knapik}, \binits{B. T.}},
\bauthor{\bparticle{van~der} \bsnm{Vaart}, \binits{A. W.}} and
\bauthor{\bparticle{van} \bsnm{Zanten}, \binits{J. H.}}
(\byear{2011}).
\batitle{{Bayesian} inverse problems with {Gaussian} priors}.
\bjtitle{Ann. Statist.}
\bvolume{39}
\bfpage{2626}--\blpage{2657}.
\bdoi{10.1214/11-AOS920}
\end{barticle}
\endbibitem

\bibitem{letacmassam}
\begin{barticle}
\bauthor{\bsnm{Letac}, \binits{G.}} and
\bauthor{\bsnm{Massam}, \binits{H.}}
(\byear{2020}).
\batitle{{Gaussian} approximation of {Gaussian} scale mixtures}.
\bjtitle{Kybernetika}
\bvolume{56}
\bfpage{1063}--\blpage{1080}.
\bdoi{10.14736/kyb-2020-6-1063}
\end{barticle}
\endbibitem

\bibitem{nieman}
\begin{barticle}
\bauthor{\bsnm{Nieman}, \binits{D.}},
\bauthor{\bsnm{Szab{\'o}}, \binits{B.}} and
\bauthor{\bparticle{van} \bsnm{Zanten}, \binits{H.}}
(\byear{2023}).
\batitle{Uncertainty quantification for sparse spectral variational
  approximations in {Gaussian} process regression}.
\bjtitle{Electron. J. Stat.}
\bvolume{17}
\bfpage{2250}--\blpage{2288}.
\bdoi{10.1214/23-EJS2155}
\end{barticle}
\endbibitem

\bibitem{ouimet}
\begin{barticle}
\bauthor{\bsnm{Ouimet}, \binits{F.}}
(\byear{2022}).
\batitle{Local normal approximations and probability metric bounds for the
  matrix-variate \(T\) distribution and its application to {Hotelling}'s \(T\)
  statistic}.
\bjtitle{AppliedMath}
\bvolume{2}
\bfpage{446}--\blpage{456}.
\bdoi{10.3390/appliedmath2030025}
\end{barticle}
\endbibitem

\bibitem{petrone}
\begin{barticle}
\bauthor{\bsnm{Petrone}, \binits{S.}},
\bauthor{\bsnm{Rousseau}, \binits{J.}} and
\bauthor{\bsnm{Scricciolo}, \binits{C.}}
(\byear{2014}).
\batitle{Bayes and empirical Bayes: do they merge?}
\bjtitle{Biometrika}
\bvolume{101}
\bfpage{285}--\blpage{302}.
\bdoi{10.1093/biomet/ast067}
\end{barticle}
\endbibitem

\bibitem{paperreproduction}
\begin{botherref}
\oauthor{\bsnm{Porcu}, \binits{E.}},
\oauthor{\bsnm{Azz}, \binits{M. E.}},
\oauthor{\bsnm{Maruotti}, \binits{A.}} and
\oauthor{\bsnm{{L{\'o}pez de Prado}}, \binits{M.}}
(\byear{2026}).
Software and data for \emph{{Gaussian} approximation and credible regions for
  covariance-mixture posteriors}.
\url{https://github.com/meazz2/gaussian-cov-mixtures}
\end{botherref}
\endbibitem

\bibitem{pozza2026skew}
\begin{barticle}
\bauthor{\bsnm{Pozza}, \binits{F.}},
\bauthor{\bsnm{Durante}, \binits{D.}} and
\bauthor{\bsnm{Szabo}, \binits{B.}}
(\byear{2026}).
\batitle{Skew-symmetric approximations of posterior distributions}.
\bjtitle{J. R. Stat. Soc. Ser. B Stat. Methodol.}
\bvolume{88}
\bfpage{1181}--\blpage{1209}.
\bdoi{10.1093/jrsssb/qkaf082}
\end{barticle}
\endbibitem

\bibitem{rue}
\begin{barticle}
\bauthor{\bsnm{Rue}, \binits{H.}},
\bauthor{\bsnm{Martino}, \binits{S.}} and
\bauthor{\bsnm{Chopin}, \binits{N.}}
(\byear{2009}).
\batitle{Approximate {Bayesian} inference for latent {Gaussian} models by using
  integrated nested Laplace approximations}.
\bjtitle{J. R. Stat. Soc. Ser. B}
\bvolume{71}
\bfpage{319}--\blpage{392}.
\bdoi{10.1111/j.1467-9868.2008.00700.x}
\end{barticle}
\endbibitem

\bibitem{sniekers}
\begin{barticle}
\bauthor{\bsnm{Sniekers}, \binits{S.}} and
\bauthor{\bparticle{van~der} \bsnm{Vaart}, \binits{A. W.}}
(\byear{2015}).
\batitle{Adaptive {Bayesian} credible sets in regression with a {Gaussian}
  process prior}.
\bjtitle{Electron. J. Stat.}
\bvolume{9}
\bfpage{2475}--\blpage{2527}.
\bdoi{10.1214/15-EJS1078}
\end{barticle}
\endbibitem

\bibitem{spokoinymixed}
\begin{botherref}
\oauthor{\bsnm{Spokoiny}, \binits{V.}}
(\byear{2023}).
Mixed Laplace approximation for marginal posterior and {Bayesian} inference in
  error-in-operator model.
\url{https://arxiv.org/abs/2305.09336}
\end{botherref}
\endbibitem

\bibitem{szabocover}
\begin{barticle}
\bauthor{\bsnm{Szab{\'o}}, \binits{B. T.}},
\bauthor{\bparticle{van~der} \bsnm{Vaart}, \binits{A. W.}} and
\bauthor{\bparticle{van} \bsnm{Zanten}, \binits{J. H.}}
(\byear{2015}).
\batitle{Frequentist coverage of adaptive nonparametric {Bayesian} credible
  sets}.
\bjtitle{Ann. Statist.}
\bvolume{43}
\bfpage{1391}--\blpage{1428}.
\bdoi{10.1214/14-AOS1270}
\end{barticle}
\endbibitem

\bibitem{vaart}
\begin{bbook}
\bauthor{\bparticle{van~der} \bsnm{Vaart}, \binits{A. W.}}
(\byear{1998}).
\bbtitle{Asymptotic Statistics}.
\bpublisher{Cambridge University Press}.
\end{bbook}
\endbibitem

\bibitem{vanniekerk2024vbc}
\begin{barticle}
\bauthor{\bparticle{van} \bsnm{Niekerk}, \binits{J.}} and
\bauthor{\bsnm{Rue}, \binits{H.}}
(\byear{2024}).
\batitle{Low-rank variational {Bayes} correction to the {Laplace} method}.
\bjtitle{J. Mach. Learn. Res.}
\bvolume{25}
\bfpage{1}--\blpage{25}.
\end{barticle}
\endbibitem

\bibitem{woodpya}
\begin{barticle}
\bauthor{\bsnm{Wood}, \binits{S. N.}},
\bauthor{\bsnm{Pya}, \binits{N.}} and
\bauthor{\bsnm{S{\"a}fken}, \binits{B.}}
(\byear{2016}).
\batitle{Smoothing parameter and model selection for general smooth models}.
\bjtitle{J. Amer. Statist. Assoc.}
\bvolume{111}
\bfpage{1548}--\blpage{1563}.
\bdoi{10.1080/01621459.2016.1180986}
\end{barticle}
\endbibitem

\bibitem{zavatone}
\begin{botherref}
\oauthor{\bsnm{Zavatone-Veth}, \binits{J. A.}} and
\oauthor{\bsnm{Pehlevan}, \binits{C.}}
(\byear{2021}).
Depth induces scale-averaging in overparameterized linear {Bayesian} neural
  networks.
\url{https://arxiv.org/abs/2111.11954}
\end{botherref}
\endbibitem

\end{thebibliography}

\end{document}